\documentclass[12pt]{amsart}
\usepackage{pb-diagram}

\usepackage{amscd}
\usepackage{amsfonts}
\usepackage{amsmath}
\usepackage{amssymb}
\usepackage{color}
\usepackage{amsthm}
\usepackage[colorlinks,linkcolor=blue,citecolor=blue]{hyperref} 
\everymath{\displaystyle}

\newcommand{\tr}{\textnormal{tr}}
\newcommand{\Ric}{\textnormal{Ric}}

\newcommand{\Hess}{\textnormal{Hess\,}}
\newcommand{\Rm}{\textnormal{Rm}}
\newcommand{\II}{\textnormal{II}}

\newtheorem{thm}{Theorem}[section]
\newtheorem{lemma}[thm]{Lemma}
\newtheorem{coro}[thm]{Corollary}
\newtheorem{prop}[thm]{Proposition}

\newtheorem{ques}[thm]{Question}

\numberwithin{equation}{section}

\theoremstyle{definition}
\newtheorem{rmk}[thm]{Remark}

\theoremstyle{definition}
\newtheorem{defi}[thm]{Definition}

\title[Scalar curvature estimates for symmetric steady solitons]{Scalar curvature estimates for noncollapsed steady Ricci solitons with $O(n-1)$-symmetry}


\usepackage{fancyhdr}
\author{Yifan Xiao}
\address{School of Mathematical Sciences, East China Normal University, Shanghai, 200241, China}
\email{51275500015@stu.ecnu.edu.cn}
\date{}
\hypersetup{urlcolor=blue}
\begin{document}

\begin{abstract}
In this paper, we establish a scalar curvature bound $R=O(r^{-1}\log r)$ as $r\to\infty$ for complete $O(n-1)$-symmetric noncollapsed gradient steady Ricci solitons of dimension $n\geq4$ with  nonnegative sectional curvature and positive Ricci curvature, whose potential function has a critical point and one of whose tangent flows at infinity is $\mathbb{S}^{n-2}\times\mathbb{R}^{2}$, where $r$ is the distance from the critical point. This partially confirms the curvature decay conjecture of Zhao--Zhu and implies $R\to 0$ when $r\to \infty$. Moreover, we show that this upper bound is sharp for every soliton satisfying conditions above, and the asymptotic cones of these solitons are rays.
\end{abstract}

\maketitle
\setcounter{tocdepth}{2}
\tableofcontents
\clearpage

\section{Introduction}\label{sec:introduction}

A Riemannian manifold $(M^n,g)$ is called a gradient Ricci soliton if there are a smooth function $f$ and a constant $\lambda$ such that
$$
\Ric-\Hess f=\lambda g.
$$
The function $f$ is called the potential. The soliton is steady when $\lambda=0$, i.e.  $\Ric=\Hess f$. Gradient steady Ricci solitons generate self-similar solutions to the Ricci flow and can arise as models of Type~II singularities of the Ricci flow~\cite{Ham95sing}. Let $\Phi_t$ be the one-parameter group  generated by $-\nabla f$ with $\Phi_0=\mathrm{Id}$. Then $g(t)=\Phi_t^*g$ solves the Ricci flow equation$$\begin{cases}
\partial_t g(t)=-2\Ric_{g(t)};\\
g(0)=g.
\end{cases}$$ For the complete steady solitons considered here, $g(t)$ exists for every $t\in\mathbb R$~\cite{Zha09comp}. This eternal solution is called the canonical Ricci flow of the soliton.

Several families of steady solitons are known. Hamilton~\cite{Ham88} constructed the cigar soliton, a complete rotationally symmetric nonflat example in dimension two. The cigar has positive curvature and linear volume growth and is volume-collapsed; see also~\cite[Example~1.4]{Cao10}. In each dimension $n\geq3$, Bryant~\cite{Bry05} constructed a complete rotationally symmetric steady soliton with positive sectional curvature, denoted by $\mathrm{Bry}^n$; see also~\cite[Example~1.5]{Cao10}. The Bryant soliton is $\kappa$-noncollapsed on all scales for some fixed $\kappa>0$: for every point $x$, time $t\leq0$, and radius $\rho>0$, its canonical flow $g(t)$ satisfies
$$
\operatorname{Vol}_{g(t)}B_{g(t)}(x,\rho)\geq\kappa\rho^n
$$
whenever $|\Rm_{g(s)}|_{g(s)}\leq\rho^{-2}$ on $B_{g(t)}(x,\rho)$ for all $s\in[t-\rho^2,t]$; see~\cite[Definition~26.1]{KL08}.  Lai~\cite{Lai24} constructed nonrotational steady solitons with positive curvature operator and $\mathbb Z_2\times O(n-1)$ symmetry, called flying wings. In dimension three, these examples are collapsed and have planar sectors with angles in $(0,\pi)$ as their metric asymptotic cones, realizing the geometry proposed by Hamilton. Here a metric asymptotic cone is a pointed Gromov--Hausdorff limit obtained by multiplying distances by $L^{-1}$ and letting $L\to\infty$. In dimensions $n\geq4$, Lai's flying wings are noncollapsed. Lavoyer--Peachey~\cite{LP26} subsequently constructed steady solitons with positive curvature operator and $O(p)\times O(q)$ symmetry for $p,q\geq2$. For every $n\geq4$, Chan--Lai--Lee~\cite[Theorems~1.1--1.2]{CLL26} constructed an $(n-2)$-parameter family with nonnegative curvature operator, containing an $(n-3)$-parameter family of noncollapsed examples. Further examples include the steady K\"ahler--Ricci solitons constructed by Cao~\cite{Cao96}, Apostolov--Cifarelli~\cite{AC25}, and Chan--Conlon--Lai~\cite{CCL26}. Other constructions appear in Dancer--Wang~\cite{DW11} and Appleton~\cite{App17}.

The classification of steady solitons is better understood in low dimensions. In dimension two, every complete nonflat gradient steady Ricci soliton is Hamilton's cigar up to scaling; see~\cite[Chapter~3]{Chow23}. Brendle~\cite{Bre13} proved that every complete nonflat noncollapsed three-dimensional gradient steady Ricci soliton is a Bryant soliton (under the additional assumption of rotational symmetry, this uniqueness holds in every dimension $n\geq3$; see~\cite[Section~1]{CaCh12}). Lai~\cite{Lai25} proved that every complete three-dimensional gradient steady Ricci soliton with positive sectional curvature is $O(2)$-symmetric. Such a soliton is the Bryant soliton up to scaling when its asymptotic cone is a ray; otherwise, the cone is a sector and the soliton is a flying wing. In dimension four, Haslhofer~\cite[Conjecture~1.3]{Has24} proposed a classification of $\kappa$-solutions. In Haslhofer's formulation, a $\kappa$-solution is a complete nonflat ancient Ricci flow with nonnegative curvature operator, uniformly bounded curvature on each compact time interval, and $\kappa$-noncollapsing on all scales. The gradient steady part of Haslhofer's conjecture predicts that, up to scaling and finite isometric quotients, a complete nonflat noncollapsed four-dimensional gradient steady Ricci soliton with nonnegative curvature operator is one of $\mathrm{Bry}^4, \mathrm{Bry}^3\times\mathbb R,$ and Lai's four-dimensional flying wings.

Before classification, one seeks to determine the rate of curvature decay and the geometry at infinity. Deng--Zhu~\cite[Theorem~1.3]{DZ20} proved that a complete noncompact nonflat noncollapsed steady soliton with nonnegative curvature operator satisfying
$$
R(x)\leq\dfrac{C}{r(x)}
\qquad\text{for sufficiently large }r(x)
$$
is rotationally symmetric, and hence is a Bryant soliton, where $R$ denotes scalar curvature and $r$ denotes distance from a fixed point. Assuming nonnegative curvature operator and noncollapsing, with positive Ricci curvature and a critical point of the potential, Deng--Zhu~\cite[Theorem~2.5]{DZ20} also proved $R(x)\geq\dfrac{c}{r(x)}$ for sufficiently large $r(x)$. Thus a uniform upper bound for a nonrotational flying wing must allow slower decay than the reciprocal of distance. Zhao--Zhu~\cite[Conjecture~2.1]{ZZ25} conjectured that flying wings in every dimension $n\geq4$ satisfy
$$
\dfrac{c}{r(x)}\leq R(x)\leq C\dfrac{\log r(x)}{r(x)}
\qquad\text{for sufficiently large }r(x).
$$
In particular, the conjectured upper bound implies that $R\to 0$ uniformly as $r(x)\to\infty$.

Several results describe the geometry at infinity of four-dimensional steady solitons. For ancient flow $g(t),t\leq 0$, the tangent flows at infinity describe backward limits under the parabolic rescalings $T_i^{-1}g(T_it)$ as $T_i\to\infty$. For complete noncollapsed four-dimensional steady solitons with nonnegative sectional curvature and positive Ricci curvature, Chan--Ma--Zhang~\cite{CMZ25} proved that the tangent flows at infinity are the standard shrinking cylinders $\mathbb S^3\times\mathbb R$ or $\mathbb S^2\times\mathbb R^2$. The first case gives the Bryant soliton by Brendle~\cite{Bre14}. In the second case, smooth limits at infinity after rescaling by the scalar curvature at the basepoint are $\mathrm{Bry}^3\times\mathbb R$ or $\mathbb S^2\times\mathbb R^2$. For solitons with tangent flow $\mathbb S^2\times\mathbb R^2$, Ma--Mahmoudian--\v{S}e\v{s}um~\cite{MMS26} obtained precise asymptotics for scalar curvature and the diameters and volumes of potential level sets, assuming in addition $O(3)$ symmetry, a critical point of the potential, and $R(x)=O(r(x)^{-\eta})$ as $r(x)\to\infty$ for some $\eta\in\left(\dfrac{1}{3},1\right)$. For complete noncollapsed four-dimensional non-Bryant steady solitons with $\sec\geq0$, $\Ric>0$, and a critical point of the potential, Hebbar--\v{S}e\v{s}um~\cite[Corollary~1.9]{HS26} proved that $R(x)\to0$ as $r(x)\to\infty$ if and only if the metric asymptotic cone is a ray.

The remaining question was whether scalar curvature must tend uniformly to zero at infinity under the geometric assumptions alone. Recent work has answered this question for complete noncollapsed four-dimensional gradient steady solitons with nonnegative sectional curvature and positive Ricci curvature, and has led to a classification. Under the stronger assumption of positive curvature operator, Fang~\cite[Theorem~1.1]{Fang26} proved $O(3)$ symmetry and the existence of a unique critical point of the potential. Assuming a critical point and $\mathbb Z_2\times O(3)$ symmetry, Han--Hebbar--\v{S}e\v{s}um~\cite[Theorems~1.1--1.2]{HHS26} obtained the optimal scalar curvature upper bound in the non-Bryant case. Deng~\cite[Theorems~1.1 and~1.3--1.5, Corollary~1.2]{Deng26} established the optimal upper bound and $\mathbb Z_2\times O(3)$ symmetry without an additional symmetry or critical-point assumption (in the positive Ricci curvature case, nonnegative sectional curvature implies positive curvature operator; see~\cite[Appendix~B, Proposition~B.7, and Proposition~12.2]{Deng26}), and classified complete noncollapsed four-dimensional steady solitons with nonnegative sectional curvature: up to scaling and isometry, the possibilities are $\mathbb R^4$, $\mathrm{Bry}^3\times\mathbb R$, $\mathrm{Bry}^4$, and Lai's flying wings. Deng's classification resolves the gradient steady case of Haslhofer's conjecture. Subsequently, under positive curvature operator, Fang~\cite[Theorems~1.1--1.3 and Proposition~1.4]{Fang26b} also obtained the sharp scalar curvature upper bound for non-Bryant solitons and classified these solitons, up to scaling and isometry, by a real parameter. The main scalar curvature estimates in this paper were obtained independently of these recent works.

In this paper, we study noncollapsed steady solitons with nonnegative sectional curvature and positive Ricci curvature in every dimension $n\geq4$. We assume that the potential has a critical point, that the soliton has standard $O(n-1)$ symmetry, and that a tangent flow at infinity is $\mathbb S^{n-2}\times\mathbb R^2$. For this class of solitons, we prove the curvature bounds conjectured by Zhao--Zhu, obtain estimates for the diameters and volumes of potential level sets, and show that the asymptotic cone is a ray. We also show that the scalar curvature has order $\dfrac{\log r}{r}$ on each branch of the axis fixed by the $O(n-1)$ action. The upper bound is therefore optimal for every soliton in this class.

We now give the precise setting. Let $(M^n,g,f)$ be a complete connected noncompact gradient steady Ricci soliton of dimension $n\geq4$, with $\Ric=\Hess f$. We assume:
\begin{enumerate}
\item[\textup{(H1)}] $\sec_g\geq0$ and $\Ric_g>0$.
\item[\textup{(H2)}] The canonical ancient Ricci flow is $\kappa$-noncollapsed on all scales for some $\kappa>0$.
\item[\textup{(H3)}] At least one tangent flow at infinity of the canonical ancient flow is the standard shrinking cylinder $\mathbb S^{n-2}\times\mathbb R^2$.
\item[\textup{(H4)}] The potential $f$ has a critical point $p$.
\item[\textup{(O)}] There is an effective isometric $O(n-1)$ action fixing $p$, whose representation on $T_pM\cong\mathbb R\oplus\mathbb R^{n-1}$ is trivial on the first summand and standard on the second.
\end{enumerate}

We normalize the soliton by
$$
f(p)=0,\qquad R(p)=1,\qquad R+|\nabla f|^2=1,
$$
and set $r(x)=d_g(p,x)$. Let $\Gamma=\operatorname{Fix}(O(n-1))$ be the fixed axis and let $B=M/O(n-1)$ be the two-dimensional quotient. Away from $\Gamma$, the metric has the warped product form
$$
g=g_B+\phi^2g_{\mathbb S^{n-2}},
$$
where $g_{\mathbb S^{n-2}}$ is the unit round metric and $\phi$ is the radius of the sphere orbits. For $s>0$, set
$$
\Sigma_s=\{f=s\},\qquad g_s=g|_{\Sigma_s},\qquad
D(s)=\operatorname{diam}(\Sigma_s,g_s),\qquad m(s)=\max_{\Sigma_s}R.
$$
Here $D(s)$ is the intrinsic diameter. After orienting $\Gamma$, we denote by $p_-(s)$ and $p_+(s)$ the intersections of $\Sigma_s$ with the negative and positive branches of $\Gamma$ from $p$, respectively. We call these points the tips of $\Sigma_s$, so that $\Gamma\cap\Sigma_s=\{p_-(s),p_+(s)\}$. Write
$$
A_\pm(s)=R(p_\pm(s)),\qquad A(s)=\max\{A_+(s),A_-(s)\}.
$$

Fix a point of the sphere factor $\mathbb S^{n-2}$ in the warped product above. On each level $\Sigma_s$, keeping the sphere component fixed gives a curve $\sigma_s$ joining $p_-(s)$ to $p_+(s)$. This curve is a geodesic for $g_s$ and meets each sphere orbit orthogonally; we call it a meridian. Choose a gradient trajectory $q(s)\in\sigma_s$ such that
$$
\dfrac{dq}{ds}=\dfrac{\nabla f}{|\nabla f|^2},\qquad
\bigl(M,R(q(s))g,q(s)\bigr)\longrightarrow\mathbb S^{n-2}\times\mathbb R^2
\quad\text{as }s\to\infty.
$$
The convergence is smooth and pointed, and the limit has scalar curvature one at its basepoint. Let $z$ be signed arclength along $\sigma_s$, with origin $q(s)$ and positive direction toward $p_+(s)$. Then
$$
g_s=dz^2+F(z,s)^2g_{\mathbb S^{n-2}},\qquad -d_-(s)<z<d_+(s),
$$
where $F$ is the restriction of $\phi$ to $\Sigma_s$ and $d_-(s)$ and $d_+(s)$ denote the lengths along $\sigma_s$ from $q(s)$ to $p_-(s)$ and $p_+(s)$, respectively. In particular, $D(s)=d_-(s)+d_+(s)$.

\begin{rmk}\label{rmk:reference-trajectory}
Subsection~\ref{sec:neck-stability} constructs $q(s)$ and proves the cylindrical convergence stated above. The starting point lies on a sufficiently high level where the metric, rescaled by scalar curvature, is sufficiently close to the cylinder. The results in Subsection~\ref{sec:level-set-geometry} are invariant under translation of $z$, while Subsection~\ref{sec:dimension-reduction} chooses cylindrical basepoints separately on each level. Thus neither argument requires this fixed trajectory.
\end{rmk}

We first determine the limits obtained by rescaling by scalar curvature at basepoints tending to infinity. Chan--Ma--Zhang~\cite[Theorem~1.3]{CMZ25} proved the four-dimensional result. In higher dimensions, Lai~\cite[Lemma~3.3]{Lai24} showed, under reflection symmetry, that limits along the fixed axis have rotationally symmetric factors after splitting off a line. For noncollapsed steady solitons with nonnegative curvature operator and positive Ricci curvature outside a compact set, Zhao--Zhu~\cite[Corollary~0.2]{ZZ25b} proved that these factors are either all compact or all noncompact. We use the standard sphere orbits to extend the full four-dimensional description to arbitrary dimension. The classification of noncompact rotationally symmetric ancient solutions by Li--Zhang~\cite[Theorem~1.6]{LZ22} then gives the following result.

\begin{thm}\label{thm:curvature-scale-limits}\label{hdm:prop:models}
Assume \textup{(H1)--(H4)} and \textup{(O)}. For every sequence $(x_i)$ with $r(x_i)\to\infty$, the rescaled flows
$$
\bigl(M,R(x_i)g(R(x_i)^{-1}t),x_i\bigr),\qquad t\in(-\infty,0],
$$
have a subsequence converging smoothly in the pointed Cheeger--Gromov--Hamilton sense to a complete ancient flow with the following properties.
\begin{enumerate}
\item The limit is one of
\begin{equation}\label{hdm:eq:models}
\mathrm{Bry}^{n-1}\times\mathbb R,\qquad \mathbb S^{n-2}\times\mathbb R^2.
\end{equation}
No nontrivial quotient occurs. The Bryant factor carries its canonical flow, and the second model is the standard round shrinking cylinder. The limit is scaled to have scalar curvature one at the basepoint at time zero.
\item Along this subsequence, the $\operatorname{SO}(n-1)$ actions converge smoothly to the standard rotations of the sphere orbits. All parallel directions are orthogonal to these orbits, and the action is the identity on the Euclidean factors.
\item If $x_i\in\Gamma$ for every $i$, then the limit is $\mathrm{Bry}^{n-1}\times\mathbb R$. The projection of the limit basepoint onto the Bryant factor is the unique critical point of its potential.
\end{enumerate}
\end{thm}

These limits describe the local geometry far from $p$. We use this description to prove the main scalar curvature estimate and control the size of the whole level set.

\begin{thm}\label{thm:curvature-decay}
Assume \textup{(H1)--(H4)} and \textup{(O)}, with the normalization above. There is a constant $C>0$ such that the following hold.
\begin{enumerate}
\item For all sufficiently large $s$,
$$
m(s)\leq C\dfrac{\log s}{s},\qquad D(s)\leq C\sqrt{s\log s},
$$
and
$$
\limsup_{s\to\infty}\dfrac{D(s)}{\sqrt{s\log s}}\leq4.
$$
In particular, for every $x\in M$,
$$
R(x)\leq C\dfrac{\log(2+r(x))}{1+r(x)}.
$$
Hence $R(x)\to0$ uniformly as $r(x)\to\infty$.
\item As $L\to\infty$, we have pointed Gromov--Hausdorff convergence
$$
(M,L^{-2}g,p)\longrightarrow([0,\infty),dt^2,0).
$$
\end{enumerate}
\end{thm}

The curvature bound also compares the distance function with the potential. Combining the orbit radius and level set diameter estimates gives bounds for volume growth.

\begin{coro}\label{cor:distance-volume}\label{ug:cor:volume-upper}
Under the assumptions and normalization of Theorem~\ref{thm:curvature-decay}, there is a constant $C>0$ with the following properties.
\begin{enumerate}
\item The potential approximates the distance from $p$ in the sense that $\dfrac{f(x)}{r(x)}\to1$ uniformly as $r(x)\to\infty$. More precisely, for every $x\in M$,
$$
0\leq r(x)-f(x)\leq C\bigl(1+\log^2(2+f(x))\bigr).
$$
\item For all sufficiently large $s$ and $r$, respectively,
$$
\operatorname{Vol}_{n-1}(\Sigma_s)\leq Cs^{\frac{n-1}{2}}\sqrt{\log s},\qquad
\operatorname{Vol}_nB_g(p,r)\leq Cr^{\frac{n+1}{2}}\sqrt{\log r}.
$$
\end{enumerate}
\end{coro}

We also study the geometry at the tips $p_\pm(s)$ and obtain upper and lower bounds for their scalar curvatures and the meridian lengths $d_\pm(s)$. The lower curvature bound shows that the scalar curvature upper bound in Theorem~\ref{thm:curvature-decay} is sharp in order.

\begin{thm}\label{thm:tip-volume}
Assume \textup{(H1)--(H4)} and \textup{(O)}. With the normalization, fixed gradient trajectory, and notation above, the following hold.
\begin{enumerate}
\item As $s\to\infty$,
$$
\dfrac{m(s)}{A(s)}\longrightarrow1,\qquad
d_\pm'(s)=(1+o(1))\sqrt{A_\pm(s)}.
$$
\item There are constants $c,C>0$ such that, for all sufficiently large $s$,
$$
\begin{aligned}
c\sqrt{s\log s}&\leq d_\pm(s)\leq C\sqrt{s\log s},\\
c\dfrac{\log s}{s}&\leq A_\pm(s)\leq m(s)\leq C\dfrac{\log s}{s}.
\end{aligned}
$$
\end{enumerate}
\end{thm}

In dimension four, the upper bound in Theorem~\ref{thm:curvature-decay} implies the decay assumption of Ma--Mahmoudian--\v{S}e\v{s}um~\cite{MMS26}. The asymptotic analysis in that work gives
$$
\begin{gathered}
A_\pm(s)\sim m(s)\sim\dfrac{\log s}{s},\\
d_\pm(s)\sim2\sqrt{s\log s},\qquad D(s)\sim4\sqrt{s\log s}
\qquad(s\to\infty),
\end{gathered}
$$
where $a\sim b$ means that the ratio of the two positive quantities tends to one. The corresponding four-dimensional asymptotics also appear in Deng~\cite{Deng26} and Han--Hebbar--\v{S}e\v{s}um~\cite{HHS26}.

We briefly describe the proof. The level-set geometry and the limit models in Theorem~\ref{thm:curvature-scale-limits} give
$$
m(s)\leq C\dfrac{D(s)^2}{s^2}.
$$
Thus an upper bound for the diameter gives an upper bound for scalar curvature. Along the fixed gradient trajectory $q(s)$, the rescaled sphere-orbit radius tends to the cylindrical radius. We follow the barrier and spectral methods of Brendle~\cite{Bre20}, Angenent--Brendle--Daskalopoulos--\v{S}e\v{s}um~\cite{ABDS22}, and Ma--Mahmoudian--\v{S}e\v{s}um~\cite{MMS26} to study the first nonzero deviation of $F(z,s)$ from $\sqrt{2(n-3)s}$.

The higher-dimensional equations contain terms that vanish in dimension four. For example, on the quotient surface $B$, the orbit radius satisfies
$$
\bigl(\Delta_B+\langle\nabla f,\nabla\cdot\rangle\bigr)\phi^2
=2(n-3)-\dfrac{n-4}{2\phi^2}|\nabla(\phi^2)|^2,
$$
where the gradient and Laplacian are taken with respect to $g_B$. The gradient term on the right must be controlled to extend the four-dimensional estimates. To compare derivatives of the radius at different points on the same level set, we also use coupling of diffusions: we construct diffusions starting from two points on the same probability space and use their behavior before meeting to estimate differences of solutions to the associated elliptic equation. This use of coupling follows the geometric estimates of Kendall~\cite{Ken86} and Cranston~\cite{Cra91}. The resulting comparison rules out the asymptotic behavior that would make $D(s)$ grow faster than linearly and gives
$$
F(\xi\sqrt{s},s)^2
=2(n-3)s-\dfrac{n-3}{2}(\xi^2-2)\dfrac{s}{\log s}
+o\left(\dfrac{s}{\log s}\right)
\qquad(s\to\infty).
$$
Here $\xi=\dfrac{z}{\sqrt{s}}$, and the expansion is uniform on each fixed compact interval of $\xi$, or equivalently on $|z|\leq L\sqrt{s}$ for each fixed $L>0$. We then extend the local estimates along the meridian and use the concavity of $F$ in $z$ to obtain $D(s)\leq C\sqrt{s\log s}$. This proves the global scalar curvature upper bound. Once scalar curvature tends to zero, the level sets based at $p_\pm(s)$ and rescaled by $A_\pm(s)$ converge to the Bryant soliton. We prove that $d_\pm'(s)$ and $\sqrt{A_\pm(s)}$ are asymptotically equal. Together with the estimates for the radius derivative, this yields the curvature and length lower bounds in Theorem~\ref{thm:tip-volume}.

In forthcoming work, we prove that \textup{(H1)--(H3)} imply \textup{(H4)} and \textup{(O)} in every dimension $n\geq4$. In dimension four, this implication follows from Deng's classification~\cite[Theorem~1.5]{Deng26}. Before establishing symmetry, we prove that the potential has a unique critical point $p$, that its sublevel sets are compact, and that
$$
R(x)=o\!\left(\dfrac{(\log r(x))^2}{r(x)}\right)
\quad\text{uniformly as }r(x)=d_g(p,x)\to\infty.
$$
The proof of this estimate does not require the symmetry conclusion. The resulting uniform decay to zero is an input to the symmetry proof. We use the cylindrical asymptotic expansions of Bamler--Lai~\cite{BL26} to simplify the proof of the estimate, and their results on cylindrical limits to identify the limits obtained by rescaling by scalar curvature. We then extend the symmetry methods of Fang~\cite{Fang26} and Deng~\cite{Deng26} to higher dimensions, constructing an effective isometric $O(n-1)$ action preserving $f$ and verifying the tangent representation in \textup{(O)}. We also obtain a positive curvature operator everywhere. Combining these results with the present paper improves the bound to $R(x)\leq C\dfrac{\log r(x)}{r(x)}$ for sufficiently large $r(x)$. Thus \textup{(H1)--(H3)} alone imply the curvature bounds conjectured by Zhao--Zhu and the distance, volume, $A_\pm(s)$, and $d_\pm(s)$ estimates stated above, and also imply that the asymptotic cone is a ray.

We expect the same curvature upper bound when the tangent flow at infinity has more Euclidean directions.

\begin{ques}\label{conj:general-cylinder-decay}
Let $k$ be an integer with $2\leq k\leq n-2$. Assume \textup{(H1)}, \textup{(H2)}, and \textup{(H4)}. Suppose that at least one tangent flow at infinity of the canonical ancient flow is the standard shrinking cylinder $\mathbb S^{n-k}\times\mathbb R^k$. Assume that there is an effective isometric $O(n-k+1)$ action fixing $p$, whose representation on
$$
T_pM\cong\mathbb R^{k-1}\oplus\mathbb R^{n-k+1}
$$
is trivial on the first summand and standard on the second. With the normalization above, are there constants $c,C>0$ for which the following estimate holds?
$$
\dfrac{c}{1+r(x)}\leq R(x)\leq C\dfrac{\log(2+r(x))}{1+r(x)}
\qquad(x\in M).
$$
If so, does the upper bound have optimal order for every soliton in this class?
\end{ques}

\medskip
\noindent\textbf{Organization of the paper.}
Section~\ref{sec:preliminaries} recalls Ricci solitons, tangent flows at infinity, the geometry of standard $O(n-1)$ actions, and the basic tools for diffusions and coupling.

Section~\ref{sec:geometric-setting} establishes the geometric description needed for the curvature estimates. Subsection~\ref{sec:level-set-geometry} controls the rate of change of the level-set diameter and bounds the maximum scalar curvature in terms of that diameter. Subsection~\ref{sec:dimension-reduction} determines the limits at infinity under rescaling by scalar curvature, proves Theorem~\ref{thm:curvature-scale-limits}, and constructs long cylindrical regions on high levels. Subsection~\ref{sec:neck-stability} selects a fixed gradient trajectory, proves cylindrical convergence along that trajectory, and determines the scales of curvature and orbit radius. For each fixed $\delta>0$, this subsection also proves uniform convergence to the cylinder after curvature rescaling in the region $\phi^2\geq\delta f$ as $f\to\infty$.

Section~\ref{sec:neutral-alternative} determines the first nonzero deviation of the orbit radius from the cylindrical radius. Subsection~\ref{sec:spectral-analysis} derives the radius equation and uses the spectrum of its linearization to distinguish the possible leading terms. Subsection~\ref{sec:two-point-comparison} rules out the alternative incompatible with the linear upper bound for $D(s)$ by comparing values at two points. Subsection~\ref{sec:neutral-asymptotics} determines the coefficient of the remaining leading term and obtains a local quadratic expansion and an initial diameter bound.

Section~\ref{sec:decay-and-cone} extends the local estimates to the whole level set. We first compare the radii on different levels at a fixed meridian coordinate. Concavity then gives the logarithmic diameter bound. The curvature--diameter inequality from Subsection~\ref{sec:level-set-geometry} gives the scalar curvature upper bound. Finally, we compare distance with the potential to prove the ray limit and bound the volumes of level sets and geodesic balls, completing Theorem~\ref{thm:curvature-decay} and Corollary~\ref{cor:distance-volume}.

Section~\ref{sec:tip-comparison} studies the rescaled limits based at $p_\pm(s)$ and the asymptotics of $A_\pm(s)$ and $d_\pm(s)$. Using scalar curvature decay, we identify the Bryant limits, show that $m(s)$ and $A(s)$ are asymptotically equal, and compute the rates of change of the meridian lengths. The radius derivative estimate then gives matching lower bounds for curvature, completing Theorem~\ref{thm:tip-volume}. Corollaries~\ref{cor:four-dimensional} and~\ref{cor:four-dimensional-volume} record the precise four-dimensional curvature, length, and volume asymptotics obtained from~\cite{MMS26}.

\medskip
\noindent\textbf{Acknowledgement.}
The author thanks Professor Meng Zhu for his useful discussion and encouragement and  Professor Linfeng Zhou for his continued support and encouragement. He also thanks the geometry group at East China Normal University for their support and the seminar participants for helpful discussions. 

\noindent\textbf{Declaration of AI use.}
The author used ChatGPT 6-Astra (OpenAI) during the
preparation of the manuscript for language editing and exploratory calculations.
All mathematical arguments and computations were independently checked by the
author. The author takes full responsibility for the mathematical content of this paper.

\section{Preliminaries}\label{sec:preliminaries}

In this section, we recall gradient Ricci solitons, geometric limits of ancient Ricci flows, the orbit geometry of standard rotational actions, and the diffusion and coupling tools used in two-point comparisons. Our conventions are $\Delta=\operatorname{tr}_g\Hess$ and $\Ric-\Hess f=\lambda g$.

\subsection{Ricci Solitons}\label{subsec:ricci-solitons}

We first recall the soliton equation and its associated Ricci flow.

\begin{defi}\label{pre:def:soliton}
A \emph{Ricci soliton} is a Riemannian manifold $(M,g)$ equipped with a smooth vector field $X$ and a constant $\lambda$ such that
$$
\Ric-\dfrac{1}{2}\mathcal L_Xg=\lambda g.
$$
It is a \emph{gradient Ricci soliton} if $X=\nabla f$ for a smooth function $f$, called the potential; the equation then becomes
$$
\Ric-\Hess f=\lambda g.
$$
The soliton is \emph{shrinking}, \emph{steady}, or \emph{expanding} according as $\lambda>0$, $\lambda=0$, or $\lambda<0$.
\end{defi}

On a complete gradient Ricci soliton, $\nabla f$ is complete~\cite{Zha09comp}. Let $\Phi_t$ be generated by $-(1-2\lambda t)^{-1}\nabla f$, with $\Phi_0=\operatorname{id}$. The \emph{canonical Ricci flow} is $g(t)=(1-2\lambda t)\Phi_t^*g$ on the interval $1-2\lambda t>0$ containing zero~\cite[Sections~1 and~3.1]{Cao10}. In the steady case, $\Ric=\Hess f$, and the potential and scalar curvature satisfy the following identities.

\begin{lemma}[{\cite[Lemma~1.1]{Cao10}}]\label{pre:lem:hamilton}
Let $(M,g,f)$ be a connected gradient steady Ricci soliton with $\Ric=\Hess f$. Then
\begin{equation}\label{pre:eq:hamilton}
\Delta f=R,\qquad
\nabla R=-2\Ric(\nabla f,\cdot),\qquad
R+|\nabla f|^2=\textup{constant},
\end{equation}
and
\begin{equation}\label{pre:eq:scalar-drift}
\Delta R+\langle\nabla f,\nabla R\rangle=-2|\Ric|^2.
\end{equation}
\end{lemma}

For a complete steady soliton with $\Ric>0$ and a critical point $p$ of $f$, the constant in~\eqref{pre:eq:hamilton} is $R(p)>0$. Rescale $g$ and shift $f$ so that $R+|\nabla f|^2=1$ and $f(p)=0$. Then $0<R\leq1$ and $|\nabla f|\leq1$.

On a complete gradient steady soliton with $\Ric\geq0$, Hamilton's identity bounds $|\nabla f|$. Hence the flow $\Phi_t$ of $-\nabla f$ exists for every real $t$, and its canonical Ricci flow satisfies
\begin{equation}\label{pre:eq:canonical-flow}
g(t)=\Phi_t^*g,\qquad
\partial_tg(t)=\Phi_t^*(\mathcal L_{-\nabla f}g)
=-2\Phi_t^*\Hess f=-2\Ric_{g(t)}.
\end{equation}
A flow defined for all real times is \emph{eternal}; one defined for all negative times is \emph{ancient}.

Hamilton's trace Harnack theorem assumes nonnegative curvature operator~\cite{Ham93}. On a canonical steady flow, nonnegative Ricci curvature suffices.

\begin{lemma}[{\cite[Lemma~5.1 and Theorem~1.13]{MZent21}}]\label{pre:lem:trace-harnack}
Let $(M,g,f)$ be a complete gradient steady Ricci soliton with $\Ric=\Hess f\geq0$, and let $g(t)=\Phi_t^*g$ be its canonical flow. For every tangent vector $X$,
$$
\partial_tR-2\langle\nabla R,X\rangle+2\Ric(X,X)\geq0,
$$
with all quantities evaluated in $g(t)$. In particular, $\partial_tR\geq0$. The inequality is preserved under parabolic rescaling.
\end{lemma}

\begin{proof}
Set $f(t)=\Phi_t^*f$. Since $\Phi_t$ is generated by $-\nabla f$, Lemma~\ref{pre:lem:hamilton} gives
$$
\partial_tR=-\langle\nabla R,\nabla f(t)\rangle
=2\Ric(\nabla f(t),\nabla f(t)).
$$
Thus
$$
\partial_tR-2\langle\nabla R,X\rangle+2\Ric(X,X)
=2\Ric(X+\nabla f(t),X+\nabla f(t))\geq0.
$$
For the rescaled flow $\widetilde g(t)=c\,g(c^{-1}t)$, its Harnack expression at $X$ is $c^{-2}$ times the original expression at $cX$ and time $c^{-1}t$. Hence it has the same sign.
\end{proof}

Nonnegative sectional curvature means that $\Rm(X,Y,Y,X)\geq0$ for all tangent vectors $X,Y$. The curvature operator is the self-adjoint operator on $\Lambda^2TM$ whose quadratic form takes the value $\Rm(X,Y,Y,X)$ on $X\wedge Y$. Nonnegativity of this operator requires the quadratic form to be nonnegative on all of $\Lambda^2TM$. Nonnegative sectional curvature alone gives $|\Rm|\leq C_nR$. Hamilton's identity therefore bounds the curvature of a complete steady soliton with nonnegative sectional curvature, and of its canonical flow.

\begin{defi}\label{pre:def:noncollapsing}
An ancient Ricci flow $(M^n,g(t))_{t\leq0}$ is \emph{$\kappa$-noncollapsed on all scales} if there is $\kappa>0$ such that, for every $(x,t)$ and $\rho>0$,
$$
|\Rm|\leq\rho^{-2}\quad\text{on }B_{g(t)}(x,\rho)\times[t-\rho^2,t]
\quad\Longrightarrow\quad
\operatorname{Vol}_{g(t)}B_{g(t)}(x,\rho)\geq\kappa\rho^n.
$$
A \emph{$\kappa$-solution} is a complete ancient Ricci flow with this property, positive scalar curvature, nonnegative curvature operator, and bounded curvature on compact time intervals. Replacing nonnegative curvature operator by nonnegative sectional curvature gives a \emph{weak $\kappa$-solution}, as in~\cite[Definition~1.2]{MMS26}. A steady soliton is called noncollapsed when its canonical flow is $\kappa$-noncollapsed on all scales for some $\kappa>0$.
\end{defi}

The notions of noncollapsing and $\kappa$-solutions are due to Perelman; see~\cite[Definition~26.1 and Section~38]{KL08}.

The basic noncompact steady models are Hamilton's cigar in dimension two and the Bryant soliton in dimensions $n\geq3$. The cigar has positive curvature and approaches a cylinder of finite circumference at infinity. The Bryant soliton is the complete rotationally symmetric steady soliton on $\mathbb R^n$ with positive sectional curvature. It is unique up to scaling~\cite[Examples~1.4--1.5]{Cao10}. Its center of rotation is called the \emph{tip}. We write $\mathrm{Bry}^n$. Products with Euclidean factors give further examples, such as $\mathrm{Bry}^{n-1}\times\mathbb R$.

Round shrinking cylinders provide elementary shrinking models. For $n\geq4$, the product $\mathbb S^{n-2}\times\mathbb R^2$ carries the flow
\begin{equation}\label{pre:eq:cylinder}
g_{\mathrm{cyl}}(t)=-2(n-3)t\,g_{\mathbb S^{n-2}}+g_{\mathbb R^2},
\qquad t<0,
\end{equation}
where $g_{\mathbb S^{n-2}}$ is the unit round metric. The spherical factor shrinks to extinction at time zero, while the Euclidean factor remains fixed.

Lai constructed nonrotational gradient steady solitons on $\mathbb R^n$ with positive curvature operator and $\mathbb Z_2\times O(n-1)$ symmetry. These \emph{flying wings} are noncollapsed for $n\geq4$~\cite[Theorem~1.1 and Corollary~3.5]{Lai24}. Thus flying wings have positive sectional curvature but less symmetry than the Bryant soliton.

\subsection{Tangent Flows at Infinity}\label{subsec:tangent-flows}

Throughout this subsection, $(M^n,g(t))_{t\leq0}$ is a complete, connected ancient Ricci flow with bounded curvature on every compact time interval. Fix a space-time basepoint $(p,0)$. Time translation gives the definitions at other base times.

For pointed smooth Cheeger--Gromov--Hamilton convergence
$$
(M,g_i(t),x_i)\longrightarrow(M_\infty,g_\infty(t),x_\infty),
$$
choose connected relatively compact domains exhausting $M_\infty$ and time-independent embeddings into $M$ that send $x_\infty$ to $x_i$. The pulled-back metrics converge smoothly on compact space-time sets. For a point $y$ in the convergence domains, write $y_i\in M$ for its image under these embeddings. Smooth convergence of functions or tensor fields means smooth convergence after pullback by the same embeddings. In limit arguments we retain the original notation for these pullbacks. Hamilton's compactness theorem gives a convergent subsequence under uniform curvature bounds on compact time intervals and a positive lower bound on the injectivity radius at the basepoint at one time~\cite{Ham95compact}. On balls with bounded curvature, noncollapsing supplies a lower volume bound and hence the required injectivity-radius bound.

Parabolic rescaling changes the metric and time parameter by reciprocal factors. For a sequence $(x_i)$ with $d_{g(0)}(p,x_i)\to\infty$ and $R(x_i,0)>0$, normalize the basepoint curvature by setting
\begin{equation}\label{pre:eq:curvature-rescaling}
g_i(t)=R(x_i,0)g\bigl(R(x_i,0)^{-1}t\bigr),\qquad
R_{g_i(0)}(x_i)=1.
\end{equation}
The length scale is $R(x_i,0)^{-\frac{1}{2}}$. A pointed smooth subsequential limit is a \emph{curvature-scale limit}. A splitting $(N^{n-1}\times\mathbb R,h(t)+dz^2)$ is called a \emph{dimension reduction}, with reduced factor $N$. To study the flow as time tends to $-\infty$, we instead rescale by the inverse time elapsed from $(p,0)$. Perelman's reduced distance selects the basepoints for these rescalings.

\begin{defi}[{\cite[Section~7]{Per02}}]\label{pre:def:reduced-distance}
The \emph{reduced distance} from $(p,0)$ to $(x,-T)$, for $T>0$, is
\begin{equation}\label{pre:eq:reduced-distance}
\ell_{p,0}(x,T)=\dfrac{1}{2\sqrt{T}}\inf_\gamma
\int_0^T\sqrt{t}\,
\bigl(R_{g(-t)}(\gamma(t))+|\dot\gamma(t)|_{g(-t)}^2\bigr)\,dt,
\end{equation}
where the infimum is over piecewise smooth curves with $\gamma(0)=p$ and $\gamma(T)=x$. The point $(x,-T)$ is an \emph{$\ell$-center} of $(p,0)$ if $\ell_{p,0}(x,T)\leq \dfrac{n}{2}$.
\end{defi}

Perelman's reduced-distance estimate gives an $\ell$-center at every time $-T<0$~\cite[Section~7]{Per02}; see also~\cite[Section~2.3]{CMZ21}. The weight $\sqrt{t}$ and factor $T^{-\frac{1}{2}}$ make reduced distance invariant under parabolic rescaling. For the canonical flow of a steady soliton, the isometry $\Phi_{-T}:(M,g(-T))\to(M,g)$ sends $\Phi_T(x)$ to $x$. Thus the reduced distance written in the fixed metric $g$ is $\lambda(x,T)=\ell_{p,0}(\Phi_T(x),T)$; see~\cite[Section~2.1]{BCMZ23}.

The conjugate heat kernel describes backward evolution by probability measures. Let $K_T(x)=K(p,0;x,-T)$ be the fundamental solution of the conjugate heat equation, and set
$$
d\nu_{p,0;-T}(x)=K_T(x)\,d\operatorname{vol}_{g(-T)}(x).
$$
In backward time, the kernel and its associated measures satisfy
$$
\partial_TK_T=\Delta_{g(-T)}K_T-R_{g(-T)}K_T,
\qquad
\nu_{p,0;-T}(M)=1,\qquad
\nu_{p,0;-T}\rightharpoonup\delta_p\quad(T\downarrow0).
$$
These identities hold on complete flows with bounded curvature on compact time intervals~\cite[Appendix~A]{Bam21}.

\begin{defi}[{\cite[Definition~5.1]{Bam20}}]\label{pre:def:nash-entropy}
The \emph{pointed Nash entropy} at $(p,0)$ and scale $T>0$ is
\begin{equation}\label{pre:eq:nash-entropy}
\mathcal N_{p,0}(T)
=-\int_M K_T\log\bigl((4\pi T)^{\frac{n}{2}}K_T\bigr)\,d\operatorname{vol}_{g(-T)}-\dfrac{n}{2}.
\end{equation}
The ancient flow has \emph{bounded Nash entropy} if $\inf_{T>0}\mathcal N_{p,0}(T)>-\infty$ for some space-time basepoint.
\end{defi}

\begin{defi}\label{pre:def:heat-center}
For $H>0$, a point $(z,-T)$ is an \emph{$H$-center} of $(p,0)$ if
\begin{equation}\label{pre:eq:heat-center}
\int_M d_{g(-T)}(z,x)^2\,d\nu_{p,0;-T}(x)\leq HT.
\end{equation}
The dimensional constant used for Ricci flow is
$$
H_n=\dfrac{(n-1)\pi^2}{2}+4.
$$
\end{defi}

For $H=H_n$, this is~\cite[Definition~3.10]{Bam20}; for general $H$, see~\cite[Section~2.6]{CMZ21}. An $H_n$-center exists at each negative time~\cite[Proposition~3.12]{Bam20}, including in the complete noncompact case~\cite[Appendix~A]{Bam21}. The bound~\eqref{pre:eq:heat-center} implies $\nu_{p,0;-T}(M\setminus B_{g(-T)}(z,L\sqrt{T}))\leq H L^{-2}$ for every $L>0$. Thus most of the heat-kernel mass lies within a distance comparable to $\sqrt{T}$ from $z$.

\begin{defi}\label{pre:def:asymptotic-shrinker}
A complete gradient shrinking soliton, represented by its canonical flow on $t<0$, is an \emph{asymptotic shrinker} of $g(t)$ if there are $T_i\to\infty$ and $\ell$-centers $(x_i,-T_i)$ of $(p,0)$ such that
\begin{equation}\label{pre:eq:asymptotic-shrinker}
\bigl(M,T_i^{-1}g(T_it),(x_i,-1)\bigr)
\longrightarrow
\bigl(M_\infty,g_\infty(t),(x_\infty,-1)\bigr),\qquad t<0,
\end{equation}
in the pointed smooth Cheeger--Gromov--Hamilton sense, with the shrinking soliton on the right.
\end{defi}

Perelman introduced asymptotic shrinkers for $\kappa$-solutions~\cite[Proposition~11.2]{Per02}. More generally, suppose that an ancient flow satisfies
$$
\Ric\geq0,\qquad |\Rm|\leq\Lambda R,\qquad
\partial_tR-2\langle\nabla R,X\rangle+2\Ric(X,X)\geq0
$$
for some $\Lambda\geq1$ and every tangent vector $X$. In this class, noncollapsing is equivalent to a uniform lower bound for Nash entropy~\cite[Theorems~1.9 and~1.13]{MZent21}. Under noncollapsing, every sequence of backward time scales with associated $\ell$-centers admits a subsequence converging to an asymptotic shrinker~\cite[Remarks~A.3--A.4 and Theorem~A.6]{CMZ25}. Complete noncollapsed gradient steady solitons with nonnegative sectional curvature satisfy these assumptions.

To keep the original space-time basepoint under rescaling, record its conjugate heat-kernel measures. Bamler's metric-flow framework records the metric on each time slice and the transition heat-kernel measures between slices. A \emph{metric flow pair} also specifies probability measures of full support at almost every time. Propagating these measures backward by the transition kernels gives the specified measures at earlier times.

To define $\mathbb F$-convergence, embed the time slices isometrically into common metric spaces and couple their probability measures. After excluding sets of times whose measures tend to zero, the transition measures converge in averaged $1$-Wasserstein distance. This distance is the infimum of the mean transport distance over all couplings. We use convergence on finite time intervals as in~\cite[Sections~5--6]{Bam23}; see also~\cite[Section~2.7]{CMZ21}.

\begin{defi}[{\cite[Definition~2.17]{CMZ21}}]\label{pre:def:tangent-flow}
A \emph{tangent flow at infinity} based at $(p,0)$ is a metric flow pair $(\mathcal X,(\mu_t)_{t<0})$ arising, for some sequence $T_i\to\infty$, as the $\mathbb F$-limit
$$
\left((M,T_i^{-1}g(T_it))_{t\leq0},
       (\nu_{p,0;T_it})_{t<0}\right)
\xrightarrow{\mathbb F}
\left(\mathcal X,(\mu_t)_{t<0}\right),
$$
on every finite time interval in $(-\infty,0]$. The limit metric flow is defined over $(-\infty,0]$, while the distinguished conjugate heat flow is recorded for $t<0$.
\end{defi}

The measures $\nu_{p,0;T_it}$ have total mass one. Relative to the volume forms of $T_i^{-1}g(T_it)$, their densities are $T_i^{\frac{n}{2}}K(p,0;\cdot,T_it)$. If the rescalings based at $\ell$-centers in~\eqref{pre:eq:asymptotic-shrinker} have a complete smooth limit, then that limit is a gradient shrinking soliton by Chan--Ma--Zhang~\cite[Theorem~1.1]{CMZ21}. The corresponding $\mathbb F$-limit is this asymptotic shrinker, with probability measures determined by its potential.

The large-scale geometry of a fixed Riemannian metric is described by pointed Gromov--Hausdorff convergence: after rescaling, distances converge on bounded balls.

\begin{defi}\label{pre:def:metric-cone}
A \emph{metric cone} over a compact metric space $(Y,d_Y)$ with diameter at most $\pi$ is the quotient
$$
C(Y)=([0,\infty)\times Y)/(\{0\}\times Y)
$$
with vertex $v$ and distance
$$
d_{C(Y)}\bigl((r,y),(s,z)\bigr)^2
=r^2+s^2-2rs\cos d_Y(y,z).
$$
For a complete noncompact Riemannian manifold $(M,g)$, a pointed limit
$$
(M,L_i^{-2}g,p)\longrightarrow(C(Y),v),\qquad L_i\to\infty,
$$
in the Gromov--Hausdorff sense is called a \emph{metric asymptotic cone} of $(M,g)$.
\end{defi}

For a complete noncompact manifold with nonnegative sectional curvature, every sequence $L_i\to\infty$ gives the same metric asymptotic cone~\cite[Appendix~G]{KL08}. If $Y$ is a single point, the cone is a ray. These rescalings use a fixed metric; tangent flows at infinity also rescale time and record heat-kernel measures.

\subsection{Geometry of \texorpdfstring{$O(n-1)$}{O(n-1)}-Symmetric Steady Gradient Ricci Solitons}\label{subsec:symmetry-geometry}

The soliton equation makes the potential strictly convex when $\Ric>0$. Cao recorded the resulting Euclidean topology when the curvature is bounded and the scalar curvature attains its maximum~\cite[Proposition~4.1]{Cao06geom}. Carrillo--Ni obtained a linear lower bound for the potential~\cite[Lemma~6.1]{CN09}. Cao--Chen gave two-sided linear bounds and used properness and convexity to identify the manifold with $\mathbb R^n$~\cite[Proposition~2.3]{CaCh12}. The normalized gradient flow also identifies the positive levels with one another. Deng--Zhu showed that each is diffeomorphic to $\mathbb S^{n-1}$~\cite{DZpin21}. We collect these conclusions in the following form.

\begin{lemma}\label{pre:lem:proper}
Let $(M^n,g,f)$ be a complete, connected gradient steady Ricci soliton with $\Ric>0$ and a critical point $p$ of $f$. Normalize $f(p)=0$ and $R+|\nabla f|^2=1$, and write $r(x)=d_g(p,x)$. Then the following conclusions hold.
\begin{enumerate}
\item[\textup{(i)}] The point $p$ is the unique critical point, $f$ is proper, and there exist constants $c,C,s_0>0$ such that
\begin{equation}\label{hd:eq:proper}
cr-C\leq f\leq r\quad\text{on }M,\qquad
c\leq |\nabla f|\leq1\quad\text{on }\{f\geq s_0\}.
\end{equation}
\item[\textup{(ii)}] The manifold $M$ is diffeomorphic to $\mathbb R^n$, and each positive level $\Sigma_s=\{f=s\}$ is a compact regular hypersurface diffeomorphic to $\mathbb S^{n-1}$.
\end{enumerate}
\end{lemma}

\begin{proof}
\textup{(i)} Along any unit-speed geodesic $\gamma$ from $p$, we have
$$
\dfrac{d^2}{dt^2}f(\gamma(t))=\Ric(\dot\gamma(t),\dot\gamma(t))>0,
\qquad \left.\dfrac{d}{dt}f(\gamma(t))\right|_{t=0}=0.
$$
Consequently, $p$ is the unique critical point and the global minimizer of $f$. On the closed unit ball about $p$, the smallest Ricci eigenvalue has a positive minimum $c$. Along a minimizing geodesic, integration over $0\leq t\leq1$ gives $(f\circ\gamma)'(1)\geq c$. Convexity then gives $(f\circ\gamma)'(t)\geq c$ for every $t\geq1$. Integrating again yields $f\geq cr-C$, and the derivative bound gives $|\nabla f|\geq c$ outside this ball. The upper bounds in~\eqref{hd:eq:proper} follow from $|\nabla f|\leq1$. Every sublevel set is closed and bounded, hence compact by completeness. Thus $f$ is proper. Since $p$ is the only critical point, every positive level is compact and regular.

\textup{(ii)} Take Morse coordinates $v$ centered at $p$ on a neighborhood $U$, so that $f=|v|^2$ there. By properness, every sequence with $f$ tending to zero has a subsequence converging to $p$, the unique minimizer. Thus $\{f\leq\varepsilon\}\subset U$ for all sufficiently small $\varepsilon>0$, and the entire level $\Sigma_\varepsilon$ is the coordinate sphere $|v|=\sqrt{\varepsilon}$. On $M\setminus\{p\}$ we have
$$
df\left(\dfrac{\nabla f}{|\nabla f|^2}\right)=1.
$$
For $0<a<b$, the band $f^{-1}([a,b])$ is compact and contains no critical point. The normalized gradient flow therefore takes $\Sigma_a$ to $\Sigma_b$ in time $b-a$, and the backward flow from every point of $\Sigma_b$ gives its smooth inverse. For any $s>0$ we may take $b=s$ and $a=\varepsilon$ sufficiently small, so $\Sigma_s\cong\mathbb S^{n-1}$. A cutoff in $f$ joins this field to the radial field in Morse coordinates, normalized in the same way. This extends the Morse chart to a diffeomorphism $M\cong\mathbb R^n$ that is smooth at $p$.
\end{proof}
\begin{rmk}\label{pre:rmk:deng-hao-topology}
At $p$, Hamilton's identity gives $R(p)=\max_M R=1$. Cao--Cui~\cite[Proposition~2.2]{CaCu20} state the same linear growth bounds in this normalization. Chan--Ma--Zhang obtain linear growth under $\Ric\geq0$ when the critical set is nonempty and compact~\cite[Propositions~3.1 and~3.3]{CMZ25}. Under \textup{(H1)--(H2)}, Deng--Hao~\cite[Theorem~1.3]{DH26} also obtain $M\cong\mathbb R^n$ without assuming a critical point or symmetry.
\end{rmk}

We next recall the curvature estimates, compactness, and dimension reduction established by Chan--Ma--Zhang. Zhao--Zhu independently proved the splitting in part~\textup{(iii)} under curvature assumptions outside a compact set~\cite[Proposition~1.2]{ZZ23dim}.

\begin{lemma}[Chan--Ma--Zhang~{\cite{CMZ25}}]\label{pre:lem:cmz}
Let $(M^n,g,f)$ be a complete, connected, nonflat, noncollapsed gradient steady Ricci soliton with nonnegative sectional curvature. Let $g(t)$ be its canonical flow, fix $p\in M$, and set $r(x)=d_g(p,x)$.
\begin{enumerate}
\item[\textup{(i)}] For every integer $j\geq0$, there is $C_j>0$ such that
\begin{equation}\label{hd:eq:derivatives}
|\nabla^j\Rm|\leq C_jR^{1+\frac{j}{2}}
\end{equation}
on $M$. There is an increasing function $\omega:[0,\infty)\to[0,\infty)$ such that
\begin{equation}\label{sec2:eq:long-range}
R(y)\leq R(x)\,\omega\bigl(R(x)d_g(x,y)^2\bigr)
\qquad(x,y\in M).
\end{equation}
The constants and $\omega$ depend only on the fixed geometric data.
\item[\textup{(ii)}] For every sequence $(x_i)$ in $M$, put $R_i=R(x_i)$. The flows
$$
\bigl(M,R_i g(R_i^{-1}t),x_i\bigr),\qquad t\in(-\infty,0],
$$
have a subsequence converging in the pointed smooth Cheeger--Gromov--Hamilton sense to a complete noncollapsed ancient flow $(M_\infty,g_\infty(t),x_\infty)$. The limit has nonnegative sectional curvature and $R_{g_\infty(0)}(x_\infty)=1$. Write $R_\infty(y,t)=R_{g_\infty(t)}(y)$. For every $y\in M_\infty$, $t\leq0$, and $X\in T_yM_\infty$, it satisfies
\begin{equation}\label{pre:eq:limit-harnack}
\partial_tR_\infty
-2\langle\nabla^{g_\infty(t)}R_\infty,X\rangle_{g_\infty(t)}
+2\Ric_{g_\infty(t)}(X,X)\geq0.
\end{equation}
Taking $X=0$ gives
\begin{equation}\label{pre:eq:limit-harnack-zero}
\partial_tR_\infty(y,t)\geq0,\qquad
R_\infty(y,t)\leq R_\infty(y,0)\quad(t\leq0).
\end{equation}
\item[\textup{(iii)}] If $r(x_i)\to\infty$, the limit splits as
$$
\bigl(M_\infty,g_\infty(t),x_\infty\bigr)
=\bigl(N^{n-1}\times\mathbb R,h(t)+dz^2,(y_\infty,0)\bigr),
$$
where $(N,h(t))$ is a complete noncollapsed ancient flow.
\end{enumerate}
\end{lemma}

\begin{proof}
The canonical flow is complete and has bounded curvature by Hamilton's identities and $|\Rm|\leq C_nR$. It satisfies the trace Harnack inequality by Lemma~\ref{pre:lem:trace-harnack}. Noncollapsing gives a uniform lower bound for the pointed Nash entropy~\cite[Remarks~A.3--A.4]{CMZ25}. These are the hypotheses of~\cite[Appendix~A]{CMZ25}.

\textup{(i)} The derivative and distance estimates are given in~\cite[Corollary~A.9 and Theorem~A.10]{CMZ25}.

\textup{(ii)} The compactness assertion follows from~\cite[Theorem~A.2]{CMZ25}. Smooth convergence preserves nonnegative sectional curvature, while the normalization gives scalar curvature one at the basepoint. To obtain~\eqref{pre:eq:limit-harnack}, apply Lemma~\ref{pre:lem:trace-harnack} to each rescaled flow. For $X\in T_yM_\infty$, apply the inequality to its image under the differential of the convergence embedding, then pull back. The scalar curvature, its time derivative and gradient, and the Ricci tensor converge on compact space-time sets. Passing to the limit gives~\eqref{pre:eq:limit-harnack}. Taking $X=0$ and integrating at a fixed $y$ gives~\eqref{pre:eq:limit-harnack-zero}.

\textup{(iii)} For basepoints with $r(x_i)\to\infty$, the splitting is~\cite[Theorem~1.2]{CMZ25}.
\end{proof}

The potential also relates curvature to distance. Along its normalized gradient flow, the soliton identities bound the growth of $R^{-1}$. Deng--Zhu proved an inverse-distance scalar curvature lower bound for noncollapsed steady solitons with nonnegative curvature operator, positive Ricci curvature, and a critical point of the potential~\cite[Theorem~2.5]{DZ20}. Chan--Chow--Ma--Zhang state the result under the assumptions $\Ric>0$, $|\Rm|\leq CR$, noncollapsing, and the existence of a critical point~\cite[Theorem~2.6]{CCMZ23lower}. Under \textup{(H1)}, nonnegative sectional curvature gives the required bound $|\Rm|\leq C_nR$.

\begin{lemma}\label{pre:lem:scalar-lower-bound}
Assume \textup{(H1)}, \textup{(H2)}, and \textup{(H4)}, with the normalization in Lemma~\ref{pre:lem:proper}. There is a constant $c>0$ such that
\begin{equation}\label{hd:eq:lower-R}
R\geq\dfrac{c}{1+f}\geq\dfrac{c}{1+r}
\end{equation}
on $M$.
\end{lemma}

\begin{proof}
Lemma~\ref{pre:lem:hamilton} and the second derivative bound in~\eqref{hd:eq:derivatives} give
\begin{equation}\label{hd:eq:radial-Ric}
\nabla R=-2\Ric(\nabla f,\cdot),\qquad
0\leq2\Ric(\nabla f,\nabla f)
=\Delta_MR+2|\Ric|^2\leq CR^2.
\end{equation}
Here $|\Delta_MR|\leq CR^2$ follows by contracting the estimate for $\nabla^2\Rm$. Choose $s_0>0$ so that $|\nabla f|$ is bounded below on $\{f\geq s_0\}$. Along the flow of $\dfrac{\nabla f}{|\nabla f|^2}$,
$$
\dfrac{d}{ds}\dfrac{1}{R}
=\dfrac{2\Ric(\nabla f,\nabla f)}{|\nabla f|^2R^2}\leq C.
$$
Every point with $f\geq s_0$ can be joined to $\Sigma_{s_0}$ by this flow. Since the level is compact and $R>0$, integration yields
$$
\dfrac{1}{R(x)}\leq\max_{\Sigma_{s_0}}\dfrac{1}{R}+C\bigl(f(x)-s_0\bigr).
$$
The positive minimum of $R$ on $\{f\leq s_0\}$ extends the bound to all of $M$. Since $f\leq r$, this proves~\eqref{hd:eq:lower-R}.
\end{proof}

We now turn to the geometry of the symmetry action in dimension $n\geq4$. Lai describes the standard $O(n-1)\times\mathbb Z_2$-action in the construction of flying wings~\cite[Section~2.1]{Lai24}; see also Chow~\cite[Sections~7.3.3--7.3.4]{Chow23}. We first specify the action.

\begin{defi}\label{pre:def:standard-symmetry}
An isometric $O(n-1)$-action on $(M^n,g)$ is called standard if it is equivariantly diffeomorphic to the action on $\mathbb R\oplus\mathbb R^{n-1}$ that is trivial on the first factor and standard on the second. A standard $O(n-1)\times\mathbb Z_2$-action is defined in the same way, with $\mathbb Z_2$ acting by reflection on the first factor.
\end{defi}

The invariant potential connects this definition with the geometry of the soliton. The construction in Lemma~\ref{pre:lem:proper} extends the action on $T_pM$ to the whole manifold and to each positive level.

\begin{lemma}\label{pre:lem:equivariant-topology}
Let $(M^n,g,f)$ satisfy the assumptions of Lemma~\ref{pre:lem:proper}. Suppose that an isometric $O(n-1)$-action fixes $p$ and acts on $T_pM\cong\mathbb R\oplus\mathbb R^{n-1}$ trivially on the first factor and by the standard representation on the second. Then the following statements hold.
\begin{enumerate}
\item[\textup{(i)}] The potential $f$ is invariant under the action.
\item[\textup{(ii)}] The action on $M$ is standard, and each positive level $\Sigma_s$ is equivariantly diffeomorphic to $\mathbb S^{n-1}$ with its standard $O(n-1)$-action.
\end{enumerate}
\end{lemma}

\begin{proof}
\textup{(i)} For $h\in O(n-1)$, the soliton equation and the isometry property give $\Hess(f\circ h-f)=0$. Hence $\nabla(f\circ h-f)$ is parallel. A parallel vector lies in the kernel of the Ricci tensor, so $\Ric>0$ implies $\nabla(f\circ h-f)=0$. Evaluating at $p$ shows that $f\circ h=f$; compare~\cite[Lemma~2.6]{MMS26}.

\textup{(ii)} Apply the equivariant Morse lemma at $p$. The normalized gradient field, the radial field in these coordinates, and the cutoff used in Lemma~\ref{pre:lem:proper} are invariant. The resulting global parametrization is therefore equivariant and gives
$$
M\cong\mathbb R\oplus\mathbb R^{n-1}
$$
with the stated action and identifies each positive level with the standard sphere.
\end{proof}

For a complete metric with a standard $O(n-1)$-action, the axis $\Gamma=\operatorname{Fix}(O(n-1))$ is a complete geodesic diffeomorphic to $\mathbb R$. The quotient map identifies $\Gamma$ with the boundary of $B=M/O(n-1)$. The principal orbits are round spheres, and on the interior of $B$ we have
\begin{equation}\label{sec2:eq:warped-product}
g=g_B+\phi^2g_{\mathbb S^{n-2}},
\end{equation}
where $g_{\mathbb S^{n-2}}$ is the unit round metric and $\phi$ is the orbit radius. Doubling $B$ across the axis gives a complete totally geodesic surface in $M$.

On $M\setminus\Gamma$, the tangent spaces to the principal orbits form the rank-$(n-2)$ distribution
$$
\mathcal V_x=T_x\bigl(O(n-1)\cdot x\bigr),\qquad x\in M\setminus\Gamma.
$$
We call $\mathcal V^\perp$ the horizontal distribution and write
$$
\Pi:T(M\setminus\Gamma)\longrightarrow\mathcal V
$$
for the $g$-orthogonal projection. Both distributions and $\Pi$ are unchanged by a constant rescaling of $g$.

The principal isotropy group $O(n-2)$ acts in the standard way on the orbit tangent space and fixes its two-dimensional normal space. Hence the metric has no mixed terms, and each orbit metric is round. The two-dimensional component of the $O(n-2)$-fixed set is complete and totally geodesic. The axis divides this surface into two halves, each identified isometrically with $B$. This proves~\eqref{sec2:eq:warped-product}. Near the axis, the warping function extends as a smooth odd function in a signed normal coordinate on this surface. Thus $\phi^2$ extends as a smooth even function, as does every smooth invariant function.

Under the assumptions of Lemma~\ref{pre:lem:equivariant-topology}, orient $\Gamma$ and label its two branches from $p$ by $-$ and $+$. Since $f$ is proper and strictly convex along $\Gamma$, with its minimum at $p$, each branch meets $\Sigma_s$ in exactly one point for every $s>0$. Denote these points by $p_-(s)$ and $p_+(s)$ and their scalar curvatures by $A_\pm(s)=R(p_\pm(s))$.

Fix one half of the totally geodesic surface above, bounded by $\Gamma$. The quotient map identifies this half isometrically with $B$. Its intersection with $\Sigma_s$ is the meridian $\sigma_s$: it projects isometrically onto the interval $C_s=\Sigma_s/O(n-1)$ and meets each principal orbit once and orthogonally. We orient $\sigma_s$ from $p_-(s)$ to $p_+(s)$. In~\eqref{sec2:eq:warped-product}, this amounts to fixing one point of the sphere factor $\mathbb S^{n-2}$ for all $s$.

If the action extends to the standard $O(n-1)\times\mathbb Z_2$-action, the additional reflection reverses the fixed axis. Its fixed-point set is a totally geodesic hypersurface with a rotationally symmetric induced metric. This hypersurface meets the axis orthogonally at the unique common fixed point. The induced reflection of $B$ preserves $\phi$.

When sectional curvature is nonnegative, the horizontal, mixed, and vertical sectional curvatures give
\begin{equation}\label{hd:eq:concavity-base}
K_B\geq0,\qquad \Hess_B\phi\leq0,\qquad |\nabla\phi|\leq1,
\end{equation}
where derivatives are taken in $g_B$, whose Gaussian curvature is $K_B$.

For a soliton as in Lemma~\ref{pre:lem:equivariant-topology} with nonnegative sectional curvature, retain the normalization in Lemma~\ref{pre:lem:proper}. The horizontal and vertical parts of the soliton equation give
\begin{equation}\label{hd:eq:hessu}
\Hess_Bf=K_Bg_B-\dfrac{n-2}{\phi}\Hess_B\phi,
\end{equation}
\begin{equation}\label{hd:eq:fiber}
(n-3)(1-|\nabla\phi|^2)-\phi\Delta_B\phi
=\phi\langle\nabla f,\nabla\phi\rangle,
\end{equation}
and hence
\begin{equation}\label{hd:eq:Luq}
\begin{aligned}
\Delta_B(\phi^2)+\langle\nabla f,\nabla(\phi^2)\rangle
&=2(n-3)-2(n-4)|\nabla\phi|^2,\\
\Delta_Bf+|\nabla f|^2
&=1-\dfrac{n-2}{\phi}\langle\nabla f,\nabla\phi\rangle.
\end{aligned}
\end{equation}
Here $\Ric_{\rm orb}$ denotes the Ricci curvature in $g$ of a unit vector tangent to a sphere orbit. In particular,
\begin{equation}\label{hd:eq:lift}
\begin{aligned}
\Ric_{\rm orb}&=\dfrac{\langle\nabla f,\nabla\phi\rangle}{\phi}>0,
\qquad (n-2)\Ric_{\rm orb}\leq R,\\
\Delta_Mw&=\Delta_Bw+\dfrac{n-2}{\phi}\langle\nabla\phi,\nabla w\rangle
\end{aligned}
\end{equation}
for every invariant function $w$. Expand $\Delta_B(\phi^2)$ and use $\Delta_Mf=R$ to obtain~\eqref{hd:eq:Luq}. The term $-2(n-4)|\nabla\phi|^2$ in the equation for $\phi^2$ vanishes when $n=4$.

The standard warped product formulas~\cite[Lemmas~7.3--7.4]{BO69} also give the following identities for $\mathcal V$ and $\Pi$. All identities hold on $M\setminus\Gamma$, with the connection and tensor norms taken in $g$. For a horizontal vector field $X$ and vector fields $U,V$ tangent to the sphere orbits,
\begin{equation}\label{pre:eq:orbit-projection}
\begin{aligned}
\nabla_X\Pi&=0,\\
(\nabla_U\Pi)X&=-X(\log\phi)U,\\
(\nabla_U\Pi)V&=-g(U,V)\nabla\log\phi.
\end{aligned}
\end{equation}
Consequently,
\begin{equation}\label{pre:eq:orbit-projection-norm}
|\nabla\Pi|^2=2(n-2)\dfrac{|\nabla\phi|^2}{\phi^2}.
\end{equation}
For orthonormal $X,Y\in\mathcal V^\perp$ and $U,V\in\mathcal V$, the sectional curvatures are
\begin{equation}\label{pre:eq:orbit-sectional-curvatures}
\begin{aligned}
\sec_g(X,Y)&=K_B,\qquad
\sec_g(X,U)=-\dfrac{\Hess_B\phi(X,X)}{\phi},\\
\sec_g(U,V)&=\dfrac{1-|\nabla\phi|^2}{\phi^2}.
\end{aligned}
\end{equation}

\begin{rmk}\label{pre:rmk:positive-operator}
A complete connected gradient steady Ricci soliton of dimension $n\geq4$ with nonnegative sectional curvature, positive Ricci curvature, and a standard $O(n-1)$ action has positive definite curvature operator at every point. In particular, this holds under \textup{(H1)}, \textup{(H4)}, and \textup{(O)}.

Let $\mathcal R$ denote the curvature operator. Away from $\Gamma$, choose an orthonormal horizontal frame that diagonalizes $\Hess_B\phi$ and complete it by an orthonormal frame tangent to the sphere orbit. The warped product formulas~\cite[Lemmas~7.3--7.4]{BO69} make $\mathcal R$ diagonal in the induced basis of $\Lambda^2TM$, with the sectional curvatures in~\eqref{pre:eq:orbit-sectional-curvatures} as eigenvalues. Hence $\mathcal R\geq0$ off $\Gamma$, and continuity gives the same conclusion on $\Gamma$.

The canonical flow also has nonnegative curvature operator, since each time slice is isometric to the soliton. Apply Hamilton's strong maximum principle on the time interval $[-1,0]$~\cite[Theorem~8.3]{Ham86}; see also~\cite[Theorem~A.7]{KL08}. At time zero, the image of $\mathcal R$ is a parallel subbundle and, when identified with skew-adjoint endomorphisms, is closed under commutators. Fix $x\in\Gamma$ and choose an orthonormal basis $e_0,e_1,\ldots,e_{n-1}$ with $e_0$ tangent to $\Gamma$. The standard tangent representation gives $\mathcal R_x(e_0\wedge e_i)=a(e_0\wedge e_i)$ for $1\leq i\leq n-1$, where
$$
a=\dfrac{\Ric(e_0,e_0)}{n-1}>0.
$$
Thus every $e_0\wedge e_i$ belongs to the image. Since
$$
[e_0\wedge e_i,e_0\wedge e_j]=\pm e_i\wedge e_j
\qquad(i\neq j),
$$
the image contains all basis two-forms and is therefore $\Lambda^2T_xM$. Its rank is constant on the connected manifold, so $\mathcal R$ is positive definite everywhere.
\end{rmk}

\subsection{Diffusions and Coupling}\label{subsec:diffusions}

On a closed Riemannian manifold, the heat equation averages its initial data against the heat kernel $p_t(x,y)$. For a fixed starting point $x$, the measure $p_t(x,y)\,dV_g(y)$ gives the distribution of the position of a Brownian path at time $t$. The same path can be observed when it first leaves a domain.
The distribution of the exit point provides a representation of harmonic functions in terms of their boundary values, as Kakutani showed for planar domains~\cite{Kak44}. Mirafzali--Marinescu discuss the relation between path measures, distributions at a fixed time, and Riemannian heat kernels in~\cite[Sections~3.1 and~17]{MMdiff26}.

Comparing two Brownian paths also gives geometric estimates. Kendall~\cite{Ken86} used this method to prove that bounded harmonic functions are constant on complete connected manifolds with nonnegative Ricci curvature. Cranston~\cite{Cra91} obtained local gradient estimates by controlling whether the paths meet before leaving a domain. Such a comparison estimates differences between values of solutions to elliptic equations.

\begin{defi}\label{pre:def:probability}
A probability space $(\Omega,\mathcal F,\mathbb P)$ consists of a set of outcomes, a $\sigma$-algebra of events in that set, and a countably additive nonnegative measure of total mass one. The $\sigma$-algebra contains $\Omega$ and is closed under complements and countable unions.
A real random variable is a function $\xi$ on $\Omega$ such that $\{\xi\in B\}\in\mathcal F$ for every Borel set $B\subset\mathbb R$. For an event $E$ and an integrable real random variable $\xi$, the probability of $E$ and the expectation of $\xi$ are
\begin{equation}\label{pre:eq:probability-expectation}
\mathbb P(E)=\int_\Omega\mathbf1_E\,d\mathbb P,
\qquad
\mathbb E\xi=\int_\Omega \xi\,d\mathbb P,
\end{equation}
where $\mathbf1_E$ equals one on $E$ and zero elsewhere. For $\xi\geq0$ the same integral may be infinite. The law of $\xi$ assigns to each Borel set $B$ the probability $\mathbb P(\xi\in B)$. The same definition of law applies to a random point of $M$. An event occurs almost surely if its probability is one.
\end{defi}

For paths defined for all $t\geq0$, take $\Omega=C([0,\infty),M)$ with its Borel $\sigma$-algebra for uniform convergence on compact time intervals. Each outcome $\omega$ is a path.
Evaluation gives the random point $X_t(\omega)=\omega(t)$, and the family $(X_t)_{t\geq0}$ is the coordinate process. Thus $h(X_t)$ evaluates a fixed function $h$ at a random point. For an open set $D$ containing $x$, the first exit time is
$$
\tau_D(\omega)=\inf\{t\geq0:\omega(t)\notin D\},\qquad \inf\varnothing=\infty.
$$
The event $\{X_t\in D\}$ means that the point lies in $D$ at time $t$. The event $\{\tau_D>t\}$ means that the path stays in $D$ throughout $[0,t]$.

Let $\mathcal F_t$ denote the $\sigma$-algebra generated by observations up to time $t$, with null events included. We take its right-continuous extension, so that $\mathcal F_t=\bigcap_{u>t}\mathcal F_u$. The increasing family $(\mathcal F_t)$ is the filtration.
A process is adapted if its value at each $t$ is $\mathcal F_t$-measurable. A stopping time $\tau$ satisfies $\{\tau\leq t\}\in\mathcal F_t$ for each $t$, as $\tau_D$ does. We write $t\wedge\tau=\min\{t,\tau\}$.

For integrable $\xi$, the conditional expectation $\mathbb E[\xi\mid\mathcal F_s]$ is the $\mathcal F_s$-measurable random variable whose integral over each event in $\mathcal F_s$ equals that of $\xi$. It is unique up to an event of probability zero. An adapted process $N$ with integrable values is a martingale if $\mathbb E[N_t\mid\mathcal F_s]=N_s$ for $s\leq t$.
For a supermartingale this conditional expectation is at most $N_s$. A local martingale becomes a martingale when stopped along a sequence of stopping times increasing to its lifetime. A nonnegative local martingale on a fixed time interval is a supermartingale.

\begin{defi}\label{pre:def:diffusion}
Let $Z$ be a smooth vector field on a fixed Riemannian manifold $(M,g)$. A diffusion with generator $\mathcal A=\Delta+\langle Z,\nabla\,\cdot\,\rangle$ is a continuous adapted process $X$ such that, for every $h\in C_c^\infty(M)$,
\begin{equation}\label{pre:eq:diffusion-martingale}
N^h_t=h(X_t)-h(X_0)-\int_0^t\mathcal Ah(X_s)\,ds
\end{equation}
is a local martingale up to the lifetime of $X$. The lifetime is the limit of the exit times from a relatively compact exhaustion of $M$. The diffusion is nonexplosive if this limit is almost surely infinite for every starting point.
\end{defi}

The generator and the starting point $x$ determine the path law $\mathbb P_x$ up to the lifetime~\cite[Theorems~1.3.4 and~1.3.6]{Hsu02}. Write $\mathbb E_x$ for its expectation. For a nonexplosive diffusion let $k_t(x,y)$ be its transition density relative to Riemannian volume. For a Borel set $D$ and a bounded Borel function $h$,
\begin{equation}\label{pre:eq:heat-representation}
\begin{aligned}
\mathbb P_x(X_t\in D)&=\int_D k_t(x,y)\,dV_g(y),\\
P_t h(x):=\mathbb E_x h(X_t)&=\int_M k_t(x,y)h(y)\,dV_g(y).
\end{aligned}
\end{equation}
For smooth compactly supported initial data, $P_t h$ solves $\partial_t P_t h=\mathcal A P_t h$ with $P_0 h=h$. Given the path up to time $s$, the conditional expectation of $h(X_{s+t})$ is $P_t h(X_s)$. This is the Markov property. The same rule holds at an almost surely finite stopping time in place of $s$~\cite[Theorem~1.3.7]{Hsu02}.

For $Z=0$ the path is Brownian motion with generator $\Delta$, and $k_t$ is the heat kernel for this convention~\cite[Sections~3.2 and~4.1]{Hsu02}. A standard real Brownian motion $\beta$ is adapted, starts at zero, has continuous paths, and has increments $\beta_t-\beta_s$ independent of $\mathcal F_s$, normally distributed with mean zero and variance $t-s$.
On the real line our diffusion is $x+\sqrt{2}\,\beta_t$. This convention gives generator $\Delta$, rather than the generator $\dfrac{1}{2}\Delta$ used in~\cite[Section~17]{MMdiff26}.

The finite-variation term in~\eqref{pre:eq:diffusion-martingale} is $\mathcal Ah(X_t)\,dt$. The local martingale $N^h$ describes the remaining fluctuations, whose quadratic variation is determined by the metric. For a diffusion generator $\mathcal L$ and smooth functions $h,k$, set
\begin{equation}\label{pre:eq:carre-du-champ}
\Gamma_{\mathcal L}(h,k)=\dfrac{1}{2}\bigl(\mathcal L(hk)-h\mathcal Lk-k\mathcal Lh\bigr),
\qquad \Gamma_{\mathcal L}(h)=\Gamma_{\mathcal L}(h,h).
\end{equation}
For $\mathcal A$ this is $\langle\nabla h,\nabla k\rangle$. The quadratic covariation $\langle N^h,N^k\rangle_t$ is obtained by summing products of increments of $N^h$ and $N^k$ and taking the limit in probability as the mesh of the time partition tends to zero.
For $h=k$ this is the quadratic variation. Here $d\langle N^h,N^k\rangle_t=2\Gamma_{\mathcal A}(h,k)(X_t)\,dt$. In particular $d\langle\beta,\beta\rangle_t=dt$. It\^o's chain rule for a smooth real function $\psi$ reads
$$
\mathcal L(\psi\circ h)=\psi'(h)\mathcal Lh+\psi''(h)\Gamma_{\mathcal L}(h).
$$

Stopping the path gives a representation for solutions of elliptic equations. For $h\in C^2(M)$, Dynkin's formula is
\begin{equation}\label{pre:eq:dynkin}
\mathbb E_x h(X_{t\wedge\tau})
=h(x)+\mathbb E_x\int_0^{t\wedge\tau}\mathcal Ah(X_s)\,ds.
\end{equation}
It holds when the process is stopped before exiting a relatively compact domain. One can remove this restriction when both the terminal value and the integral converge in $L^1$ along an exhaustion, meaning that their expected absolute errors tend to zero.
For a smooth relatively compact domain $D$ with nonempty boundary and $h\in C^2(D)\cap C(\overline D)$ satisfying $\mathcal Ah=0$, the exit time $\tau_D$ is almost surely finite and $h(x)=\mathbb E_x h(X_{\tau_D})$ for $x\in D$. The law of the exit point is called harmonic measure; see~\cite[Lemma~4.4.3]{Hsu02} for the Brownian case.

If $\mathcal Ah=-q$, the value $h(x)$ is the expected terminal value plus the expected integral of $q$ along the stopped path. A nonnegative $C^2$ function $v$ with $\mathcal Av\leq-q$ for $q\geq0$ gives the occupation estimate
\begin{equation}\label{pre:eq:occupation}
\mathbb E_x\int_0^\tau q(X_s)\,ds\leq v(x)
\end{equation}
up to the first exit from the region where the inequality holds, including increasing limits of such stopping times. For the indicator $q=\mathbf1_B$ of a geodesic ball $B$, the integral on the left is the time spent in $B$ before stopping.
With $q=0$, the stopped values of $v$ form a nonnegative supermartingale. A related criterion for nonexplosion is the existence of a nonnegative proper $C^2$ function $v$ on $M$ with $\mathcal Av\leq C$.

\begin{defi}\label{pre:def:coupling}
A coupling of diffusions started at $x$ and $y$ is a probability law on pairs of paths $(X,Y)$ whose two coordinate laws are $\mathbb P_x$ and $\mathbb P_y$. We use couplings for which each coordinate satisfies~\eqref{pre:eq:diffusion-martingale} in the common filtration of the pair.
Write $\mathbb P_{x,y}$ and $\mathbb E_{x,y}$ for the joint probability and expectation. The first meeting time is $\tau_{\mathrm{meet}}=\inf\{t\geq0:X_t=Y_t\}$. After meeting we run the paths together. For a joint diffusion with generator $\mathcal G$, its action on $h(x)-h(y)$ is $\mathcal Ah(x)-\mathcal Ah(y)$.
\end{defi}

Stopping both paths at the same time in~\eqref{pre:eq:dynkin} gives, under its integrability conditions,
\begin{equation}\label{pre:eq:coupled-dynkin}
\begin{aligned}
|h(x)-h(y)|\leq{}&\mathbb E_{x,y}|h(X_{t\wedge\tau})-h(Y_{t\wedge\tau})|\\
&+\mathbb E_{x,y}\int_0^{t\wedge\tau}
\bigl(|\mathcal Ah(X_s)|+|\mathcal Ah(Y_s)|\bigr)\,ds.
\end{aligned}
\end{equation}
The terminal difference vanishes on paths that have met by $t\wedge\tau$. For bounded $\mathcal A$-harmonic functions and nonexplosive diffusions, an upper bound for the probability of not meeting therefore controls the difference between the initial values. For an inhomogeneous equation, the integral in~\eqref{pre:eq:coupled-dynkin} also records the accumulated source term.

For reflection coupling, start at two distinct points away from each other's cut locus. Parallel transport along the minimizing geodesic identifies the tangent spaces; reflect the Brownian increment across the hyperplane perpendicular to that geodesic. The increments in the geodesic direction are opposite. The construction extends across the cut locus~\cite[Theorem~3]{Cra91}. Until meeting, the distance is a semimartingale, a sum of a local martingale and a process of locally finite variation. With our generator convention its Brownian term is $2\sqrt{2}\,d\beta_t$.

A distance estimate may also contain a time-dependent drift. To bound its effect, one first controls a time integral and then changes the path measure on a fixed interval $[0,T]$.
Let $\tau$ be a stopping time and let $(q_t)$ be a nonnegative progressively measurable process, meaning measurable on $[0,t]\times\Omega$ with respect to $\mathcal B([0,t])\otimes\mathcal F_t$ for each $t$. Continuous adapted processes have this property. Suppose a fixed constant $0\leq\eta<1$ satisfies
$$
\mathbb E\left[\int_{\tau_0\wedge\tau}^{\tau}q_s\,ds\,\middle|\,\mathcal F_{\tau_0}\right]\leq\eta
$$
almost surely at every finite stopping time $\tau_0$. The conditional form of Khasminskii's estimate gives
\begin{equation}\label{pre:eq:khasminskii}
\mathbb E\exp\left(\int_0^\tau q_s\,ds\right)\leq\dfrac{1}{1-\eta}.
\end{equation}
Here $\mathcal F_{\tau_0}$ denotes the events observable by $\tau_0$. The hypothesis bounds the mean of the remaining integral given those observations. The conclusion bounds its exponential moment from the initial time. See~\cite[Section~3, Lemma~3]{Kha59} for the Markov-process version.

For the change of measure, let $a_t$ be progressively measurable with $\int_0^T a_s^2\,ds<\infty$ almost surely. For an adapted step process, the It\^o integral $\int_0^t a_s\,d\beta_s$ is the sum of its left-endpoint coefficients times the subsequent Brownian increments. Mean-square approximation and stopping extend it to the given $a$. Novikov's condition~\cite{Nov72}
\begin{equation}\label{pre:eq:novikov}
\mathbb E_{\mathbb P}\exp\left(\dfrac{1}{2}\int_0^T a_s^2\,ds\right)<\infty
\end{equation}
ensures that
\begin{equation}\label{pre:eq:girsanov}
\mathcal D_t=\exp\left(-\int_0^t a_s\,d\beta_s-\dfrac{1}{2}\int_0^t a_s^2\,ds\right)
\end{equation}
is a martingale with expectation one. Girsanov's theorem states that under $d\mathbb Q_T=\mathcal D_T\,d\mathbb P$ the process $\beta_t+\int_0^t a_s\,ds$ is standard Brownian motion on $[0,T]$~\cite{Gir60}; see also~\cite[Section~5.3]{Law23}. Each event $E\in\mathcal F_T$ receives weight $\mathbb Q_T(E)=\mathbb E_{\mathbb P}[\mathcal D_T\mathbf1_E]$.
Conversely, $\mathbb P(E)=\mathbb E_{\mathbb Q_T}[\mathcal D_T^{-1}\mathbf1_E]$, so a bound on a moment of $\mathcal D_T^{-1}$ of order greater than one under $\mathbb Q_T$ transfers an event estimate back by H\"older's inequality.

Stop the pair at meeting or on exit from a domain. If its distance has a Brownian upper bound before this time $\tau$, then $\{\tau>T\}$ requires that upper bound to stay positive throughout $[0,T]$. For standard $\beta$ the reflection principle gives
\begin{equation}\label{pre:eq:reflection-principle}
\mathbb P\left(\min_{0\leq t\leq T}(r+\beta_t)>0\right)
=\mathbb P(|\beta_T|<r)\leq C\min\left\{1,\dfrac{r}{\sqrt{T}}\right\},
\qquad r,T>0.
\end{equation}
This expresses a condition on the entire path using a single Gaussian variable~\cite[Proposition~2.7.2]{Law23}.

\section{Level-Set Geometry and Models at Infinity}\label{sec:geometric-setting}

We bound scalar curvature in terms of the level-set diameter, classify limits under curvature rescaling, and find a fixed gradient trajectory along which the rescaled metrics converge to a round cylinder.

Throughout the remainder of the paper, we assume \textup{(H1)--(H4)} and \textup{(O)}, with the normalization in the introduction.

\subsection{Curvature Control from Level-Set Geometry}\label{sec:level-set-geometry}

We use the orbit radius $\phi$ and quotient $B$ from Subsection~\ref{subsec:symmetry-geometry}. The estimate $m(s)\leq C\dfrac{D(s)^2}{s^2}$ reduces curvature control to a bound for the diameter of $\Sigma_s$.

The following estimate for $R\phi^2$ extends~\cite[Lemma~2.4]{MMS26} to higher dimensions.

\begin{prop}\label{hd:prop:Rq}
The scalar curvature $R$ and the sphere-orbit radius $\phi$ satisfy $R\phi^2\leq C$ on $M$ for some constant $C$.
\end{prop}

\begin{proof}
Suppose that the asserted bound fails. Choose points $x_i$ with $R_i\phi(x_i)^2\to\infty$, where $R_i=R(x_i)$. Since $R\leq1$ and $\phi$ is bounded on compact sets, $r(x_i)\to\infty$. Set
$$
g_i(t)=R_i g(R_i^{-1}t),\qquad
g_i=g_i(0)=R_i g,\qquad \phi_i=\sqrt{R_i}\,\phi.
$$
Lemma~\ref{pre:lem:cmz}\textup{(ii)} gives a pointed smooth limit of $(M,g_i(t),x_i)$ after passage to a subsequence. The limiting ancient flow is complete and noncollapsed, with nonnegative sectional curvature. Write $(M_\infty,g_\infty,x_\infty)$ for its time-zero slice. Fix the time-independent convergence embeddings from Subsection~\ref{subsec:tangent-flows}. Their domains exhaust $M_\infty$, each sends $x_\infty$ to $x_i$, and the pulled-back metrics converge smoothly on compact sets. When working on these domains, we retain the original notation for the pulled-back metrics and tensors.
In particular, $R_{g_\infty}(x_\infty)=1$. All the following spatial calculations use the time-zero metrics.

The radius satisfies $|\nabla^{g_i}\phi_i|\leq1$. Hence, for every fixed $L$,
$$
\inf_{B_{g_i}(x_i,L)}\phi_i\geq\phi_i(x_i)-L\longrightarrow\infty.
$$
These balls are disjoint from $\Gamma$ for large $i$. On them, use the orbit distribution $\mathcal V$ and projection $\Pi$ from Subsection~\ref{subsec:symmetry-geometry}. Applying~\eqref{pre:eq:orbit-projection-norm} and~\eqref{pre:eq:orbit-sectional-curvatures} to $g_i$ gives
$$
|\nabla^{g_i}\Pi|_{g_i}\leq C_n
\dfrac{|\nabla^{g_i}\phi_i|_{g_i}}{\phi_i}\longrightarrow0,
\qquad
0\leq\sec_{g_i}(U,V)
=\dfrac{1-|\nabla^{g_i}\phi_i|_{g_i}^2}{\phi_i^2}
\longrightarrow0
$$
for $g_i$-orthonormal $U,V\in\mathcal V_x$, uniformly on each fixed-radius ball.

We first construct the limiting projection. For each fixed $L>0$, the convergence embeddings map $\overline B_{g_\infty}(x_\infty,L)$ into $B_{g_i}(x_i,2L)$ for all sufficiently large $i$. Indeed, the pulled-back metrics satisfy $g_i\leq2g_\infty$ on this closed ball. Images of minimizing geodesics from $x_\infty$ therefore have $g_i$-length less than $2L$.

The pullbacks of $\Pi$ are consequently defined on each fixed limit ball for large $i$. Their norms are uniformly bounded, and their $g_i$-covariant derivatives tend uniformly to zero. Since the pulled-back connections converge to the connection of $g_\infty$, we also have
$$
|\Pi|_{g_\infty}\leq C_L,\qquad
|\nabla^{g_\infty}\Pi|_{g_\infty}\longrightarrow0
\quad\text{on }\overline B_{g_\infty}(x_\infty,L).
$$
In a finite coordinate cover of this ball, the components of these pullbacks and their first derivatives are uniformly bounded. Arzel\`a--Ascoli gives a uniformly convergent subsequence. Applying this successively on the closed balls of radii $1,2,\ldots$, with nested subsequences, and taking the diagonal gives a single subsequence converging locally uniformly to a continuous endomorphism field $\Pi_\infty$.

To identify its derivative, fix a smooth curve and compare the projections at its endpoints by $g_\infty$-parallel transport. Their difference is bounded by the curve length times the supremum of $|\nabla^{g_\infty}\Pi|$, which tends to zero. The limit $\Pi_\infty$ is therefore preserved by parallel transport along every curve. Locally it is obtained by transporting its value at one point along radial geodesics, so it is smooth, and $\nabla^{g_\infty}\Pi_\infty=0$.

The identities $\Pi^2=\Pi$ and $\operatorname{tr}\Pi=n-2$, together with self-adjointness, pass to the limit. Hence $\mathcal V_\infty=\operatorname{im}\Pi_\infty$ and $\mathcal V_\infty^\perp$ are orthogonal parallel distributions of dimensions $n-2$ and $2$. The local de Rham theorem gives the corresponding local product. The vertical sectional-curvature estimate passes to $\mathcal V_\infty$, so the $(n-2)$-dimensional factor is flat.

We now compare the potentials at corresponding points. For a fixed $y\in M_\infty$, let $y_i\in M$ be its image under the $i$th chosen convergence embedding; it is defined for all sufficiently large $i$. The ball inclusion above bounds $d_{g_i}(x_i,y_i)$ uniformly when $y$ ranges over any fixed compact subset of $M_\infty$.

Pass to a further subsequence so that $R_i$ converges. Suppose first that $R_i\to0$. Define on $M$
$$
f_i=\sqrt{R_i}\bigl(f-f(x_i)\bigr).
$$
The soliton identities give
$$
\Hess_{g_i}f_i=\sqrt{R_i}\Ric_{g_i},\qquad
|\nabla^{g_i}f_i|_{g_i}^2(y_i)=1-R_iR_{g_i}(y_i),\qquad
f_i(x_i)=0.
$$
For every compact $K\subset M_\infty$, smooth metric convergence bounds $R_{g_i}(y_i)$ uniformly for $y\in K$. Hence
$$
\sup_{y\in K}R_g(y_i)
=R_i\sup_{y\in K}R_{g_i}(y_i)\longrightarrow0.
$$
Thus $|\nabla^{g_i}f_i|_{g_i}^2(y_i)\to1$ uniformly for $y\in K$.

To extract a smooth limit of the potentials, first note that $|\nabla^{g_i}f_i|\leq1$ and $f_i(x_i)=0$. Thus, for every compact $K\subset M_\infty$,
$$
|f_i(y_i)|\leq d_{g_i}(x_i,y_i)\leq C_K\qquad(y\in K).
$$
Differentiating the Hessian identity and using smooth curvature convergence gives, for every integer $k\geq0$,
$$
\sup_{y\in K}\left|(\nabla^{g_i})^k
\Hess_{g_i}f_i\right|_{g_i}(y_i)
\leq C_{K,k}\sqrt{R_i}.
$$
Together with the bounds for $f_i$ and its gradient, these estimates control every coordinate derivative of the pulled-back functions on compact coordinate neighborhoods.

For each $k$, the bounds through order $k+1$ give equicontinuity of the derivatives through order $k$. Arzel\`a--Ascoli therefore gives a subsequence converging in $C^k$ on each such compact neighborhood. A diagonal choice over a compact exhaustion and all derivative orders yields one subsequence converging in $C^\infty_{\rm loc}$ to $f_\infty$. The limits agree on overlaps because they come from restrictions of this same subsequence. Thus $f_\infty$ is a globally defined smooth function, with $f_i(y_i)\to f_\infty(y)$. Passing to the limit in the soliton identities gives
$$
f_\infty(x_\infty)=0,\qquad
\Hess_{g_\infty}f_\infty=0,\qquad
|\nabla^{g_\infty}f_\infty|=1.
$$
Since $f$ is constant on each orbit, $\Pi\nabla^{g_i}f_i=0$. Pulling back and passing to the limit gives
$\Pi_\infty\nabla^{g_\infty}f_\infty=0$. The limiting gradient is therefore a unit parallel field in the two-dimensional complement. A surface admitting a nonzero parallel field has zero Gaussian curvature. Both local factors are flat, contrary to $R_{g_\infty}(x_\infty)=1$.

If $R_i\to R_*>0$, use $f_i=f-f(x_i)$ on $M$. Its gradient norm in $g_i$ is at most $R_i^{-\frac12}$, its Hessian is $\Ric_{g_i}$, and it vanishes at $x_i$. The same argument on an exhaustion by compact sets gives, after a further subsequence, a global smooth limit $f_\infty$ of the pullbacks, with
$$
\Hess_{g_\infty}f_\infty=\Ric_{g_\infty},\qquad
\Pi_\infty\nabla f_\infty=0.
$$
Thus $(M_\infty,g_\infty,f_\infty)$ is a complete connected gradient steady Ricci soliton. The soliton vector fields converge locally smoothly and have uniformly bounded norm. Their flows therefore identify its canonical flow with the limiting flow.

By the de Rham theorem, the parallel distributions give a splitting of the universal cover,
$$
(\widetilde M_\infty,\widetilde g_\infty)
=(\Sigma^2,h)\times(\mathbb R^{n-2},g_{\mathrm{Euc}}).
$$
Since $\Pi_\infty\nabla f_\infty=0$, the lifted potential is constant on the Euclidean factor. Its restriction makes $(\Sigma^2,h)$ a complete gradient steady soliton, and the lifted canonical flow is given by $\widetilde g_\infty(t)=h(t)+g_{\mathrm{Euc}}$. The surface has nonnegative Gaussian curvature and is nonflat, since $R_{g_\infty}(x_\infty)=1$ and the other factor is flat.

The covering map is a local isometry and maps each ball onto the ball of the same radius, so the lifted flow remains $\kappa$-noncollapsed. A product ball is contained in the product of the factor balls. Consequently,
$$
\kappa\rho^n
\leq\operatorname{Vol}_{\widetilde g_\infty(t)}B((y,0),\rho)
\leq C_n\rho^{n-2}\operatorname{Vol}_{h(t)}B(y,\rho)
$$
whenever the surface ball satisfies the parabolic curvature bound in Definition~\ref{pre:def:noncollapsing}. Here $y\in\Sigma^2$ and $C_n$ is the volume of the Euclidean unit ball in dimension $n-2$. Thus $(\Sigma^2,h(t))$ is noncollapsed on all scales. Hamilton's two-dimensional classification identifies $(\Sigma^2,h)$ with a scaled cigar~\cite[Chapter~3]{Chow23}. This is impossible: sufficiently distant cigar balls of radius $L\to\infty$ satisfy the parabolic curvature bound but have area at most $CL$, contradicting the lower bound $cL^2$.
\end{proof}

The estimate for $R\phi^2$ also bounds the Gaussian curvature $K_B$ of the quotient in terms of the orbit radius.

\begin{coro}\label{hd:cor:lower-and-quotient}
There is a constant $C>0$ such that
\begin{equation}\label{ug:eq:Kq}
0\leq K_B\phi^4\leq C
\end{equation}
on the quotient $B$.
\end{coro}

\begin{proof}
Choose $s_0$ as in~\eqref{hd:eq:proper}. At an interior point of $B$ with $f\geq s_0$, let $\nu=\dfrac{\nabla f}{|\nabla f|}$ and let $(e_\alpha)$ be an orthonormal frame tangent to the sphere orbit. The horizontal plane contains $\nu$ and has sectional curvature $K_B$, so
$$
\Ric(\nu,\nu)=K_B+
\sum_{\alpha=1}^{n-2}\Rm(\nu,e_\alpha,e_\alpha,\nu)\geq K_B.
$$
It follows from~\eqref{hd:eq:radial-Ric} that
$$
0\leq K_B\leq\Ric(\nu,\nu)\leq CR^2,
\qquad K_B\phi^4\leq C(R\phi^2)^2\leq C.
$$
The last step uses Proposition~\ref{hd:prop:Rq}. Continuity on the doubled quotient extends the estimate across the axis. On the remaining compact region, both $K_B$ and $\phi$ are bounded.
\end{proof}

Parametrize the meridian $\sigma_s$ by the signed arclength $z$ from the introduction, and set $F(z,s)=\phi(\sigma_s(z))$. Restricting~\eqref{sec2:eq:warped-product} to $\Sigma_s=\{f=s\}$ gives the induced metric
$$
g_s=g|_{\Sigma_s}=dz^2+F(z,s)^2g_{\mathbb S^{n-2}},
\qquad -d_-(s)<z<d_+(s),
$$
where $g_{\mathbb S^{n-2}}$ is the unit round metric. We identify the unit tangent vector field $\partial_z$ along $C_s$ with its horizontal lift to $\sigma_s$. Differentiating at fixed $s$ gives
$$
F_z=d\phi(\partial_z)=\langle\nabla\phi,\partial_z\rangle,
\qquad |F_z|\leq|\nabla\phi|\leq1.
$$

To compute $F_{zz}$, first determine the acceleration of $C_s$ in $B$. Since $\partial_z f=0$ and $|\partial_z|=1$,
$$
0=\Hess_Bf(\partial_z,\partial_z)+\langle\nabla f,\nabla^B_{\partial_z}\partial_z\rangle,
\qquad \langle\partial_z,\nabla^B_{\partial_z}\partial_z\rangle=0.
$$
The horizontal space is two-dimensional, and $\Hess_Bf=\Ric|_{TB}$. Therefore
$$
\nabla^B_{\partial_z}\partial_z=-\dfrac{\Ric(\partial_z,\partial_z)}{|\nabla f|^2}\nabla f.
$$
Differentiating $F_z$ along $C_s$ now yields
\begin{equation}\label{hd:eq:layer-concavity}
\begin{aligned}
F_{zz}
&=\Hess_B\phi(\partial_z,\partial_z)
+\langle\nabla\phi,\nabla^B_{\partial_z}\partial_z\rangle\\
&=\Hess_B\phi(\partial_z,\partial_z)
-\dfrac{\Ric(\partial_z,\partial_z)}{|\nabla f|^2}\langle\nabla f,\nabla\phi\rangle<0.
\end{aligned}
\end{equation}
Here $\Hess_B\phi\leq0$ by~\eqref{hd:eq:concavity-base}, while $\Ric>0$ and~\eqref{hd:eq:lift} give $\langle\nabla f,\nabla\phi\rangle=\phi\Ric_{\rm orb}>0$ in the interior. Thus $F(\cdot,s)$ is strictly concave, with a unique nondegenerate maximum. Smoothness at the poles gives
$$
F(-d_-(s),s)=F(d_+(s),s)=0,\qquad
F_z(-d_-(s),s)=1,\qquad F_z(d_+(s),s)=-1.
$$

Projection from $\Sigma_s$ to $C_s$ is $1$-Lipschitz, so the distance between the poles is at least $|C_s|$. Two points with coordinates $z_1,z_2\in[-d_-,d_+]$ can be joined through either pole. The two paths have lengths $z_1+z_2+2d_-$ and $2d_+-z_1-z_2$, one of which is at most $d_-+d_+=|C_s|$. Thus the poles realize the intrinsic diameter, and $D(s)=|C_s|$.

We first control the curvature and radius on intervals of fixed length after rescaling by the curvature at each pole.

\begin{lemma}\label{hd:lem:pole-intervals}
There is a constant $\alpha>0$ such that, for every sufficiently large $s$, the intervals
\begin{equation}\label{hd:eq:pole-intervals}
\begin{aligned}
I_-(s)&=\left[-d_-(s),-d_-(s)+\dfrac{\alpha}{\sqrt{A_-(s)}}\right],\\
I_+(s)&=\left[d_+(s)-\dfrac{\alpha}{\sqrt{A_+(s)}},d_+(s)\right]
\end{aligned}
\end{equation}
lie in $[-d_-(s),d_+(s)]$. Parametrizing $\sigma_s$ by $z$, we have
\begin{equation}\label{sec2:eq:axis-cap}
\begin{aligned}
R(\sigma_s(z))&\leq2A_-(s),& F_z(z,s)&\geq\dfrac12 &&(z\in I_-(s)),\\
R(\sigma_s(z))&\leq2A_+(s),& F_z(z,s)&\leq-\dfrac12 &&(z\in I_+(s)).
\end{aligned}
\end{equation}
The maximum of $F(\cdot,s)$ lies strictly between $I_-(s)$ and $I_+(s)$, so these intervals are disjoint.
\end{lemma}

\begin{proof}
Fix $s$ and suppress it from the notation. The derivative estimate~\eqref{hd:eq:derivatives} gives
$$
\left|\partial_z(R^{-\frac12})\right|\leq C,\qquad
R(\sigma_s(z))^{-\frac12}\geq A_-^{-\frac12}-C(z+d_-).
$$
Choose $\alpha$ small enough. Then $R\leq2A_-$ as long as $0\leq z+d_-\leq\dfrac{\alpha}{\sqrt{A_-}}$ and the meridian exists. For a unit vector $U$ tangent to the sphere orbit, the Gauss equation and $\mathrm{II}=\dfrac{\Ric|_{T\Sigma_s}}{|\nabla f|}$ give
$$
0<-\dfrac{F_{zz}}{F}
=\sec_{g_s}(\partial_z,U)
\leq C(R+R^2)\leq CA_-.
$$
Here we used~\eqref{hd:eq:proper} and $R\leq1$. Concavity and the pole conditions give $0\leq F(z,s)\leq z+d_-$. Integration from $-d_-$ therefore yields
$$
F_z(z,s)\geq1-\dfrac{CA_-}{2}(z+d_-)^2\geq\dfrac12
$$
throughout any existing part of this interval. Thus the maximum cannot occur before its right endpoint. The other pole lies beyond that maximum, so the full interval $I_-$ exists. The same argument, integrating from $d_+$ toward smaller $z$ and using $F_z(d_+,s)=-1$, gives the estimates on $I_+$. Strict concavity places the maximum between the two intervals.
\end{proof}

The first variation of the meridian length now gives bounds for $D'$.

\begin{prop}\label{hd:prop:diameter-variation}
For all sufficiently large $s$, the derivative of the level-set diameter satisfies
\begin{equation}\label{hd:eq:Dprime}
c\sqrt{A(s)}\leq D'(s)\leq C.
\end{equation}
\end{prop}

\begin{proof}
We first compute the length variation. Under the flow of $\dfrac{\nabla f}{|\nabla f|^2}$, the derivative of the induced metric on tangent vectors to $\Sigma_s$ is $2|\nabla f|^{-2}\Ric_g|_{T\Sigma_s}$. The endpoints of the meridian move along $\Gamma$ orthogonally to it, so the tangential boundary terms vanish. The first variation of its length gives
\begin{equation}\label{hd:eq:diameter-first-variation}
D'(s)=\int_{-d_-(s)}^{d_+(s)}
\dfrac{\Ric(\partial_z,\partial_z)}{|\nabla f|^2}\,dz
\qquad(s>0).
\end{equation}

For the upper bound, we apply Gauss--Bonnet to the quotient. The inward geodesic curvature of $C_s$ is $\dfrac{\Ric(\partial_z,\partial_z)}{|\nabla f|}$. The disk $\Omega_s=\{f\leq s\}/O(n-1)$ is bounded by $C_s$ and the segment of $\Gamma$ between the two tips, with corner angles $\dfrac{\pi}{2}$. Gauss--Bonnet gives
$$
\int_{-d_-(s)}^{d_+(s)}\dfrac{\Ric(\partial_z,\partial_z)}{|\nabla f|}\,dz
=\pi-\int_{\Omega_s}K_B\,dA\leq\pi.
$$
Bounding one factor of $|\nabla f|^{-1}$ by its maximum on $C_s$ in~\eqref{hd:eq:diameter-first-variation}, we obtain
$$
D'(s)\leq\dfrac{\pi}{\min_{C_s}|\nabla f|}\qquad(s>0).
$$
The gradient lower bound in~\eqref{hd:eq:proper} gives $D'(s)\leq C$ for all sufficiently large $s$.

For the lower bound, fix a pole $p_\pm(s)$ and choose an orthonormal frame $e_0,\ldots,e_{n-1}$ with $e_0=\nu=\dfrac{\nabla f}{|\nabla f|}$ tangent to $\Gamma$. The transverse Ricci curvatures are equal by symmetry. Nonnegative sectional curvature gives
$$
\Ric(e_0,e_0)=(n-1)\Rm(e_0,e_1,e_1,e_0)
\leq(n-1)\Ric(e_1,e_1).
$$
Consequently,
$$
A_\pm=\Ric(e_0,e_0)+(n-1)\Ric(e_1,e_1)
\leq2(n-1)\Ric(e_1,e_1).
$$
Thus every transverse unit vector has Ricci curvature at least $\dfrac{A_\pm}{2(n-1)}$.

On $I_\pm(s)$ from Lemma~\ref{hd:lem:pole-intervals}, the scalar curvature satisfies $R\leq2A_\pm$. The meridian acceleration computed above is
$$
\nabla^g_{\partial_z}\partial_z
=-\dfrac{\Ric(\partial_z,\partial_z)}{|\nabla f|^2}\nabla f.
$$
The derivative estimates and~\eqref{hd:eq:proper} give
$$
\begin{aligned}
\left|\partial_z\bigl(\Ric(\partial_z,\partial_z)\bigr)\right|
&\leq|\nabla\Ric|+2|\Ric|\,|\nabla^g_{\partial_z}\partial_z|\\
&\leq C\bigl(A_\pm^{\frac32}+A_\pm^2\bigr)
\leq CA_\pm^{\frac32}.
\end{aligned}
$$
Since $\partial_z$ is transverse to $\Gamma$ at either pole, decreasing $\alpha$ in Lemma~\ref{hd:lem:pole-intervals} if necessary gives
$$
\Ric(\partial_z,\partial_z)\geq\dfrac{A_\pm}{4(n-1)}
\quad\text{on }I_\pm(s).
$$
Using $|\nabla f|^2\leq1$ and restricting the integral in~\eqref{hd:eq:diameter-first-variation} to $I_\pm(s)$, we obtain
$$
D'(s)\geq cA_\pm(s)|I_\pm(s)|=c\alpha\sqrt{A_\pm(s)}.
$$
Taking the larger of $A_-$ and $A_+$ proves the lower bound.
\end{proof}

\begin{coro}\label{hd:cor:linear-diameter}
For all sufficiently large $s$, the level-set diameter satisfies $D(s)\leq Cs$.
\end{coro}

\begin{proof}
Fix $s_0$ large enough that the upper bound for $D'$ in Proposition~\ref{hd:prop:diameter-variation} holds on $[s_0,\infty)$. Integration gives $D(s)\leq D(s_0)+C(s-s_0)$ for $s\geq s_0$.
\end{proof}

The estimates on $I_-(s)$ and $I_+(s)$ also control the maximum scalar curvature on the whole level.

\begin{prop}\label{hd:prop:bridge}
For all sufficiently large $s$, the maximum scalar curvature satisfies the following bounds.
\begin{enumerate}
\item[\textup{(i)}] Comparison with the axis points gives
$$
A(s)\leq m(s)\leq CA(s).
$$
\item[\textup{(ii)}] In terms of the intrinsic diameter,
\begin{equation}\label{hd:eq:bridge}
m(s)\leq C\dfrac{D(s)^2}{s^2}.
\end{equation}
\end{enumerate}
\end{prop}

\begin{proof}
\textup{(i)} Since $p_\pm(s)\in\Sigma_s$, the definition of $m(s)$ gives $A(s)\leq m(s)$. Integrating the slope estimates in Lemma~\ref{hd:lem:pole-intervals} from each pole gives
$$
\begin{aligned}
F\left(-d_-+\dfrac{\alpha}{\sqrt{A_-}},s\right)
&\geq\dfrac{\alpha}{2\sqrt{A_-}}\geq\dfrac{\alpha}{2\sqrt A},\\
F\left(d_+-\dfrac{\alpha}{\sqrt{A_+}},s\right)
&\geq\dfrac{\alpha}{2\sqrt{A_+}}\geq\dfrac{\alpha}{2\sqrt A}.
\end{aligned}
$$
Concavity gives $F\geq\dfrac{\alpha}{2\sqrt A}$ between these two points. Proposition~\ref{hd:prop:Rq} then implies $R\leq CA$ there. On $I_-(s)\cup I_+(s)$, Lemma~\ref{hd:lem:pole-intervals} gives $R\leq2A$. Thus $R\leq CA$ on the whole meridian, so $m\leq CA$.

\textup{(ii)} The points $p_\pm(s)$ follow the normalized gradient flow, so
$$
A_\pm'(s)=-\dfrac{2\Ric(\nabla f,\nabla f)}{|\nabla f|^2}\Big|_{p_\pm(s)}\leq0.
$$
In particular, $A$ is nonincreasing. Integrating the lower bound for $D'$ in Proposition~\ref{hd:prop:diameter-variation} on $\bigl[\tfrac{s}{2},s\bigr]$ gives, for all sufficiently large $s$,
$$
\dfrac{c}{2}s\sqrt{A(s)}
\leq D(s)-D(\dfrac{s}{2})\leq D(s).
$$
Squaring and using $m\leq CA$ proves the final estimate.
\end{proof}

\subsection{Geometry at Infinity}\label{sec:dimension-reduction}

We now prove Theorem~\ref{thm:curvature-scale-limits}. The construction of long necks and the exclusion of compact factors follow Chan--Ma--Zhang's four-dimensional argument~\cite[Section~4]{CMZ25}. In higher dimensions, we also need to preserve the standard sphere action and verify the hypotheses of Li--Zhang's classification~\cite[Theorem~1.6]{LZ22}.

Write $G=\operatorname{SO}(n-1)$. Proposition~\ref{hd:prop:Rq}, the bound~\eqref{hd:eq:concavity-base} on the orbit radius gradient, and~\eqref{hd:eq:proper} give
\begin{equation}\label{hdm:eq:input}
R\phi^2\leq C,\qquad |\nabla\phi|\leq1,\qquad cr-C\leq f\leq r.
\end{equation}
For an arbitrary sequence $(x_i)$ with $r(x_i)\to\infty$, set
\begin{equation}\label{hdm:eq:rescaling}
R_i=R(x_i),\qquad g_i(t)=R_i g(R_i^{-1}t).
\end{equation}
By Lemma~\ref{pre:lem:cmz}\textup{(iii)}, a subsequence converges smoothly in the pointed Cheeger--Gromov--Hamilton sense on $(-\infty,0]$ to a complete ancient flow
\begin{equation}\label{hdm:eq:cmz-splitting}
(M,g_i(t),x_i)\longrightarrow
\bigl(N^{n-1}\times\mathbb R,h(t)+dz^2,(y_\infty,0)\bigr).
\end{equation}
We denote this limit by $(M_\infty,g_\infty(t),x_\infty)$. It is noncollapsed, has nonnegative sectional curvature, and satisfies $R_{g_\infty}(x_\infty,0)=1$. Use the convergence convention of Subsection~\ref{subsec:tangent-flows}, with $y_i$ corresponding to $y\in M_\infty$. For time-zero calculations, write $g_i=g_i(0)$.

To classify $N$, we must show that it is a noncompact rotationally symmetric $\kappa$-solution. We first pass the rotations to the limit and check the curvature and noncollapsing conditions. For noncompactness we use \textup{(H3)}: the long necks it gives on distant levels are incompatible with a compact factor.

\begin{lemma}\label{hdm:lem:equivariance}
After passing to a further subsequence in~\eqref{hdm:eq:cmz-splitting}, the following hold.
\begin{enumerate}
\item[\textup{(i)}] The actions of the fixed group $G=\operatorname{SO}(n-1)$ converge smoothly on compact subsets of $G\times M_\infty$. The limiting action is isometric for every $g_\infty(t)$, $t\leq0$.
\item[\textup{(ii)}] At each point $a$ not fixed by $G$, the stabilizer $G_a=\{h\in G:h\cdot a=a\}$ is conjugate to the standard subgroup $H=\operatorname{SO}(n-2)$ fixing the last coordinate vector in $\mathbb R^{n-1}$. After this identification, its tangent representation is
\begin{equation}\label{hdm:eq:isotropy-representation}
T_aM_\infty\cong\mathbb R^2_{\mathrm{triv}}\oplus\mathbb R^{n-2}_{\mathrm{std}}.
\end{equation}
Here $H$ fixes the two-dimensional normal space to $Ga$ and acts by the standard representation on $T_a(Ga)$.
\item[\textup{(iii)}] Every nontrivial limiting orbit is an embedded round $\mathbb S^{n-2}$, obtained as the smooth limit of the corresponding sphere orbits. Its radius $\phi_\infty(t)$, extended by zero at fixed points, satisfies
\begin{equation}\label{hdm:eq:limit-radius-bound}
R_{g_\infty(t)}\phi_\infty(t)^2\leq C,\qquad t\leq0.
\end{equation}
The functions $\phi_i(t)^2$ converge smoothly to $\phi_\infty(t)^2$ on compact space-time sets, including at fixed points; here $\phi_i(t)=\sqrt{R_i}\,\phi\circ\Phi_{R_i^{-1}t}$.
\end{enumerate}
\end{lemma}

\begin{proof}
The $G$-action preserves $f$ and hence commutes with $\Phi_t$. Since $g_i(t)=\Phi_{R_i^{-1}t}^*g_i(0)$, the same action is isometric for every $g_i(t)$. We first work at time zero, writing $g_i=g_i(0)$ and $\phi_i=\sqrt{R_i}\phi$.

\textup{(i)} Since $R_{g_i}(x_i)=1$ and $|\nabla^{g_i}\phi_i|\leq1$,~\eqref{hdm:eq:input} gives
\begin{equation}\label{hdm:eq:radius-on-balls}
\phi_i(x_i)\leq\sqrt C,\qquad
\sup_{B_{g_i}(x_i,L)}\phi_i\leq\sqrt C+L.
\end{equation}
For a real skew-symmetric $(n-1)\times(n-1)$ matrix $A$, let $K_A$ be the vector field on $M$ generated by $\exp(tA)$. It is independent of the constant rescaling of $g$. If $\|A\|$ is the Euclidean operator norm, the round orbit metric gives
$$
|K_A|_{g_i}\leq\|A\|\phi_i.
$$
Thus these Killing fields are uniformly bounded on each fixed ball.

To estimate $\nabla^{g_i}K_A$, start a unit-speed geodesic at any point of $B_{g_i}(x_i,L)$ and follow it for time $1$. It stays in $B_{g_i}(x_i,L+1)$. In a parallel orthonormal frame, the restriction of $K_A$ is a Jacobi field $J$ with $|J''|\leq C_L|J|$, by the local curvature bound. Integrating twice gives
$$
J'(0)=J(1)-J(0)-\int_0^1(1-v)J''(v)\,dv,
\qquad
|J'(0)|\leq\left(2+\dfrac{C_L}{2}\right)\sup_{[0,1]}|J|.
$$
This bounds $\nabla^{g_i}K_A$ in every unit direction. The Killing identity expresses $\nabla^2K_A$ as a contraction of $\Rm$ with $K_A$. Differentiating it and using the local curvature derivative bounds yields
$$
\sup_{B_{g_i}(x_i,L)}\bigl|(\nabla^{g_i})^jK_A\bigr|_{g_i}
\leq C_{L,j}\|A\|,\qquad j\geq0.
$$
Pull back by the pointed convergence embeddings. For the finitely many coordinate-plane rotation matrices, these estimates and Arzel\`a--Ascoli give simultaneous smooth convergence on compact sets, after a diagonal choice over a compact exhaustion. By linearity in $A$, the limiting fields $K_{A,\infty}$ are defined for all $A$, and the convergence is also smooth in bounded sets of matrix parameters.

We next pass from the fields to the action. For every $h\in G$, a spherical arc in the orbit of $x_i$ gives
$$
d_{g_i}(x_i,h\cdot x_i)\leq\pi\phi_i(x_i)\leq\pi\sqrt C,
\qquad
h\bigl(B_{g_i}(x_i,L)\bigr)\subset B_{g_i}(x_i,L+\pi\sqrt C).
$$
Choose the convergence domains large enough to contain these balls. The curves $v\mapsto\exp(vA)\cdot y$ solve the ordinary differential equation for $K_A$ and remain in the larger ball. Smooth dependence of solutions on the vector field, the initial point, and $A$ therefore gives smooth convergence of $(A,y)\mapsto\exp(A)\cdot y$ near $A=0$. Derivatives satisfy the differentiated ordinary differential equations, so the convergence holds in every derivative. Since $G$ is connected, every element is a finite product of elements in this exponential neighbourhood. Composing the convergent maps gives convergence near every group element; compactness of $G$ gives convergence on $G$ times each compact subset of $M_\infty$.

The identities for multiplication and inversion pass to the limit on these larger domains. Hence the limiting maps form a global smooth $G$-action. Since the convergence embeddings are time-independent, passing to the limit in $h^*g_i(t)=g_i(t)$ shows that this same action preserves every $g_\infty(t)$.

\textup{(ii)} We first identify which points are fixed. Let $A_{ab}$, $1\leq a<b\leq n-1$, generate rotations in the coordinate planes. Then
$$
\sum_{a<b}|K_{A_{ab}}|_{g_i}^2=(n-2)\phi_i^2.
$$
Indeed, at angular coordinate $\omega\in\mathbb S^{n-2}$ the sum of $|A_{ab}\omega|^2$ is $n-2$, since every $\omega_a^2$ occurs $n-2$ times. Thus $\phi_i^2$ converges smoothly to a nonnegative function, denoted by $\phi_\infty^2$. Because $G$ is connected, $\phi_\infty(a)=0$ exactly when every element of $G$ fixes $a$.

Fix a point $a$ with $\phi_\infty(a)>0$, and let $a_i\in M$ denote its image under the $i$th convergence embedding. Choose rotations $h_i$ carrying the last coordinate vector $e_{n-1}$ to the angular coordinate of $a_i$. A subsequence satisfies $h_i\to h\in G$. Replacing $a_i$ by $hh_i^{-1}\cdot a_i$ leaves its limit unchanged and makes its stabilizer equal to $hHh^{-1}$. After one fixed conjugation, we may therefore assume that every $a_i$ has angular coordinate $e_{n-1}$ and stabilizer $H$. Action convergence gives $H\subset G_a$.

To prove the reverse inclusion, fix $h\in G$ and put $\theta=d_{\mathbb S^{n-2}}(e_{n-1},he_{n-1})$. Any path from $a_i$ to $h\cdot a_i$ either reaches $\phi_i\leq\dfrac{\phi_i(a_i)}{2}$ or remains above this value. In the first case, $|\nabla^{g_i}\phi_i|\leq1$ bounds its length below by $\phi_i(a_i)$, accounting for both the decrease and the increase of the radius. In the second case, the global angular projection and~\eqref{sec2:eq:warped-product} bound its length below by $\dfrac{\phi_i(a_i)\theta}{2}$. Consequently,
\begin{equation}\label{hdm:eq:angular-separation}
d_{g_i}(a_i,h\cdot a_i)
\geq\phi_i(a_i)\min\left\{1,\dfrac{\theta}{2}\right\}.
\end{equation}
If $h$ fixes $a$, the left-hand side tends to zero. Since $\phi_i(a_i)\to\phi_\infty(a)>0$, we have $\theta=0$, so $h\in H$. This proves $G_a=H$.

At each $a_i$, choose an orthonormal frame in which the differential $H$-action is trivial on the two normal directions and standard on the orbit directions. After pullback, a subsequence of these frames converges. The action converges in $C^1$, so its differential in the limiting frame has the same two blocks. This proves~\eqref{hdm:eq:isotropy-representation}. The stabilizers and tangent representations are independent of time. The two summands are orthogonal for every $g_\infty(t)$, since $H$ fixes the first and has no nonzero fixed vector in the second.

\textup{(iii)} With the points and conjugation chosen in \textup{(ii)}, the orbit maps $G/H\to M$, $hH\mapsto h\cdot a_i$, converge smoothly. Their pullback metrics are $\phi_i(a_i)^2g_{\mathbb S^{n-2}}$. The limiting map therefore has rank $n-2$ and round pullback metric. Its stabilizer is exactly $H$ by \textup{(ii)}, so it is injective. Since $G/H$ is compact, it embeds $\mathbb S^{n-2}$ as the orbit through $a$.

If $\phi_i(x_i)\to0$, we also recover the action near the limiting fixed point. On a fixed small ball, let $K$ bound the sectional curvatures of $g_i$. At regular points, the vertical sectional curvature gives
$$
0\leq\dfrac{1-|\nabla^{g_i}\phi_i|^2}{\phi_i^2}\leq K.
$$
Thus $|\nabla^{g_i}\phi_i|\geq\dfrac{1}{2}$ when $\phi_i$ is small. Following $-\dfrac{\nabla^{g_i}\phi_i}{|\nabla^{g_i}\phi_i|}$ from $x_i$ reaches the axis within length $2\phi_i(x_i)$. The radius decreases along this curve, so the estimate remains valid; the curve stays in the chosen ball, and completeness supplies its endpoint. These axis points converge to $x_\infty$. Their differential $G$-actions are the standard action on $\mathbb R\oplus\mathbb R^{n-1}$ and converge to the same representation. Equivariance of the exponential map then gives nontrivial sphere orbits near $x_\infty$. If $x_i$ is already on the axis, the tangent representation gives the same conclusion directly.

For $t\leq0$, the equivariant isometry $\Phi_{R_i^{-1}t}$ identifies the sphere orbits in $g_i(t)$ with those in $g_i(0)$. Their radii satisfy
$$
\phi_i(t)=\sqrt{R_i}\,\phi\circ\Phi_{R_i^{-1}t},
\qquad
(n-2)\phi_i(t)^2=\sum_{a<b}|K_{A_{ab}}|_{g_i(t)}^2.
$$
The pulled-back Killing fields are time-independent and converge smoothly. Together with the smooth space-time convergence of $g_i(t)$, this gives smooth convergence of $\phi_i(t)^2$, including at fixed points. On each nontrivial orbit, the convergent orbit maps therefore have round pullback metrics at every time. Finally,
$$
R_{g_i(t)}\phi_i(t)^2=(R\phi^2)\circ\Phi_{R_i^{-1}t}\leq C,
$$
and passing to the limit proves~\eqref{hdm:eq:limit-radius-bound}.
\end{proof}

The action is now defined on $M_\infty$. To obtain rotational symmetry on $N$, we must show that it preserves the slices in~\eqref{hdm:eq:cmz-splitting}. We do this by proving that it fixes every parallel vector field.

\begin{lemma}\label{hdm:lem:fixed-parallel-directions}
Every global parallel vector field on $M_\infty$ is orthogonal to the sphere orbits and is fixed by $G$. In particular, $G$ preserves the coordinate $z$ in~\eqref{hdm:eq:cmz-splitting}, and its induced action on $N$ is rotationally symmetric with standard sphere orbits.
\end{lemma}

\begin{proof}
Let $\mathcal P$ be the vector space of global parallel vector fields on $(M_\infty,g_\infty(0))$. Evaluation at a point is injective. The product splitting and nonflatness give
\begin{equation}\label{hdm:eq:parallel-rank}
1\leq\dim\mathcal P\leq n-2.
\end{equation}
Indeed, the curvature tensor vanishes whenever one of its arguments is parallel. If $\dim\mathcal P\geq n-1$, the remaining space has dimension at most one, so the entire curvature tensor would vanish.

We first show that parallel fields are orthogonal to the orbits. At a positive-radius orbit point $a$, $\mathcal P_a\subset T_aM_\infty$ is invariant under the stabilizer $H$. In~\eqref{hdm:eq:isotropy-representation}, the standard representation of $\operatorname{SO}(n-2)$ is irreducible for $n\geq4$ and has no fixed vector. Hence $\mathcal P_a$ contains the orbit tangent space or lies in its orthogonal complement. If $\mathcal P_a$ contains $T_a(Ga)$, the bound~\eqref{hdm:eq:parallel-rank} and $\dim T_a(Ga)=n-2$ imply $\mathcal P_a=T_a(Ga)$. Since $G$ preserves parallel fields, this holds along the whole orbit. The orbit would be totally geodesic and flat, contradicting its round metric. Thus every parallel field is horizontal.

It remains to show that the whole group fixes these fields. For each $h\in H$, a parallel field and its pushforward by $h$ have the same value at $a$, because $H$ fixes horizontal tangent vectors. Injectivity of evaluation therefore shows that $H$ acts trivially on $\mathcal P$. The conjugates of $H$ generate $G$. Indeed, their Lie algebras together contain every infinitesimal coordinate-plane rotation, and these span the real skew-symmetric $(n-1)\times(n-1)$ matrices. Thus $G$ fixes every field in $\mathcal P$. For $\gamma\in G$, $z\circ\gamma-z$ is therefore constant. These constants give a continuous homomorphism from compact $G$ to $(\mathbb R,+)$, so they vanish. Hence $G$ preserves each slice $N\times\{z\}$.

The action on $N$ has round sphere orbits of codimension one. Its isotropy representation has no fixed orbit-tangent vector, so the radial-orbit cross term vanishes. In radial arclength coordinates,
\begin{equation}\label{hdm:eq:rotational-factor}
h(t)=d\rho^2+\phi_\infty(\rho,t)^2g_{\mathbb S^{n-2}}.
\end{equation}
The radial coordinate may vary with time. Applying the argument to each slice, with the fixed splitting~\eqref{hdm:eq:cmz-splitting}, gives rotational symmetry along the ancient flow.
\end{proof}

The factor $N$ is now rotationally symmetric. Before applying the classification, we must also bound its curvature globally and verify noncollapsing on $N$. The next lemma checks these conditions, together with the required nonnegativity of the curvature operator.

\begin{lemma}\label{hdm:lem:bounded-factor}
The flow $(N,h(t))$ is a complete nonflat $\kappa'$-solution with rotational symmetry. Its curvature is uniformly bounded for all $t\leq0$.
\end{lemma}

\begin{proof}
At time zero, compactness of $N$ would give the curvature bound directly. If $N$ is noncompact,~\eqref{hdm:eq:limit-radius-bound} reduces the problem to a positive lower bound for the orbit radius outside a compact set. Completeness and compactness of the orbits make each end of the orbit space infinitely long. Nonnegative radial sectional curvature gives $\partial_\rho^2\phi_\infty\leq0$ on each regular end. A positive concave function on an infinite ray has nonnegative derivative: a negative derivative at one point would remain negative and make the function reach zero at finite distance. Thus $\phi_\infty$ is bounded below away from zero outside a compact set. If the orbit space is a line, applying this at both ends makes $\phi_\infty$ constant. Now~\eqref{hdm:eq:limit-radius-bound} gives $\sup_N R_{h(0)}<\infty$.

The scalar curvature of $h(t)+dz^2$ is $R_{h(t)}$, so~\eqref{pre:eq:limit-harnack-zero} gives
$$
\partial_tR_{h(t)}(y)\geq0,\qquad
R_{h(t)}(y)\leq R_{h(0)}(y)\quad(y\in N,\ t\leq0).
$$
Thus the time-zero bound holds for all $t\leq0$. The bound $|\Rm|\leq C_nR$ then controls the full curvature.

We also verify that the curvature operator is nonnegative, as required in the definition of a $\kappa$-solution. In a frame adapted to~\eqref{hdm:eq:rotational-factor}, the curvature operator is diagonal on radial and orbit two-planes. Its eigenvalues are
$$
-\dfrac{\partial_\rho^2\phi_\infty}{\phi_\infty},\qquad
\dfrac{1-(\partial_\rho\phi_\infty)^2}{\phi_\infty^2}.
$$
Both are sectional curvatures and hence nonnegative. The conclusion extends across singular orbits by continuity.

To pass noncollapsing to $N$, take a ball in $N$ satisfying the required curvature bound. The corresponding product ball has the same bound, and
$$
\operatorname{Vol}_{h(t)+dz^2}B((y,0),r)
\leq2r\operatorname{Vol}_{h(t)}B(y,r).
$$
The product volume bound shows that $N$ is noncollapsed at all scales, with $\kappa'$ equal to half the product constant. Completeness follows from the splitting, and $R_{h(0)}(y_\infty)=1$ gives nonflatness.
\end{proof}

It remains to prove that $N$ is noncompact. If $N$ were compact, the rescaled metrics on the entire level sets $\Sigma_{f(x_i)}$ would converge to a metric on $N$, giving a uniform volume bound. We will contradict this bound by finding arbitrarily long necks on the same levels. Assumption \textup{(H3)} identifies the asymptotic shrinker used to construct these necks. The next lemma finds points on each prescribed level whose reduced distance stays bounded at a time comparable to the level value.

For the canonical flow based at $(p,0)$, write the reduced distance in static coordinates as $\lambda$. Then
\begin{equation}\label{hdm:eq:static-reduced-distance}
\begin{aligned}
\Lambda(x,T)&=\inf_\gamma\int_0^T\sqrt{t}\,
\bigl(R(\gamma(t))+|\dot\gamma(t)-\nabla f|^2\bigr)\,dt,\\
\lambda(x,T)&=\dfrac{\Lambda(x,T)}{2\sqrt{T}},
\end{aligned}
\end{equation}
where $\gamma(0)=p$ and $\gamma(T)=x$. Equivalently, $\lambda(x,T)=\ell(\Phi_T(x),T)$, where $\ell$ is the reduced distance in the canonical flow. This coordinate formula and the existence of points with $\lambda(\cdot,T)\leq \dfrac{n}{2}$ are recalled in~\cite[Section~2.1]{BCMZ23}.

\begin{lemma}\label{hdm:lem:bounded-reduced-centers}
For every sufficiently large $s$, there exist $x_s\in\Sigma_s$ and $\tau_s\in[\dfrac{s}{2},6s]$ such that $\lambda(x_s,\tau_s)\leq n\sqrt{3}$.
\end{lemma}

\begin{proof}
Choose $p_T$ with $\lambda(p_T,T)\leq \dfrac{n}{2}$ and a minimizing curve $\gamma$ for $\Lambda(p_T,T)$. We will reach $\Sigma_s$ along this curve. First we estimate $f(p_T)$. Expanding the square, using $R+|\nabla f|^2=1$, and integrating the cross term by parts give
\begin{equation}\label{hdm:eq:center-potential}
\begin{aligned}
\Lambda(p_T,T)
&=\dfrac{2}{3}T^{\frac{3}{2}}+\int_0^T\sqrt{t}\,|\dot\gamma|^2\,dt
-2\sqrt{T}\,f(p_T)+\int_0^T\dfrac{f(\gamma(t))}{\sqrt{t}}\,dt\\
&\geq\dfrac{2}{3}T^{\frac{3}{2}}-2\sqrt{T}\,f(p_T).
\end{aligned}
\end{equation}
Here $f\geq0$ and $f(p)=0$. Since $\Lambda(p_T,T)\leq n\sqrt{T}$, we obtain $f(p_T)\geq \dfrac{T}{3}-\dfrac{n}{2}$.

Taking $T=6s$ places the endpoint beyond $\Sigma_s$ for large $s$. The curve therefore crosses $\Sigma_s$ at some time $\tau_s\leq T$; put $x_s=\gamma(\tau_s)$. We also need this crossing time to be comparable to $s$. Using $|\nabla f|\leq1$ and weighted Cauchy--Schwarz,
$$
\begin{aligned}
s&=\int_0^{\tau_s}\bigl(|\nabla f|^2+
\langle\nabla f,\dot\gamma-\nabla f\rangle\bigr)\,dt\\
&\leq\tau_s+
\left(\int_0^{\tau_s}t^{-\frac{1}{2}}\,dt\right)^{\frac{1}{2}}
\left(\int_0^{\tau_s}\sqrt{t}\,|\dot\gamma-\nabla f|^2\,dt\right)^{\frac{1}{2}}\\
&\leq\tau_s+\bigl(2\sqrt{\tau_s}\Lambda(p_T,T)\bigr)^{\frac{1}{2}}
\leq\tau_s+\sqrt{2n}(T\tau_s)^{\frac{1}{4}}
\leq\tau_s+\sqrt{12ns}.
\end{aligned}
$$
Thus $\tau_s\geq \dfrac{s}{2}$ for large $s$. It remains to bound the reduced distance at the crossing. The integrand in~\eqref{hdm:eq:static-reduced-distance} is nonnegative, so truncation does not increase the action beyond $\Lambda(p_T,T)$. Hence
$$
\lambda(x_s,\tau_s)\leq\dfrac{n\sqrt{T}}{2\sqrt{\tau_s}}\leq n\sqrt{3}.
$$
\end{proof}

An $\varepsilon$-neck in a level set is an embedded region parametrized by $\mathbb S^{n-2}\times(-\varepsilon^{-1},\varepsilon^{-1})$. After multiplying the induced metric by the scalar curvature $R_g$ at the center, it is $\varepsilon$-close in $C^{\lfloor\varepsilon^{-1}\rfloor}$ to the round product metric of scalar curvature one. Choose $\varepsilon$ small enough that this norm controls the metric and volume form.

We now use the reduced-distance bound to obtain a neck centered at $x_s$. We also prove $c\leq sR(x_s)\leq C$, so the rescaled metrics $s^{-1}g$ and $R(x_s)g$ are comparable.

\begin{prop}\label{hdm:prop:long-necks}
There are constants $c,C>0$ and points $x_s\in\Sigma_s$, defined for all sufficiently large $s$, with the following properties.
\begin{enumerate}
\item[\textup{(i)}] The scalar curvature at $x_s$ satisfies
\begin{equation}\label{hdm:eq:center-curvature-scale}
c\leq sR(x_s)\leq C.
\end{equation}
\item[\textup{(ii)}] For each sufficiently small $\varepsilon>0$, the level $\Sigma_s$ contains an $\varepsilon$-neck centered at $x_s$ whenever $s\geq s_\varepsilon$.
\end{enumerate}
\end{prop}

\begin{proof}
\textup{(i)} Choose $x_s,\tau_s$ as in Lemma~\ref{hdm:lem:bounded-reduced-centers}. Set $y_s=\Phi_{\tau_s}(x_s)$, so $\ell(y_s,\tau_s)\leq n\sqrt{3}$. To use convergence to an asymptotic shrinker, we first estimate the distance from $y_s$ to an $\ell$-center. The conjugate heat kernel has a lower bound in terms of reduced distance and a Gaussian upper bound from the entropy bound:
$$
(4\pi\tau_s)^{-\frac{n}{2}}e^{-n\sqrt{3}}
\leq K(p,0\mid y_s,-\tau_s)
\leq C\tau_s^{-\frac{n}{2}}
\exp\left(-\dfrac{d_{g(-\tau_s)}(y_s,z_s)^2}{C\tau_s}\right),
$$
where $z_s$ is an $H_n$-center. These are the estimates in~\cite[proof of Lemma~2.5]{BCMZ23}. They give $d_{g(-\tau_s)}(y_s,z_s)\leq C\sqrt{\tau_s}$. An $\ell$-center satisfies the same bound, since its reduced distance is at most $\dfrac{n}{2}$. It therefore lies within $C\sqrt{\tau_s}$ of $y_s$.

We next identify the shrinker. Assumption \textup{(H3)} gives one cylindrical tangent flow at infinity. The canonical flow has bounded curvature on compact time intervals and a uniform entropy lower bound, as verified in Lemma~\ref{pre:lem:cmz}. Together with \textup{(H3)}, these properties satisfy the hypotheses of~\cite[Theorem~7.9]{FL26}. Hence every tangent flow at infinity is the standard shrinking cylinder $\mathbb S^{n-2}\times\mathbb R^2$.

Given $s_i\to\infty$, take a subsequence with $\dfrac{\tau_{s_i}}{s_i}\to a\in[\dfrac{1}{2},6]$. By~\cite[Theorem~A.6]{CMZ25}, the rescaled flows based at $\ell$-centers converge smoothly to a complete asymptotic shrinker. The rescaled distances from $y_{s_i}$ to these centers are bounded, so we may recenter at $y_{s_i}$. The limiting shrinker is the standard cylinder. Pulling back to the static metric by $\Phi_{-\tau_{s_i}}$ gives
\begin{equation}\label{hdm:eq:layer-center-cylinder}
(M,s_i^{-1}g,x_{s_i})\longrightarrow
(\mathbb S^{n-2}\times\mathbb R^2,g_{\mathrm{cyl}},x_\infty)
\end{equation}
smoothly on compact sets, with $g_{\mathrm{cyl}}$ at a finite positive scale. This is the argument of Claim~1 in~\cite[Proposition~4.5]{CMZ25}. The nonflat limit proves~\eqref{hdm:eq:center-curvature-scale}: a sequence violating either bound would contradict~\eqref{hdm:eq:layer-center-cylinder}.

\textup{(ii)} To deduce convergence of $\Sigma_{s_i}$, define on $M$
$$
g_i=s_i^{-1}g,\qquad f_i=\dfrac{f-s_i}{\sqrt{s_i}}.
$$
Use the convergence maps in~\eqref{hdm:eq:layer-center-cylinder}, and let $y_i$ correspond to $y$ in the limit cylinder.
These functions satisfy
$$
\Hess_{g_i}f_i=s_i^{-\frac12}\Ric_{g_i},\qquad
|\nabla^{g_i}f_i|_{g_i}^2(y_i)
=1-s_i^{-1}R_{g_i}(y_i),\qquad
f_i(x_{s_i})=0.
$$
On each compact subset of the cylinder, the pulled-back curvature and all its derivatives are bounded by smooth metric convergence. The normalized functions therefore have local bounds of all orders, by the argument on an exhaustion by compact sets in Proposition~\ref{hd:prop:Rq}. After a further subsequence, the pullbacks of $f_i$ converge in $C^\infty_{\rm loc}$ to a function with parallel unit gradient. The sphere has positive Ricci curvature, so this gradient lies in the flat factor. Its zero level is $\mathbb S^{n-2}\times\mathbb R$. Since $f_i^{-1}(0)=\Sigma_{s_i}$, the implicit function theorem applied after pullback gives smooth convergence of the level sets on each compact cylindrical region. Normalizing by $R(x_{s_i})$ makes the limiting scalar curvature one. Choose any fixed neck length. Since $s_i\to\infty$ was arbitrary, the conclusion holds on every sufficiently distant level.
\end{proof}

We now use the necks from Proposition~\ref{hdm:prop:long-necks} to exclude a compact factor $N$.

\begin{lemma}\label{hdm:lem:noncompact-factor}
The factor $N$ in~\eqref{hdm:eq:cmz-splitting} is noncompact.
\end{lemma}

\begin{proof}
Following~\cite[Proposition~4.6]{CMZ25}, suppose that $N$ is compact. We will show that the whole rescaled levels converge to $N$, then contradict their bounded volume using Proposition~\ref{hdm:prop:long-necks}. First we show that $R_i\to0$. Otherwise, take a subsequence with $R_i\to R_*>0$. Set $f_i=f-f(x_i)$ on $M$. These functions vanish at $x_i$, have gradient norm at most $R_i^{-\frac{1}{2}}$ in $g_i$, and satisfy $\Hess_{g_i}f_i=\Ric_{g_i}$. Smooth metric convergence and the diagonal subsequence argument in Proposition~\ref{hd:prop:Rq} give a further subsequence whose pullbacks have a global smooth limit $f_\infty$ satisfying
$$
\Hess_{h(0)+dz^2}f_\infty=\Ric_{h(0)+dz^2}.
$$
The $zz$ component gives $\partial_z^2 f_\infty=0$, so $f_\infty(y,z)=f_\infty(y,0)+a(y)z$. The mixed components give $\nabla_N a=0$. Since $N$ is connected, $a$ is constant. Taking the trace in the $N$ directions and integrating gives
$$
0=\int_N\Delta_{h(0)}f_\infty(\cdot,0)\,d\mu_{h(0)}
=\int_NR_{h(0)}\,d\mu_{h(0)}.
$$
This contradicts nonnegative scalar curvature and $R_{h(0)}(y_\infty)=1$.

Now $R_i\to0$. Write $s_i=f(x_i)$ and
$$
V_i=\sqrt{R_i}(f-s_i)\quad\text{on }M.
$$
Then $s_i\to\infty$ by properness, and after pullback to each compact subset of $N\times\mathbb R$,
$$
|\nabla^{g_i}V_i|_{g_i}^2
=1-R_iR_{g_i}\longrightarrow1,\qquad
\Hess_{g_i}V_i
=\sqrt{R_i}\Ric_{g_i}\longrightarrow0.
$$
The curvature terms are uniformly bounded there. Since $V_i(x_i)=0$, the same argument on an exhaustion by compact sets gives, after a further subsequence, a global smooth limit $V_\infty$ of the pullbacks, with parallel unit gradient. The restriction of $V_\infty$ to each compact slice $N\times\{z\}$ has zero Hessian. Taking the trace makes this restriction harmonic, and the maximum principle makes it constant. With $V_\infty(x_\infty)=0$, choose the sign of $z$ so that $V_\infty(y,z)=z$.

To bound the volume of the entire level, we establish convergence over all of $N$. After pullback to the compact slab $N\times[-\delta,\delta]$, the zero set of $V_i$ is a small graph over all of $N$. Indeed, for large $i$, the $z$ derivative is positive and the boundary values have opposite signs. The image of this graph under the convergence embedding is a compact embedded submanifold without boundary in $\Sigma_{s_i}$. Since the two manifolds have the same dimension, the image is open in $\Sigma_{s_i}$; compactness makes it closed. The level $\Sigma_{s_i}$ is connected by Lemma~\ref{pre:lem:proper}, so the image is the entire level. The whole rescaled level converges smoothly to $N$, so
\begin{equation}\label{hdm:eq:compact-layer-bounds}
\operatorname{Vol}_{R_i g}(\Sigma_{s_i})\leq C,\qquad
\dfrac{\max_{\Sigma_{s_i}}R}{R_i}\leq C.
\end{equation}

We now compare the neck volumes with this bound in the same scale. By Proposition~\ref{hdm:prop:long-necks}, choose $\varepsilon_i\to0$ diagonally so that $\Sigma_{s_i}$ contains an $\varepsilon_i$-neck centered at $y_i$. Its volume in $R(y_i)g$ is at least $c\varepsilon_i^{-1}$. Rescale this $(n-1)$-dimensional volume to $R_i g$ and use~\eqref{hdm:eq:compact-layer-bounds}. The result is bounded below by
$$
c\varepsilon_i^{-1}
\left(\dfrac{R_i}{R(y_i)}\right)^{\frac{n-1}{2}}
\geq c'\varepsilon_i^{-1}\longrightarrow\infty.
$$
This contradicts the bounded volume of the whole level in~\eqref{hdm:eq:compact-layer-bounds}.
\end{proof}

\begin{proof}[Proof of Theorem~\ref{thm:curvature-scale-limits}]
\textup{(1)} By Lemmas~\ref{hdm:lem:fixed-parallel-directions}, \ref{hdm:lem:bounded-factor}, and~\ref{hdm:lem:noncompact-factor}, $N$ is a complete, nonflat, noncompact, rotationally symmetric $\kappa'$-solution with bounded curvature. When $n\geq5$, these are the hypotheses of~\cite[Theorem~1.6]{LZ22}. Thus $N$ is a Bryant soliton up to scaling or a shrinking cylinder $\mathbb S^{n-2}\times\mathbb R$, possibly with a quotient. For $n=4$,~\cite[Theorem~1.3]{CMZ25} gives the stated three-dimensional factors.

It remains to exclude nontrivial cylindrical quotients in higher dimensions. Lift the connected rotation action to the universal cover $\mathbb S^{n-2}\times\mathbb R$. Its image is the full standard sphere rotation group and fixes the line. Deck transformations commute with this action: conjugation gives a continuous map into the discrete deck group. Cylinder isometries preserve the curved and flat factors. The orthogonal centralizer of $\operatorname{SO}(n-1)$ on $\mathbb R^{n-1}$ is $\{I,-I\}$. Thus a deck transformation acts on the sphere by the identity or the antipodal map.

A nonzero translation in the line component would make the quotient compact, contrary to Lemma~\ref{hdm:lem:noncompact-factor}. All line reflections have the same center, since two different centers give a nonzero translation. A reflection with identity sphere component has fixed points, so it is not a deck transformation. Move the common center to zero. The only remaining nontrivial noncompact quotients are
$$
\mathbb {RP}^{n-2}\times\mathbb R,
\qquad
(\mathbb S^{n-2}\times\mathbb R)/\bigl((x,z)\sim(-x,-z)\bigr).
$$
The first has projective orbits everywhere; the second has a projective orbit at $z=0$. Both contradict Lemma~\ref{hdm:lem:equivariance}. Thus no cylindrical quotient occurs.

\textup{(2)} Lemma~\ref{hdm:lem:equivariance} gives smooth convergence of the actions and identifies each nontrivial limiting orbit with the standard sphere. By Lemma~\ref{hdm:lem:fixed-parallel-directions}, every parallel vector field is orthogonal to these orbits and fixed by $G$.

\textup{(3)} If every $x_i$ lies on $\Gamma$, then every element of $G$ fixes $x_i$. Passing to the limit shows that $G$ fixes $x_\infty$. The cylinder has no fixed point. In $\mathrm{Bry}^{n-1}\times\mathbb R$, the fixed-point set is the product of the Bryant tip with the line. Thus the limiting model is $\mathrm{Bry}^{n-1}\times\mathbb R$, with the stated basepoint.
\end{proof}

The classification also gives an approximation at every sufficiently distant point on a prescribed space-time region.

\begin{lemma}\label{hdm:lem:uniform-models}
Fix $\varepsilon,L,T>0$ and an integer $k\geq0$. For every $x$ with $r(x)$ sufficiently large, there is a pointed model flow from~\eqref{hdm:eq:models}, normalized to have basepoint scalar curvature one at time zero, and a basepoint-preserving embedding of its time-zero ball of radius $L$ into $M$ such that
\begin{enumerate}
\item[\textup{(i)}] On this ball and for $-T\leq t\leq0$, the pullback of $R(x)g(R(x)^{-1}t)$ is $\varepsilon$-close in $C^k$ to the model flow.
\item[\textup{(ii)}] In the same charts, the Killing fields generating the coordinate-plane rotations are $\varepsilon$-close in $C^k$ to the corresponding model fields.
\end{enumerate}
The space-time norms are taken in the time-zero model metric and $dt^2$.
\end{lemma}

\begin{proof}
Fix $\varepsilon,L,T,k$ and suppose the conclusion fails. Choose points $x_i$ with $r(x_i)\to\infty$ at which at least one of the two bounds fails for every choice of model and comparison embedding.

\textup{(i)} Theorem~\ref{thm:curvature-scale-limits} gives a smoothly convergent subsequence with one of the model limits. On the prescribed ball and time interval, the convergence embeddings therefore satisfy the metric bound for all large $i$.

\textup{(ii)} By Lemma~\ref{hdm:lem:equivariance}, a further subsequence has smoothly convergent Killing fields in the same charts. Both bounds then hold for all large $i$, contrary to the choice of $x_i$.
\end{proof}

\subsection{Cylindrical Asymptotics and Curvature Scales}\label{sec:neck-stability}

In this subsection, we find a fixed outward gradient trajectory along which the metrics, rescaled by scalar curvature, converge to a round $\mathbb S^{n-2}\times\mathbb R^2$. We determine the curvature and orbit radius along this trajectory. We also prove convergence to the same cylinder uniformly at points with $\phi^2\geq\delta f$ as $f\to\infty$, for each fixed $\delta>0$.

Since $\Phi_t$ is generated by $-\nabla f$, the curve $t\mapsto\Phi_{-t}(x)$ follows $\nabla f$. Thus
\begin{equation}\label{hdn:eq:flow-direction}
g(t)=\Phi_t^*g,\qquad
\dfrac{d}{dt}f(\Phi_{-t} x)=|\nabla f|^2(\Phi_{-t} x).
\end{equation}
\begin{thm}\label{hdn:thm:reference-rate}
One can choose a point $x_*$ on some level set so that the trajectory $x(t)=\Phi_{-t}(x_*)$ has the following asymptotics as $t\to\infty$.
\begin{enumerate}
\item[\textup{(i)}] Its scalar curvature satisfies
\begin{equation}\label{hdn:eq:time-rate}
tR(x(t))\longrightarrow\dfrac{n-2}{2}.
\end{equation}
In particular, $R(x(t))\leq\dfrac{C}{1+t}$ for $t\geq0$.
\item[\textup{(ii)}] The potential satisfies
\begin{equation}\label{hdn:eq:potential-time}
f(x(t))=t-\dfrac{n-2}{2}\log t+o(\log t),
\end{equation}
and consequently $\dfrac{f(x(t))}{t}\to1$.
\item[\textup{(iii)}] The orbit radius satisfies
\begin{equation}\label{hdn:eq:orbit-radius-time}
\dfrac{\phi(x(t))^2}{f(x(t))}\longrightarrow2(n-3).
\end{equation}
\end{enumerate}
\end{thm}

Lemma~\ref{hdm:lem:uniform-models} approximates the flow at every sufficiently distant point by one of the two models on any fixed space-time region. To follow one trajectory, we need to recognize when its rescalings are close to the cylinder and to show that this closeness persists.

Let $\mathcal C$ be the round cylinder with scalar curvature one:
$$
\mathcal C=
\bigl(\mathbb S^{n-2}\times\mathbb R^2,
(n-2)(n-3)g_{\mathbb S^{n-2}}+g_{\mathbb R^2}\bigr).
$$
We call $x$ an $\varepsilon$-cylindrical center if $(M,R(x)g,x)$ is $\varepsilon$-close to $\mathcal C$ on the pointed ball of radius $\varepsilon^{-1}$ in $C^{\lfloor\varepsilon^{-1}\rfloor}$. Choose the smallness parameters to give at least $C^4$ control when using second derivatives of curvature. Write
$$
\mathcal H=\dfrac{\lambda_2}{R},\qquad
\lambda_1\leq\lambda_2\leq\cdots\leq\lambda_n,
$$
where the $\lambda_j$ are the eigenvalues of the Ricci tensor. This ratio is unchanged by constant rescaling, and
\begin{equation}\label{hdn:eq:ratio-time-direction}
\mathcal H_{g(-t)}(x)=\mathcal H_g(\Phi_{-t} x),\qquad t\geq0.
\end{equation}
On $\mathcal C$, the two Euclidean directions give $\lambda_1=\lambda_2=0$, so $\mathcal H=0$. On $\mathrm{Bry}^{n-1}\times\mathbb R$, the line gives $\lambda_1=0$, while $\lambda_2$ is the smallest Ricci eigenvalue of the Bryant factor. Thus $\mathcal H$ is the ratio of that eigenvalue to the scalar curvature of the Bryant factor.

The neck-stability argument follows~\cite[Lemma~4.4 and Theorem~4.6]{HS26}, using the models from Theorem~\ref{thm:curvature-scale-limits}. In dimension four, convergence along such a fixed trajectory was proved in~\cite[Propositions~3.4--3.6]{MMS26}.

We use the Bryant asymptotics from~\cite[Appendix~C, Lemma~18]{ACK12}. Write the $(n-1)$-dimensional Bryant soliton with tip scalar curvature $\Lambda>0$ as
$$
g_{\mathrm{Bry},\Lambda}=d\rho^2+h(\rho)^2g_{\mathbb S^{n-2}},
\qquad \Ric=\Hess b,
\qquad h(0)=0,\quad h'(0)=1,\quad b'(0)=0.
$$
As $\rho\to\infty$,
\begin{gather}
b'(\rho)\longrightarrow\sqrt{\Lambda},
\qquad h(\rho)h'(\rho)\longrightarrow\dfrac{n-3}{\sqrt{\Lambda}},
\label{ug:eq:bryant-y}\\
h(\rho)^2\sim\dfrac{2(n-3)}{\sqrt{\Lambda}}\rho,
\qquad h'(\rho)\longrightarrow0,
\qquad h(\rho)h''(\rho)\longrightarrow0,
\label{ug:eq:bryant-h}\\
R_B(\rho)h(\rho)^2\longrightarrow(n-2)(n-3),
\label{ug:eq:bryant-Rh}
\end{gather}
where $R_B$ is the scalar curvature. In particular, $h\to\infty$, $\dfrac{h'}{h}\to0$, and $h^2(h')^2$ is bounded on $[0,\infty)$.

To fix the constants in this normalization, put $y=hh'$. The soliton equation gives
\begin{equation}\label{ug:eq:bryant-linear}
y'+b'y=(n-3)-(n-4)(h')^2.
\end{equation}
The asymptotic expansion in~\cite[Appendix~C, Lemma~18]{ACK12} gives a positive finite limit for $y$. It also gives $h'\to0$ and $hh''\to0$. Thus
$$
R_B=(n-2)\dfrac{(n-3)(1-(h')^2)-2hh''}{h^2}\longrightarrow0.
$$
Hamilton's identity $R_B+(b')^2=\Lambda$ gives $b'\to\sqrt{\Lambda}$. By~\eqref{ug:eq:bryant-linear}, the limit of $y$ is $\dfrac{n-3}{\sqrt{\Lambda}}$. Integrate $(h^2)'=2y$ to obtain~\eqref{ug:eq:bryant-h}. The scalar curvature formula then gives~\eqref{ug:eq:bryant-Rh}.

Normalize the $(n-1)$-dimensional Bryant soliton to have scalar curvature one at its tip, and let
$$
\mathcal H_B(\rho)=\dfrac{\lambda_{\min}(\rho)}{R_B(\rho)},
$$
where $\rho$ is distance from the tip. By~\cite[Lemma~A.3]{HS26}, in every dimension $n-1\geq3$,
\begin{equation}\label{bg:bryant-monotonicity}
\mathcal H_B(0)=\dfrac{1}{n-1},\qquad
\mathcal H_B'(\rho)<0\quad(\rho>0),\qquad
\lim_{\rho\to\infty}\mathcal H_B(\rho)=0.
\end{equation}
Moreover, for every $0<\theta<\dfrac{1}{n-1}$ and $\eta>0$, there exists $T=T(n,\theta,\eta)>1$ such that its canonical flow $g_B(t)$ satisfies
\begin{equation}\label{bg:bryant-ratio}
\mathcal H_{B,g_B(t)}(y)\leq\eta
\qquad\text{whenever }\mathcal H_B(y)\leq\theta\text{ and }t\leq-T.
\end{equation}

The radial and tangential Ricci eigenvalues are $b''$ and $\dfrac{b'h'}{h}$. The radial eigenvalue is smaller away from the tip. The soliton equations give the identity used in~\cite[Lemma~A.3]{HS26}:
\begin{equation}\label{hdn:eq:ratio-ode}
\mathcal H_B'
=\dfrac{h'}{h}\bigl(1-(n-1)\mathcal H_B\bigr)
+b'\mathcal H_B(2\mathcal H_B-1),
\qquad 0<\mathcal H_B<\dfrac{1}{n-1}.
\end{equation}
At a positive critical radius of $\mathcal H_B$, differentiating~\eqref{hdn:eq:ratio-ode} gives
$$
\mathcal H_B''=
\left(\dfrac{h'}{h}\right)'\bigl(1-(n-1)\mathcal H_B\bigr)
+b''\mathcal H_B(2\mathcal H_B-1)<0.
$$
Here $(\dfrac{h'}{h})'<0$, $b''>0$, and $0<\mathcal H_B<\dfrac{1}{n-1}\leq\dfrac13$, so both displayed terms are negative. The tip expansion as $\rho\to0$ is $\mathcal H_B(\rho)=\dfrac{1}{n-1}-\dfrac{(n-3)\rho^2}{(n-1)^3(n+1)}+O(\rho^4)$. Hence $\mathcal H_B'<0$ near the tip. If $\mathcal H_B'$ had a first zero, its derivative there would be nonnegative, contradicting the displayed inequality. This proves strict monotonicity.
The limit at infinity also follows from~\eqref{ug:eq:bryant-h}--\eqref{ug:eq:bryant-Rh}, since $\mathcal H_B=-\dfrac{(n-2)hh''}{R_Bh^2}$.

To prove~\eqref{bg:bryant-ratio}, note that $\mathcal H_B(y)\leq\theta<\dfrac{1}{n-1}$ gives $\rho(y)\geq\rho_\theta>0$. The outward flow of $\nabla b$ has radial speed $b'(\rho)\geq b'(\rho_\theta)>0$. After time $\tau\geq0$, the radius is therefore at least $\rho_\theta+b'(\rho_\theta)\tau$. Since $\mathcal H_B$ decreases to zero, a time depending only on $n,\theta,\eta$ makes the ratio at most $\eta$. Outward time $\tau$ is canonical Ricci-flow time $-\tau$, as in~\eqref{hdn:eq:ratio-time-direction}.

We next characterize cylindrical centers by the ratio $\mathcal H$, extending the four-dimensional criterion in~\cite[Lemma~2.9]{MMS26}. By Theorem~\ref{thm:curvature-scale-limits}, for every $\varepsilon>0$ there are $\theta_\varepsilon>0$ and $S_\varepsilon$ such that
\begin{equation}\label{bg:cylindrical-detection}
\begin{gathered}
f(x)\geq S_\varepsilon,\qquad \mathcal H(x)\leq\theta_\varepsilon\\
\Longrightarrow\quad x\text{ is an }\varepsilon\text{-cylindrical center}.
\end{gathered}
\end{equation}
Conversely, for every $\theta>0$ there is $\delta>0$ such that
\begin{equation}\label{bg:cylindrical-converse}
x\text{ is a }\delta\text{-cylindrical center}
\quad\Longrightarrow\quad \mathcal H(x)<\theta.
\end{equation}

Implication~\eqref{bg:cylindrical-converse} follows from $C^2$ convergence to $\mathcal C$, whose second Ricci eigenvalue is zero. If~\eqref{bg:cylindrical-detection} failed, choose $x_i$ with $f(x_i)\to\infty$ and $\mathcal H(x_i)\to0$ that are not $\varepsilon$-cylindrical centers. Theorem~\ref{thm:curvature-scale-limits} gives a subsequential curvature-scale limit. If the limit were cylindrical, smooth convergence would make $x_i$ an $\varepsilon$-cylindrical center for all large $i$. If the limit were a Bryant product, convergence of the Ricci eigenvalues would give $\mathcal H(x_i)\to\mathcal H_B(y)>0$ at its basepoint $y$. Both alternatives are impossible.

The next lemma controls the rescaled geometry along a finite segment of an outward gradient trajectory. At the final point, the error is again bounded by the initial tolerance $\delta_\varepsilon$, so the same assertion can be applied repeatedly.

\begin{lemma}\label{hdn:lem:return}
For every $\varepsilon>0$, there are $\delta_\varepsilon\in(0,\varepsilon)$, $T_\varepsilon>1$, and $S_\varepsilon$ with the following property. If $f(x)\geq S_\varepsilon$ and $x$ is a $\delta_\varepsilon$-cylindrical center, then, with
$$
T_x=\dfrac{T_\varepsilon}{R(x)},
$$
the point $\Phi_{-t}(x)$ is an $\varepsilon$-cylindrical center for every $0\leq t\leq T_x$, and $\Phi_{-T_x}(x)$ is a $\delta_\varepsilon$-cylindrical center.
\end{lemma}

\begin{proof}
Choose $\theta_\varepsilon$ from~\eqref{bg:cylindrical-detection}. By~\eqref{bg:cylindrical-converse}, we can choose $0<\delta<\varepsilon$ so small that every $\delta$-cylindrical center satisfies
$$
\mathcal H\leq\min\left\{\dfrac{\theta_\varepsilon}{2},\dfrac{1}{10(n-1)}\right\}.
$$
Let $\theta_\delta$ be the constant in~\eqref{bg:cylindrical-detection} with $\varepsilon=\delta$. By~\eqref{bg:bryant-ratio}, there is $T_\varepsilon>1$ such that, on the Bryant flow with tip scalar curvature one,
$$
\mathcal H_{B,g_B(t)}(y)\leq\dfrac{\theta_\delta}{2}
\qquad\text{if }\mathcal H_B(y)\leq\dfrac{1}{10(n-1)}\text{ and }t\leq-T_\varepsilon.
$$

We claim that every sufficiently distant $\delta$-cylindrical center satisfies
\begin{equation}\label{hdn:eq:finite-ratio}
\mathcal H(\Phi_{-t} x)\leq\theta_\varepsilon\quad(0\leq t\leq T_x),
\qquad
\mathcal H(\Phi_{-T_x}x)\leq\theta_\delta.
\end{equation}
If the claim failed, choose $(x_i)$ with $r(x_i)\to\infty$ violating one inequality, and set $R_i=R(x_i)$. By Theorem~\ref{thm:curvature-scale-limits}, a subsequence of
$$
\bigl(M,R_i g(R_i^{-1}t),x_i\bigr),\qquad -T_\varepsilon\leq t\leq0,
$$
converges smoothly to a cylinder or to $\mathrm{Bry}^{n-1}\times\mathbb R$. By~\eqref{hdn:eq:ratio-time-direction}, the value of $\mathcal H$ at $x_i$ in the rescaled flow equals its value at $\Phi_{R_i^{-1}t}(x_i)$ in $g$. Since $\mathcal H=0$ on the cylinder, a cylindrical limit contradicts the chosen violation.

In the Bryant case, write the limiting flow as
$$
\bigl(\mathrm{Bry}^{n-1}\times\mathbb R,
R_0g_B(\dfrac{t}{R_0})+dz^2,(y,0)\bigr),
\qquad R_0=R_B(y)\leq1,
$$
where $g_B(0)$ has tip scalar curvature one. At time zero,
$$
\mathcal H_B(y)\leq\min\left\{\dfrac{\theta_\varepsilon}{2},\dfrac{1}{10(n-1)}\right\}.
$$
By~\eqref{bg:bryant-monotonicity}, the ratio is nonincreasing as Ricci-flow time decreases. It is therefore at most $\dfrac{\theta_\varepsilon}{2}$ throughout the interval. At the left endpoint, the unscaled Bryant time is $-\dfrac{T_\varepsilon}{R_0}\leq-T_\varepsilon$, so the ratio is at most $\dfrac{\theta_\delta}{2}$. In either model, the basepoint scalar curvature has a positive minimum on the compact time interval. Smooth convergence gives uniform convergence of the ratios. Thus~\eqref{hdn:eq:finite-ratio} holds for all large $i$, a contradiction.

Choose $S_\varepsilon$ large enough for the claim and for~\eqref{bg:cylindrical-detection} at both precisions $\varepsilon$ and $\delta$. Since $f(\Phi_{-t} x)$ is nondecreasing, that implication applies along the whole segment. Apply it to~\eqref{hdn:eq:finite-ratio} and set $\delta_\varepsilon=\delta$.
\end{proof}

\begin{prop}\label{hdn:prop:stability}
For every $\varepsilon>0$, there are $\delta_\varepsilon\in(0,\varepsilon)$ and $S_\varepsilon$ such that any $\delta_\varepsilon$-cylindrical center $x$ with $f(x)\geq S_\varepsilon$ satisfies
$$
\Phi_{-t}(x)\text{ is an }\varepsilon\text{-cylindrical center for every }t\geq0.
$$
\end{prop}

\begin{proof}
Use the constants of Lemma~\ref{hdn:lem:return} and define inductively
$$
t_0=0,\qquad x_j=\Phi_{-t_j}(x),\qquad
t_{j+1}=t_j+\dfrac{T_\varepsilon}{R(x_j)}.
$$
Each $x_j$ is a $\delta_\varepsilon$-cylindrical center and satisfies $f(x_j)\geq f(x)\geq S_\varepsilon$. Since $R\leq1$, each time increment is at least $T_\varepsilon>1$, so $t_j\to\infty$. Lemma~\ref{hdn:lem:return} shows that $\Phi_{-t}(x)$ is an $\varepsilon$-cylindrical center for every $t\in[t_j,t_{j+1}]$.
\end{proof}

We now show that the rescaled metrics converge to the cylinder along the same trajectory. This will determine the limits of $tR(x(t))$ and $\dfrac{\phi(x(t))^2}{f(x(t))}$ in Theorem~\ref{hdn:thm:reference-rate}.

\begin{prop}\label{hdn:prop:all-cylinders}
There exist $\varepsilon_*>0$ and $S_*>0$ such that the outward trajectory $x(t)=\Phi_{-t}(x_*)$ from any $\varepsilon_*$-cylindrical center with $f(x_*)\geq S_*$ has the following property: for every $\eta>0$, there is $t_\eta$ such that $x(t)$ is an $\eta$-cylindrical center for all $t\geq t_\eta$.
\end{prop}

\begin{proof}
Choose $\varepsilon_0>0$ so small that every $\varepsilon_0$-cylindrical center has $\mathcal H<\dfrac{1}{2(n-1)}$. Apply Proposition~\ref{hdn:prop:stability} with precision $\varepsilon_0$ and set $\varepsilon_*=\delta_{\varepsilon_0}$. With $S_*$ sufficiently large, the entire trajectory satisfies
\begin{equation}\label{hdn:eq:tip-gap}
\mathcal H(x(t))<\dfrac{1}{2(n-1)},\qquad t\geq0.
\end{equation}
Equation~\eqref{hd:eq:proper} also gives $|\nabla f|\geq c>0$ along it. Hence
$$
f(x(t))\geq f(x_*)+c^2t,
$$
so $r(x(t))\to\infty$ as $t\to\infty$.

Fix $\eta>0$ and take $\delta_\eta,S_\eta$ from Proposition~\ref{hdn:prop:stability}. We claim that the trajectory reaches a $\delta_\eta$-cylindrical center in $\{f\geq S_\eta\}$. Otherwise, choose $t_i\to\infty$. By Theorem~\ref{thm:curvature-scale-limits}, the flows based at $x(t_i)$ and rescaled by $R_i=R(x(t_i))$ subconverge to a cylinder or a Bryant product. If the limit is a cylinder, smooth convergence makes $x(t_i)$ a $\delta_\eta$-cylindrical center for all large $i$, contrary to the choice of the trajectory.

If the limit is $\mathrm{Bry}^{n-1}\times\mathbb R$,~\eqref{hdn:eq:tip-gap} places its basepoint away from the tip. Equation~\eqref{bg:bryant-ratio} gives a fixed backward rescaled time $-T$ at which $\mathcal H<\dfrac{\theta_{\delta_\eta}}{2}$. Smooth convergence and~\eqref{hdn:eq:ratio-time-direction} give
$$
\mathcal H(y_i)<\theta_{\delta_\eta},\qquad
y_i=\Phi_{-R_i^{-1}T}(x(t_i)).
$$
The points lie on the same trajectory, with $f(y_i)\geq f(x(t_i))\to\infty$. By~\eqref{bg:cylindrical-detection}, they are $\delta_\eta$-cylindrical centers, again a contradiction. Once the trajectory reaches such a center with $f\geq S_\eta$, Proposition~\ref{hdn:prop:stability} shows that every later point is an $\eta$-cylindrical center.
\end{proof}

\begin{proof}[Proof of Theorem~\ref{hdn:thm:reference-rate}]
By~\eqref{hdm:eq:layer-center-cylinder} in the proof of Proposition~\ref{hdm:prop:long-necks} and~\eqref{hdm:eq:center-curvature-scale}, sufficiently distant levels contain cylindrical centers of arbitrarily high precision. Choose such a center satisfying Proposition~\ref{hdn:prop:all-cylinders}. By a rotation we may take it on the chosen meridian of its level; denote it by $x_*$.

\textup{(i)} Along $x'(t)=\nabla f$, the steady scalar curvature identity gives
\begin{equation}\label{hdn:eq:inverse-R}
\dfrac{d}{dt}\dfrac{1}{R(x(t))}
=\dfrac{\Delta_M R+2|\Ric|^2}{R^2}(x(t)).
\end{equation}
By Proposition~\ref{hdn:prop:all-cylinders}, $(M,R(x(t))g,x(t))$ converges smoothly to $\mathcal C$ as $t\to\infty$. The cylinder has constant scalar curvature and $n-2$ equal nonzero Ricci eigenvalues. The following ratios are unchanged by rescaling, so
$$
\dfrac{\Delta_M R}{R^2}(x(t))\longrightarrow0,
\qquad
\dfrac{|\Ric|^2}{R^2}(x(t))\longrightarrow\dfrac{1}{n-2}.
$$
Thus $(\dfrac{1}{R(x(t))})'\to\dfrac{2}{n-2}$. Integration gives $tR(x(t))\to\dfrac{n-2}{2}$. Enlarge the constant on a finite time interval to obtain the upper bound.

\textup{(ii)} We integrate the identity
$$
\dfrac{d}{dt}f(x(t))=1-R(x(t)).
$$
Since $R(x(t))=\dfrac{n-2}{2t}+o(t^{-1})$, integration from any fixed positive time gives
$$
f(x(t))=t-\dfrac{n-2}{2}\log t+o(\log t).
$$
Indeed, an error bounded in absolute value by $\varepsilon t^{-1}$ for large $t$ contributes at most $\varepsilon\log t+O(1)$. This proves~\eqref{hdn:eq:potential-time} and $\dfrac{f(x(t))}{t}\to1$.

\textup{(iii)} The equivariant convergence in Theorem~\ref{thm:curvature-scale-limits} identifies the sphere orbits with the spherical factor of $\mathcal C$. Thus
$$
R(x(t))\phi(x(t))^2\longrightarrow(n-2)(n-3).
$$
Dividing this limit by $f(x(t))R(x(t))\to\dfrac{n-2}{2}$ proves~\eqref{hdn:eq:orbit-radius-time}.
\end{proof}

We next prove convergence of the induced metrics on $\Sigma_s$ after rescaling, following~\cite[Lemma~2.8]{MMS26}. Parametrize the trajectory through $x_*$ by $s=f$ and denote it by $q(s)$. The normalized gradient flow preserves the chosen half and its boundary $\Gamma$. By Lemma~\ref{pre:lem:proper} it gives diffeomorphisms between any two positive levels. Thus $q(s)$ lies in the interior of $\sigma_s$ for every $s>0$. The cylindrical convergence along this trajectory and the rate in Theorem~\ref{hdn:thm:reference-rate} give, as $s\to\infty$,
$$
(M,s^{-1}g,q(s))\longrightarrow
\bigl(\mathbb S^{n-2}\times\mathbb R^2,
2(n-3)g_{\mathbb S^{n-2}}+g_{\mathbb R^2}\bigr)
$$
locally smoothly, and the induced level sets satisfy
\begin{equation}\label{hdn:eq:reference-layer}
(\Sigma_s,s^{-1}g_s,q(s))\longrightarrow
\bigl(\mathbb S^{n-2}\times\mathbb R,
2(n-3)g_{\mathbb S^{n-2}}+d\xi^2\bigr).
\end{equation}
From now on, take $q(s)$ as the origin of signed arclength $z$ on $\sigma_s$, increasing toward $p_+(s)$. Let $d_\pm(s)$ be the arclengths from $q(s)$ to $p_\pm(s)$, respectively. Extending $z$ as a constant on each sphere orbit, write $g_s=dz^2+F(z,s)^2g_{\mathbb S^{n-2}}$. For each fixed $L<\infty$, the $z$-coordinate domain contains the interval $[-L\sqrt{s},L\sqrt{s}]$ for all large $s$, and
\begin{equation}\label{hdn:eq:reference-profile}
s^{-\frac{1}{2}}F(\sqrt{s}\,\xi,s)\longrightarrow\sqrt{2(n-3)}
\end{equation}
in $C^\infty([-L,L])$ as $s\to\infty$.

By Theorem~\ref{hdn:thm:reference-rate}, $sR(q(s))\to\dfrac{n-2}{2}$. The factor taking $R(q(s))g$ to $s^{-1}g$ therefore tends to $\dfrac{2}{n-2}$. A constant change of Euclidean coordinates gives the stated limit of $(M,s^{-1}g,q(s))$.

To identify the level sets, take any sequence $s_i\to\infty$ and set
$$
R_i=R(q(s_i)),\qquad g_i(t)=R_i g(R_i^{-1}t),\qquad
f_i=\sqrt{R_i}(f-s_i).
$$
Use the convergence maps from the cylinder $\mathcal C$, and write $g_i=g_i(0)$. Since $R_i\to0$ and the pulled-back curvature is uniformly bounded on each compact set, the pulled-back functions satisfy
\begin{equation}\label{hdn:eq:potential-limit}
\begin{aligned}
\Hess_{g_i}f_i
&=\sqrt{R_i}\Ric_{g_i}\longrightarrow0,\\
|\nabla^{g_i}f_i|_{g_i}^2
&=1-R_iR_{g_i}\longrightarrow1.
\end{aligned}
\end{equation}
The functions vanish at $q(s_i)$. The derivative bounds and diagonal argument in Proposition~\ref{hd:prop:Rq} give, after a further subsequence, convergence of their pullbacks to $f_\infty$ in $C^\infty_{\rm loc}(\mathcal C)$. Its gradient is parallel, has unit length, and lies in $\mathbb R^2$, so $f_\infty^{-1}(0)=\mathbb S^{n-2}\times\mathbb R$. Applying the implicit function theorem to the pulled-back functions gives smooth convergence of $\Sigma_{s_i}=f_i^{-1}(0)$ on each compact subset of the limiting zero set. Rescaling by $\dfrac{2}{n-2}$ proves~\eqref{hdn:eq:reference-layer}. The equivariant convergence identifies the sphere orbits, and parametrizing the remaining direction by meridian arclength gives~\eqref{hdn:eq:reference-profile}. Every subsequence has the same limits, so both conclusions hold as $s\to\infty$.

Next we prove that all points of $\Sigma_s$ with $\phi^2\geq\delta s$, for fixed $\delta>0$, have cylindrical limits after rescaling by their scalar curvature. We first show that $sA_\pm(s)\to\infty$. Thus the tip curvatures are larger than the curvature along $q(s)$ by a factor tending to infinity.

\begin{lemma}\label{hdn:lem:axis-scale}
As $s\to\infty$, the scalar curvatures $A_\pm(s)=R(p_\pm(s))$ at the axis points $p_\pm(s)\in\Sigma_s$ satisfy
$$
\left(\dfrac{1}{A_\pm}\right)'(s)\longrightarrow0,
\qquad sA_\pm(s)\longrightarrow\infty.
$$
\end{lemma}

\begin{proof}
By Theorem~\ref{thm:curvature-scale-limits}, rescaling the canonical flows about axis points gives $\mathrm{Bry}^{n-1}\times\mathbb R$, based at the tip times the line. The tip is fixed by the canonical flow, so its scalar curvature has zero time derivative. Smooth convergence of these rescaled flows, for any sequence with $s\to\infty$, gives
$$
\dfrac{2\Ric(\nabla f,\nabla f)}{A_\pm(s)^2}(p_\pm(s))\longrightarrow0.
$$
Indeed, this is the time derivative of scalar curvature at time zero in the flow rescaled by $A_\pm(s)$, since $\partial_tR_{g(t)}|_{t=0}=-\langle\nabla f,\nabla R\rangle=2\Ric(\nabla f,\nabla f)$.

The axis points move by $\dfrac{\nabla f}{|\nabla f|^2}$ when parametrized by $s$, and hence
$$
A_\pm'(s)=-\dfrac{2\Ric(\nabla f,\nabla f)}{|\nabla f|^2}(p_\pm(s)).
$$
The positive lower bound for $|\nabla f|$ outside a compact set now yields
$$
\left(\dfrac{1}{A_\pm}\right)'(s)
=\dfrac{2\Ric(\nabla f,\nabla f)}{|\nabla f|^2A_\pm(s)^2}(p_\pm(s))\longrightarrow0.
$$
Integration gives $\dfrac{1}{A_\pm(s)}=o(s)$, which is equivalent to $sA_\pm(s)\to\infty$.
\end{proof}

\begin{prop}\label{hdn:prop:high-radius}
Fix $\delta>0$ and consider points $x\in\Sigma_s$ with $\phi(x)^2\geq\delta s$. The following conclusions hold uniformly over these points as $s\to\infty$.
\begin{enumerate}
\item[\textup{(i)}] The pointed canonical flows rescaled by $R(x)$ converge to the round shrinking flow on $\mathbb S^{n-2}\times\mathbb R^2$, with time-zero metric $\mathcal C$. The induced metrics $R(x)g_s$ converge to the corresponding round $\mathbb S^{n-2}\times\mathbb R$. Both convergences are smooth on every fixed ball in the rescaled metrics; convergence of the flows also holds on every compact backward time interval.
\item[\textup{(ii)}] The scalar curvature and orbit radius satisfy
\begin{equation}\label{hdn:eq:high-radius-Rq}
R(x)\phi(x)^2\longrightarrow(n-2)(n-3).
\end{equation}
\end{enumerate}
\end{prop}

\begin{proof}
\textup{(i)} Take any $s_i\to\infty$ and $x_i\in\Sigma_{s_i}$ with $\phi(x_i)^2\geq\delta s_i$, and put $R_i=R(x_i)$. Proposition~\ref{hd:prop:Rq} gives
$$
R_i\leq\dfrac{C}{\delta s_i}\longrightarrow0.
$$
Lemma~\ref{hdn:lem:axis-scale} implies
$$
\dfrac{A_\pm(s_i)}{R_i}
=\dfrac{s_iA_\pm(s_i)}{s_iR_i}\longrightarrow\infty.
$$
The long-range estimate~\eqref{sec2:eq:long-range}, from~\cite[Theorem~A.10]{CMZ25}, consequently gives
$$
\sqrt{R_i}\,d_g(x_i,p_\pm(s_i))\longrightarrow\infty;
$$
otherwise $\dfrac{A_\pm(s_i)}{R_i}$ would be bounded along a subsequence. Distances in $(\Sigma_{s_i},g_{s_i})$ are at least the corresponding distances in $(M,g)$. Thus the distances from $x_i$ to both axis endpoints tend to infinity in $R_i g_{s_i}$.

By Theorem~\ref{thm:curvature-scale-limits}, the rescaled flows have a complete subsequential limit. Under its convergence maps, the pullbacks of $\sqrt{R_i}(f-s_i)$ satisfy the identities and compact-set estimates in~\eqref{hdn:eq:potential-limit}. After a further subsequence they converge in $C^\infty_{\rm loc}$ to a function with parallel unit gradient. A parallel vector field lies in the kernel of the Ricci tensor. On $\mathrm{Bry}^{n-1}\times\mathbb R$, the Bryant factor has positive Ricci curvature, so the limiting gradient is tangent to the line. On $\mathbb S^{n-2}\times\mathbb R^2$, the same argument shows that the gradient is tangent to $\mathbb R^2$. The rescaled level sets therefore converge to the Bryant factor or to $\mathbb S^{n-2}\times\mathbb R$.

On each original level consider the rotation of the chosen meridian through $x_i$. It is a minimizing geodesic. Indeed, meridian arclength is $1$-Lipschitz on the whole level, and the meridian realizes its coordinate differences. Its distances to both endpoints tend to infinity after rescaling, so these meridians converge to a complete minimizing line. Positive Ricci curvature and the Cheeger--Gromoll splitting theorem exclude such a line in the Bryant soliton. The rescaled level sets therefore converge to $\mathbb S^{n-2}\times\mathbb R$, and the rescaled flows on $M$ converge to $\mathbb S^{n-2}\times\mathbb R^2$.

\textup{(ii)} By equivariant convergence, the sphere orbits converge to the sphere factor of the cylinder. This factor has radius $\sqrt{(n-2)(n-3)}$ when the scalar curvature is one, proving~\eqref{hdn:eq:high-radius-Rq}. If any of the asserted convergences were not uniform, one could choose points in the region and a fixed positive error for which convergence fails. The subsequence argument just given produces convergence at those same points, a contradiction.
\end{proof}

\section{Neutral Asymptotics of the Orbit Radius}\label{sec:neutral-alternative}

In this section, we determine the leading term of $F(z,s)-\sqrt{2(n-3)s}$ near $q(s)$. After rescaling, the eigenfunctions of the linearized equation give two possible forms of this term. We exclude one possibility by comparing the radius derivatives at two points of the same level set. For the remaining possibility, we compute the coefficient of the quadratic eigenfunction and obtain an expansion for $F$ and an estimate for $D$.

\subsection{A Spectral Dichotomy for the Orbit Radius}\label{sec:spectral-analysis}

We study the equation for $F$ near the trajectory constructed in Subsection~\ref{sec:neck-stability}. We use the barriers and spectral decomposition in the Gaussian $L^2$ space from~\cite{ABDS22,Bre20,MMS26}, retaining the terms that depend on dimension.

In the arclength coordinate based at $q(s)$, the level metric is
$$
g_s=dz^2+F(z,s)^2g_{\mathbb S^{n-2}},
\qquad -d_-(s)\leq z\leq d_+(s).
$$
The endpoints are smooth poles, and $F>0$, $|F_z|\leq1$, and $F_{zz}<0$ in the interior. Equation~\eqref{hdn:eq:reference-profile} and Proposition~\ref{hdn:prop:high-radius} give, as $s\to\infty$,
\begin{equation}\label{hds:eq:reference-input}
s^{-\frac{1}{2}}F(\sqrt{s}\,\xi,s)\longrightarrow\sqrt{2(n-3)}
\quad\text{in }C^\infty_{\rm loc}(\mathbb R),
\end{equation}
and, for each fixed $\eta>0$,
\begin{equation}\label{hds:eq:high-radius-input}
|F_z|+|FF_{zz}|=o(1)
\quad\text{uniformly where }F\geq\eta\sqrt{s}.
\end{equation}
We derive the equation for $F$ by differentiating the level metric along the normalized gradient flow. Pull back the induced metrics to a fixed positive level by this flow and denote the resulting metrics by $\bar g_s$. The metric variation used in~\eqref{hd:eq:diameter-first-variation} gives
\begin{equation}\label{hd:eq:layer-evolution}
\partial_s\bar g_s=2\Ric_{\bar g_s}+2\mathcal E,\qquad
\mathcal E=\dfrac{\Ric_g|_{T\Sigma_s}}{|\nabla f|^2}-\Ric_{\bar g_s}.
\end{equation}

Here and below, tensors on $\Sigma_s$ are identified with their pullbacks. Write the error in meridian and orbit directions as
$$
\mathcal E=\mathcal E^{\rm rad}\,dz^2+\mathcal E^{\rm orb}g_{\mathbb S^{n-2}}.
$$
We first derive the equation for $F$ and estimate $\mathcal E$. Integration by parts gives two equivalent forms of the equation.

\begin{lemma}\label{hds:lem:radius-equation}
Let $z$ be signed arclength from any interior point transported by the normalized gradient flow.
\begin{enumerate}
\item In the coordinates $(z,s)$, the orbit radius satisfies
\begin{align}
-F_s={}&F_{zz}-\dfrac{(n-3)(1-F_z^2)}{F}
-(n-2)F_z\int_0^z\dfrac{F_{zz}(\eta,s)}{F(\eta,s)}\,d\eta
\notag\\
&-\dfrac{\mathcal E^{\rm orb}}{F}
+F_z\int_0^z\mathcal E^{\rm rad}(\eta,s)\,d\eta,
\label{hds:eq:F-unintegrated}\\
-F_s={}&F_{zz}-\dfrac{n-3+F_z^2}{F}
+(n-2)F_z\left\{\dfrac{F_z(0,s)}{F(0,s)}
-\int_0^z\dfrac{F_z(\eta,s)^2}{F(\eta,s)^2}\,d\eta\right\}
\notag\\
&-\dfrac{\mathcal E^{\rm orb}}{F}
+F_z\int_0^z\mathcal E^{\rm rad}(\eta,s)\,d\eta.
\label{hds:eq:F-integrated}
\end{align}
\item The tensor $\mathcal E$ is nonnegative. For every integer $j\geq0$, on all sufficiently high levels,
\begin{equation}\label{hd:eq:error-bounds}
|\bar\nabla^j\mathcal E|\leq C_j R^{2+\frac j2},
\end{equation}
where the derivatives and norm use the induced metric. On the open meridians of these levels,
\begin{equation}\label{hds:eq:error-input}
|\partial_z^j\mathcal E^{\rm rad}|\leq C_j F^{-4-j},
\qquad |\partial_z^j\mathcal E^{\rm orb}|\leq C_j F^{-2-j}.
\end{equation}
\end{enumerate}
\end{lemma}

\begin{proof}
(1) Along a normalized gradient trajectory, $z$ is the signed length of the meridian arc from the transported origin. Both the origin and the point on this trajectory move with the normalized gradient flow. The first variation of the arclength therefore gives
\begin{equation}\label{sec2:eq:arclength-drift}
\dfrac{\nabla f}{|\nabla f|^2}=\partial_s+b(z,s)\partial_z,\qquad
b(z,s)=\int_0^z\dfrac{\Ric(\partial_z,\partial_z)}{|\nabla f|^2}(\eta,s)\,d\eta.
\end{equation}
By~\eqref{hd:eq:layer-evolution}, the integrand in $b$ is $\Ric_{\bar g_s}(\partial_z,\partial_z)+\mathcal E^{\rm rad}$. Since $\Ric_{\bar g_s}(\partial_z,\partial_z)=-(n-2)\dfrac{F_{zz}}{F}$, this gives
$$
\dfrac{dz}{ds}
=-(n-2)\int_0^z\dfrac{F_{zz}}{F}\,d\eta
+\int_0^z\mathcal E^{\rm rad}\,d\eta.
$$
The orbit component of~\eqref{hd:eq:layer-evolution} is
$$
F(F_s+bF_z)=(n-3)(1-F_z^2)-FF_{zz}+\mathcal E^{\rm orb}.
$$
Substitution gives~\eqref{hds:eq:F-unintegrated}. Integration by parts yields
$$
\int_0^z\dfrac{F_{zz}}{F}\,d\eta
=\dfrac{F_z(z,s)}{F(z,s)}-\dfrac{F_z(0,s)}{F(0,s)}
+\int_0^z\dfrac{F_z^2}{F^2}\,d\eta.
$$
Substituting this identity into~\eqref{hds:eq:F-unintegrated} gives~\eqref{hds:eq:F-integrated}.

(2) Put $\nu=\dfrac{\nabla f}{|\nabla f|}$. The second fundamental form is $\II=|\nabla f|^{-1}\Ric_g|_{T\Sigma_s}$. In a $g$-orthonormal frame adapted to $\Sigma_s$, the Gauss equation reads
$$
(\Ric_{\bar g_s})_{ij}
=\Ric_{ij}-R_{\nu i j\nu}
+\dfrac{(R-\Ric_{\nu\nu})\Ric_{ij}
-\sum_{\ell\in T\Sigma_s}\Ric_{i\ell}\Ric_{\ell j}}{|\nabla f|^2}.
$$
Subtract this from $|\nabla f|^{-2}\Ric_{ij}$. The identity $|\nabla f|^2=1-R$ cancels the terms $R\Ric_{ij}$ and gives
\begin{equation}\label{hd:eq:error-tensor}
\mathcal E_{ij}=R_{\nu i j\nu}
+\dfrac{\Ric_{ij}\Ric_{\nu\nu}
+\sum_{\ell\in T\Sigma_s}\Ric_{i\ell}\Ric_{\ell j}}{|\nabla f|^2}.
\end{equation}

The curvature term in~\eqref{hd:eq:error-tensor} is nonnegative by $\sec\geq0$. The other terms are nonnegative because $\Ric\geq0$ and the matrix square of $\Ric|_{T\Sigma_s}$ is nonnegative. Thus $\mathcal E\geq0$, and in particular $\mathcal E^{\rm rad},\mathcal E^{\rm orb}\geq0$.

Differentiating the first identity in~\eqref{hd:eq:radial-Ric} and commuting derivatives of $\Hess f$ gives
$$
\begin{aligned}
-\dfrac{1}{2}\nabla^2_{ij}R-(\Ric^2)_{ij}
&=\sum_{\alpha=1}^n(\nabla_i\Ric_{j\alpha})\nabla_\alpha f\\
&=(\nabla_{\nabla f}\Ric)_{ij}+|\nabla f|^2R_{\nu i j\nu}.
\end{aligned}
$$
Combining this with the steady Ricci equation
$$
(\nabla_{\nabla f}\Ric)_{ij}
=-(\Delta_M\Ric)_{ij}
-2\sum_{\alpha,\beta=1}^nR_{i\alpha\beta j}\Ric_{\alpha\beta}
$$
yields
\begin{equation}\label{sec2:eq:normal-curvature}
|\nabla f|^2R_{\nu i j\nu}
=-\dfrac{1}{2}\nabla^2_{ij}R-(\Ric^2)_{ij}
+(\Delta_M\Ric)_{ij}
+2\sum_{\alpha,\beta=1}^nR_{i\alpha\beta j}\Ric_{\alpha\beta}.
\end{equation}
Here $(\Ric^2)_{ij}$ is the square of $\Ric_g$, with contraction in $g$. The right-hand side contains second derivatives of the curvature and terms quadratic in the curvature. After $j$ derivatives, each is bounded by $C_jR^{2+\frac{j}{2}}$ by~\eqref{hd:eq:derivatives}. Derivatives of $|\nabla f|^{-2}$ and of $\nu$ satisfy the corresponding bounds because $\Hess f=\Ric$ and $|\nabla f|$ is bounded below. The Gauss formula relates covariant derivatives in $g$ and $g_s$ through $\II=O(R)$. This proves~\eqref{hd:eq:error-bounds}.

To estimate derivatives in the meridian coordinate $z$, we first prove
\begin{equation}\label{sec2:eq:radius-derivatives}
F^j|\partial_z^{j+1}F|\leq C_j,\qquad j\geq0.
\end{equation}
For $j=0$, use concavity and the pole conditions. The Gauss equation and the preceding derivative estimates give
$$
|\bar\nabla^j\Rm_{\bar g_s}|
\leq C_jR^{1+\frac{j}{2}}\leq C_jF^{-2-j}.
$$
Along a meridian, differentiate the Jacobi equation $F_{zz}=-K_{\Sigma_s}^{\rm rad}F$:
$$
\partial_z^{j+2}F
=-\sum_{a=0}^j\binom ja
(\partial_z^aK_{\Sigma_s}^{\rm rad})(\partial_z^{j-a}F).
$$
Induction gives $|\partial_z^{j+2}F|\leq C_jF^{-j-1}$, proving~\eqref{sec2:eq:radius-derivatives}. Choose a unit orbit-tangent frame parallel along the meridian. In that frame the orbit component of $\mathcal E$ is $F^{-2}\mathcal E^{\rm orb}$. Differentiating $\mathcal E^{\rm orb}=F^2(F^{-2}\mathcal E^{\rm orb})$, each term is bounded by
$$
C_jF^{2-a}F^{-4-(j-a)}=C_jF^{-2-j}.
$$
This proves the bound for $\partial_z^j\mathcal E^{\rm orb}$ in~\eqref{hds:eq:error-input}. The bound for $\partial_z^j\mathcal E^{\rm rad}$ follows directly in the same parallel frame.
\end{proof}

To analyze the linearized equation, we need control of $F_z$ on intervals larger than a fixed multiple of $\sqrt{s}$. We first determine the maximum of $F$ and then compare $F_z^2$ with a barrier.
\begin{lemma}\label{hds:lem:maximum-radius}
Write $F_{\max}(s)=\max_zF(z,s)$. Then $\dfrac{F_{\max}(s)^2}{s}\to2(n-3)$ as $s\to\infty$. After a fixed translation of the level parameter, we may assume $F_{\max}(s)^2\geq2(n-3)s$.
\end{lemma}

\begin{proof}
At the unique maximum, $F_z=0$, so~\eqref{hds:eq:F-integrated} gives
$$
(F_{\max}^2)'=2(n-3)-2FF_{zz}+2\mathcal E^{\rm orb}\geq2(n-3).
$$
Equation~\eqref{hds:eq:reference-input} gives a positive lower bound for $\dfrac{F_{\max}}{\sqrt{s}}$. Thus~\eqref{hds:eq:high-radius-input} and~\eqref{hds:eq:error-input} imply $(F_{\max}^2)'=2(n-3)+o(1)$. Integration proves the limit and allows the fixed translation.
\end{proof}

For a positive integer $j$, set
$$
\mathcal N_j[w]=ww''-\dfrac{1}{2}(w')^2
+\dfrac{j-w}{x}w'+\dfrac{2jw(1-w)}{x^2}-jxw'.
$$

Use Brendle's barriers~\cite[Proposition~2.7]{Bre20} with the quantitative bounds from~\cite[Proposition~2.19]{MMS26}. There are fixed $r_*,N,L_0>0$ such that, for $L\geq L_0$, a positive barrier $\psi_L$ on $[\dfrac{r_*}{L},1+(100L^2)^{-1}]$ satisfies
\begin{equation}\label{hds:eq:original-barrier-ode}
\mathcal N_1[\psi_L]\leq
\begin{cases}
-\dfrac{1}{4}L^{-4}x^{-5},&x\geq \dfrac{N}{L},\\
-\dfrac{1}{2}L,&\dfrac{r_*}{L}\leq x\leq \dfrac{N}{L}.
\end{cases}
\end{equation}
Its value at the left endpoint is at least $\dfrac{3}{2}$. It satisfies $\psi_L\leq2L^{-2}x^{-2}$ for $x\geq \dfrac{N}{L}$, and $\psi_L\leq C_\theta L^{-2}$ for each fixed $\theta>0$ on $x\geq\theta$. The construction is $C^1$ and piecewise smooth, with finitely many joining points. At a joining point, the same strict inequality holds for a smooth test function that touches $\psi_L$ from below.

We now bound $F_z^2$ on each side of the maximum.
\begin{lemma}\label{hds:lem:barrier}
There exists $D_0>0$ such that, if $L\geq L_0$, $s_L\geq D_0L^3$, and
$$
\dfrac{F_{\max}(s)}{\sqrt{2(n-3)s}}
\leq1+\dfrac{1}{100L^2}\qquad(s\geq s_L),
$$
then
\begin{equation}\label{hds:eq:barrier-comparison}
F_z^2\leq(n-3)\psi_L
\left(\dfrac{F}{\sqrt{2(n-3)s}}\right)
\quad\text{for }s\geq s_L,\quad
F\geq\dfrac{r_*}{L}\sqrt{2(n-3)s}.
\end{equation}
The same comparison holds with $s+\mu$ in place of $s$ in the barrier, for each $\mu\geq0$, provided the corresponding maximum-radius condition and $s_L+\mu\geq D_0L^3$ hold.
\end{lemma}

\begin{proof}
On each component of the meridian after removing the maximum point, $F$ is strictly monotone. We may therefore use $r=F$ as a coordinate and write $V(r,s)=F_z^2$. The chain rule gives $\partial_r=F_z^{-1}\partial_z$, hence $V_r=2F_{zz}<0$. At fixed $r$, the level derivative is $\partial_s|_r=\partial_s|_z-\dfrac{F_s}{F_z}\partial_z$. Applying these identities to~\eqref{hds:eq:F-unintegrated} cancels the integral terms and gives
\begin{align}\label{hds:eq:slope-exact}
-V_s={}&VV_{rr}-\dfrac{1}{2}V_r^2
+\dfrac{n-3-V}{r}V_r+\dfrac{2(n-3)V(1-V)}{r^2}
\notag\\
&+\dfrac{\mathcal E^{\rm orb}}{r}V_r
-\dfrac{2F_z}{r}\partial_z\mathcal E^{\rm orb}
+\dfrac{2V}{r^2}\mathcal E^{\rm orb}+2V\mathcal E^{\rm rad}.
\end{align}
The integral involving $\dfrac{F_{zz}}{F}$ contributes $-\dfrac{(n-2)VV_r}{r}$. Combining it with the contribution from $-\dfrac{(n-3)(1-F_z^2)}{F}$ gives the coefficient of $V_r$. Since $V_r<0$ and $\mathcal E^{\rm orb}\geq0$, the first error term is nonpositive. The others are bounded by $C\sqrt{V}\,r^{-4}$ because $0\leq V\leq1$. Thus
\begin{equation}\label{hds:eq:slope-inequality}
-V_s\leq\mathcal Q_{n-3}[V]+C\sqrt{V}\,r^{-4},
\end{equation}
where, for a positive integer $j$,
$$
\mathcal Q_j[w]=ww_{rr}-\dfrac{1}{2}w_r^2
+\dfrac{j-w}{r}w_r+\dfrac{2jw(1-w)}{r^2}.
$$

Substitution of $w=(n-3)\psi_L$ gives, for every $n\geq4$,
\begin{equation}\label{hds:eq:barrier-identity}
\mathcal N_{n-3}[(n-3)\psi_L]
=(n-3)^2\mathcal N_1[\psi_L]
-2(n-3)^2(n-4)\dfrac{\psi_L^2}{x^2}.
\end{equation}
In particular, $(n-3)\psi_L$ is a strict barrier for $\mathcal N_{n-3}$.

The terms involving the second derivative, the squared first derivative, the first derivative, and dilation are $(n-3)^2$ times the corresponding terms in $\mathcal N_1$. The difference between the reaction terms is the last, nonpositive term in~\eqref{hds:eq:barrier-identity}.

Set $\Psi(r,s)=(n-3)\psi_L(x)$, where $x=\dfrac{r}{\sqrt{2(n-3)s}}$. Identity~\eqref{hds:eq:barrier-identity} gives
$$
-\Psi_s-\mathcal Q_{n-3}[\Psi]\geq\dfrac{n-3}{2s}
\begin{cases}
\dfrac{1}{4}L^{-4}x^{-5},&x\geq \dfrac{N}{L},\\
\dfrac{1}{2}L,&\dfrac{r_*}{L}\leq x\leq \dfrac{N}{L}.
\end{cases}
$$
At a contact point with $x\geq \dfrac{N}{L}$, we have $V=\Psi\leq2(n-3)L^{-2}x^{-2}$. Multiply~\eqref{hds:eq:slope-inequality} by $r^4$. The error is at most $CL^{-1}x^{-1}$, whereas $r^4(-\Psi_s-\mathcal Q_{n-3}[\Psi])$ is at least
$$
\dfrac{(n-3)^3}{2}sL^{-4}x^{-1}
\geq\dfrac{(n-3)^3D_0}{2}L^{-1}x^{-1}.
$$
For $\dfrac{r_*}{L}\leq x\leq \dfrac{N}{L}$, we have $V\leq1$, and $r^4(-\Psi_s-\mathcal Q_{n-3}[\Psi])$ is at least
$$
(n-3)^3sL x^4\geq(n-3)^3D_0r_*^4.
$$
Increasing $D_0$ makes these lower bounds strictly larger than the respective error bounds.

At $x=\dfrac{r_*}{L}$, $\Psi\geq\dfrac{3(n-3)}{2}>1\geq F_z^2$; at the maximum, $F_z=0<\Psi$. Fix $L$. Since the barrier has a positive minimum on its domain,~\eqref{hds:eq:high-radius-input} gives $F_z^2<\Psi$ for all large $s$. A first contact as $s$ decreases must lie inside a monotone side. The parabolic comparison principle in time $-s$ excludes it, including at joining points. Replacing $s$ by $s+\mu$ preserves this argument and the error bounds in $r$. In the lower bounds for $-\Psi_s-\mathcal Q_{n-3}[\Psi]$, it replaces $s$ by $s+\mu$.
\end{proof}

Use the fixed translation of $s$ in Lemma~\ref{hds:lem:maximum-radius}, so that $F_{\max}(s)^2\geq2(n-3)s$. The reference trajectory is the same, and a fixed shift preserves the preceding asymptotic estimates. With this translated level parameter, set
$$
\tau=-\log s,\qquad \xi=\dfrac{z}{\sqrt{s}},\qquad
U(\xi,\tau)=s^{-\frac{1}{2}}F(\sqrt{s}\,\xi,s)-\sqrt{2(n-3)}.
$$
The limit $s\to\infty$ corresponds to $\tau\to-\infty$. With $e^{\rm rad}=s\mathcal E^{\rm rad}$ and $e^{\rm orb}=\mathcal E^{\rm orb}$, equation~\eqref{hds:eq:F-integrated} becomes
\begin{align}\label{hds:eq:U-exact}
U_\tau={}&U_{\xi\xi}-\dfrac{\xi}{2}U_\xi
+\dfrac{1}{2}\bigl(\sqrt{2(n-3)}+U\bigr)
-\dfrac{n-3+U_\xi^2}{\sqrt{2(n-3)}+U}\notag\\
&+(n-2)U_\xi\left\{
\dfrac{U_\xi(0,\tau)}{\sqrt{2(n-3)}+U(0,\tau)}
-\int_0^\xi\dfrac{U_\xi(\eta,\tau)^2}{(\sqrt{2(n-3)}+U(\eta,\tau))^2}\,d\eta\right\}
+E,
\end{align}
where
$$
E=-\dfrac{e^{\rm orb}}{\sqrt{2(n-3)}+U}
+U_\xi\int_0^\xi e^{\rm rad}\,d\eta.
$$
The linearization at $U=0$ is
\begin{equation}\label{hds:eq:linear-operator}
\mathcal L=\partial_{\xi\xi}-\dfrac{\xi}{2}\partial_\xi+1.
\end{equation}
The errors $e^{\rm rad}$ and $e^{\rm orb}$ satisfy
\begin{equation}\label{hds:eq:scaled-error}
\begin{aligned}
|\partial_\xi^je^{\rm rad}|&\leq C_je^\tau
(\sqrt{2(n-3)}+U)^{-4-j},\\
|\partial_\xi^je^{\rm orb}|&\leq C_je^\tau
(\sqrt{2(n-3)}+U)^{-2-j}.
\end{aligned}
\end{equation}

To choose an expanding interval where the linearization approximates the equation, set
$$
\begin{aligned}
\rho_{\max}(\tau)&=e^{\frac{\tau}{4}}+\sup_\xi U(\xi,\tau),\\
\rho(\tau)&=\sup_{r\leq\tau}\rho_{\max}(r),\\
\delta(\tau)&=\rho(\tau)+\sup_{r\leq\tau}|U(0,r)|.
\end{aligned}
$$
Thus $\delta\geq\rho\geq e^{\frac{\tau}{4}}$ and $\delta\to0$ as $\tau\to-\infty$. The equation for $F_{\max}^2$ in the proof of Lemma~\ref{hds:lem:maximum-radius}, together with smooth convergence along $q(s)$, bounds the derivatives of $\rho_{\max}$ and $U(0,\tau)$ for sufficiently negative time. Their suprema over earlier times are locally Lipschitz, with $0\leq\delta'\leq C$ almost everywhere.

\begin{lemma}\label{hds:lem:gaussian}
For sufficiently negative $\tau$, let $I_\tau=\{|\xi|\leq2\delta(\tau)^{-\frac{1}{100}}\}$.
\begin{enumerate}
\item On $I_\tau$ one has $\sqrt{2(n-3)}+U\geq\dfrac{1}{2}\sqrt{2(n-3)}$ and
\begin{equation}\label{hds:eq:local-smallness}
|U|+|U_\xi|\leq C\delta^{\frac{1}{4}},\qquad
|U_{\xi\xi}|\leq C\delta^{\frac{1}{8}},\qquad
|\partial_\xi^jU|\leq C_j.
\end{equation}
\item Let $d\nu=(4\pi)^{-\frac{1}{2}}e^{-\frac{\xi^2}{4}}\,d\xi$, and choose a smooth cutoff function $\eta$ equal to one on $[-\dfrac{1}{2},\dfrac{1}{2}]$ and supported in $[-1,1]$. Set
$$
\widehat U=\eta(\delta^{\frac{1}{100}}\xi)U,\qquad
E_{\mathrm{tot}}(\tau)=\|\widehat U(\cdot,\tau)\|_{L^2_\nu}^2.
$$
Then, for almost every sufficiently negative $\tau$,
\begin{equation}\label{hds:eq:gaussian-error}
\partial_\tau\widehat U=\mathcal L\widehat U+\widehat N,
\qquad
\|\widehat N\|_{L^2_\nu}^2
\leq C\delta^{\frac{1}{100}}E_{\mathrm{tot}}
+C\exp(-c\delta^{-\frac{1}{50}})+Ce^{2\tau}.
\end{equation}
\end{enumerate}
\end{lemma}

\begin{proof}
(1) In Lemma~\ref{hds:lem:barrier}, take $L=c\rho(\tau)^{-\frac{1}{2}}$ and $s_L=e^{-\tau}$, with $c>0$ fixed and sufficiently small depending on $n$. The hypothesis on $F_{\max}$ holds at all later $s$, since $\rho$ is a supremum over earlier rescaled times. Also, $\rho\geq e^{\frac{\tau}{4}}$ gives $s_L\geq D_0L^3$ for sufficiently negative $\tau$. Thus $|U_\xi|^2\leq C\rho$ wherever $\dfrac{F}{\sqrt{s}}$ has a fixed positive lower bound. At $\xi=0$, we have $|U(0,\tau)|\leq\delta$. As long as $\sqrt{2(n-3)}+U$ is at least half the cylinder radius, integration of $|U_\xi|\leq C\delta^{\frac{1}{2}}$ from the origin gives
$$
|U|\leq\delta+C\delta^{\frac{1}{2}-\frac{1}{100}}
$$
for $|\xi|\leq4\delta^{-\frac{1}{100}}$. The right-hand side tends to zero, so the radius cannot reach half the cylinder radius in this interval. This proves the lower bound for the radius and the first estimate in~\eqref{hds:eq:local-smallness}. Equation~\eqref{sec2:eq:radius-derivatives} bounds every fixed higher derivative of $U$. Interpolating the bound for $U_\xi$ with the third derivative bound gives the estimate for $U_{\xi\xi}$ on the smaller interval $I_\tau$.

(2) Subtract $\mathcal LU$ from~\eqref{hds:eq:U-exact}. The terms without derivatives of $U$ are $O(U^2)$, with squared integral at most $C\delta^{\frac{1}{2}}\int U^2\,d\nu$. To bound the integral of $U_\xi^4$, integrate the derivative of $UU_\xi^3$ against the Gaussian weight. Use a cutoff supported in $I_\tau$ and equal to one on $\dfrac{1}{2} I_\tau$. On its support, $\xi U_\xi=O(\delta^{\frac{1}{4}-\frac{1}{100}})$ and $U_{\xi\xi}=O(\delta^{\frac{1}{8}})$. Cauchy--Schwarz and the decay of the Gaussian weight give
$$
\int_{\frac{1}{2} I_\tau}|U_\xi|^4\,d\nu
\leq C\delta^{\frac{1}{100}}\int_{I_\tau}U^2\,d\nu
+C\exp(-c\delta^{-\frac{1}{50}}).
$$
Concavity gives $|U_\xi(0)|^2\leq C\int_{-5}^5U^2\,d\nu$: use an interval to the left if $U_\xi(0)\geq0$, and to the right otherwise. Combine this with~\eqref{hds:eq:local-smallness} to obtain the same bound for $|U_\xi(0)|^4$.

For $\eta$ between $0$ and $\xi$, concavity gives
$$
|U_\xi(\eta)|\leq\max\{|U_\xi(0)|,|U_\xi(\xi)|\}.
$$
The bounds for $\int U_\xi^4\,d\nu$ and $|U_\xi(0)|^4$ also control the nonlocal integral in~\eqref{hds:eq:U-exact}, since $|\xi|\leq2\delta^{-\frac{1}{100}}$ and $U_\xi$ is small. Equation~\eqref{hds:eq:scaled-error} bounds the squared $L^2_\nu$ norm of $E$ by $Ce^{2\tau}$, since every polynomial moment of the Gaussian weight is finite.

The spatial and temporal cutoff derivatives are supported where $|\xi|\asymp\delta^{-\frac{1}{100}}$. By the bound for $\delta'$, they grow at most as a fixed power of $\delta^{-1}$. On this support, the Gaussian weight is at most $C\exp(-c\delta^{-\frac{1}{50}})$, which remains exponentially small after multiplication by any fixed power of $\delta^{-1}$. The same estimate bounds the integral of $U^2$ where the cutoff is not one, so we may replace $\int_{I_\tau}U^2\,d\nu$ by $E_{\mathrm{tot}}$ with this error. This proves~\eqref{hds:eq:gaussian-error}, using the one-dimensional estimates of~\cite[Lemmas~3.16--3.18]{ABDS22}.
\end{proof}

The Hermite eigenvalues of $\mathcal L$ in $L^2_\nu$ are $1,\dfrac{1}{2},0,-\dfrac{1}{2},\ldots$. Let $P_+,P_0,P_-$ be the orthogonal projections onto the closed subspaces spanned by eigenfunctions with positive, zero, and negative eigenvalues, respectively, and write $E_j(\tau)=\|P_j\widehat U(\cdot,\tau)\|_{L^2_\nu}^2$ for $j\in\{+,0,-\}$. In particular, the range of $P_+$ is spanned by $1$ and $\xi$, and the range of $P_0$ is spanned by $\xi^2-2$. To compare the three components over all earlier times, define
$$
q_0=8-\dfrac{1}{200},\qquad
\Lambda(\tau)=\sup_{r\leq\tau}
\bigl(E_{\mathrm{tot}}(r)+\rho_{\max}(r)^{q_0}\bigr),
$$
$$
\begin{aligned}
\Lambda^+(\tau)&=\sup_{r\leq\tau}
\bigl(E_+(r)+\rho_{\max}(r)^{q_0}\bigr),\\
\Lambda^0(\tau)&=\sup_{r\leq\tau}E_0(r),
\qquad
\Lambda^-(\tau)=\sup_{r\leq\tau}E_-(r).
\end{aligned}
$$
The following dichotomy identifies which Hermite modes can give the leading deviation from the cylinder.

\begin{prop}\label{hds:prop:dichotomy}
Exactly one of the following alternatives holds as $\tau\to-\infty$:
$$
\begin{aligned}
\mathrm{(P)}\qquad&\Lambda^0+\Lambda^-=o(\Lambda^+),\\
\mathrm{(N)}\qquad&\Lambda^++\Lambda^-=o(\Lambda^0).
\end{aligned}
$$
In alternative \textup{(P)}, for each fixed $\beta<1$,
$$
\Lambda^+(\tau)\leq C_\beta e^{\beta\tau}.
$$
\end{prop}

\begin{proof}
The functions $\Lambda,\Lambda^+,\Lambda^0,\Lambda^-$ are nondecreasing and tend to zero as $\tau\to-\infty$. Orthogonality of the projections gives $\Lambda\asymp\Lambda^++\Lambda^0+\Lambda^-$. Local interpolation gives $|U(0,\tau)|\leq CE_{\mathrm{tot}}(\tau)^{\frac{1}{4}}$, hence
\begin{equation}\label{hds:eq:delta-energy}
\delta^{q_0}\leq C\Lambda.
\end{equation}
Since $e^{2\tau}\leq\delta^8$, Lemma~\ref{hds:lem:gaussian} implies
\begin{equation}\label{hds:eq:correct-error-norm}
\|\widehat N\|_{L^2_\nu}^2\leq C\delta^{\frac{1}{200}}\Lambda,
\qquad
\|\widehat N\|_{L^2_\nu}\leq C\delta^{\frac{1}{400}}\Lambda^{\frac{1}{2}}.
\end{equation}

We also need to estimate $\rho_{\max}$. At the maximum $\xi_*$, set $b_*=-U_{\xi\xi}(\xi_*)>0$. The third derivative bound where $\dfrac{F}{\sqrt{s}}$ is bounded below gives an adjacent interval of length $cb_*$ with $U_{\xi\xi}\leq-\dfrac{b_*}{2}$. Hence $|U_\xi|\geq cb_*^2$ at one endpoint. Concavity preserves this bound toward a fixed interval near the origin. If the maximum is near the origin, use either side. Thus $E_{\mathrm{tot}}\geq cb_*^4$. At the maximum, the terms containing $U_\xi$ in~\eqref{hds:eq:U-exact} vanish. Since $\sup U\geq0$ and $e^\tau=o(e^{\frac{\tau}{4}})$, we obtain
\begin{equation}\label{hds:eq:crest}
\rho_{\max}'\geq(\dfrac{1}{4}-o(1))\rho_{\max}-CE_{\mathrm{tot}}^{\frac{1}{4}}
\geq\dfrac{1}{5}\rho_{\max}-CE_{\mathrm{tot}}^{\frac{1}{4}}.
\end{equation}
Integrate over a unit interval and raise to the power $q_0$. The resulting contraction factor is smaller than $e^{-1}$ because $\dfrac{q_0}{5}>1$. The remaining term is at most $C\sup E_{\mathrm{tot}}^{\frac{q_0}{4}}$. The bound $E_{\mathrm{tot}}\leq C\delta^{\frac{1}{2}}$ makes it at most $C\delta^{\frac{799}{1600}}\sup E_{\mathrm{tot}}$.

Apply Duhamel's formula to the three spectral projections and use~\eqref{hds:eq:correct-error-norm}. Combining the positive projection with~\eqref{hds:eq:crest} gives
\begin{align}\label{hds:eq:recurrences}
\Lambda^+(\tau-1)&\leq e^{-1}\Lambda^+(\tau)
+C\delta(\tau)^{\frac{1}{400}}\Lambda(\tau),\notag\\
|\Lambda^0(\tau-1)-\Lambda^0(\tau)|
&\leq C\delta(\tau)^{\frac{1}{400}}\Lambda(\tau),\notag\\
\Lambda^-(\tau-1)&\geq e\Lambda^-(\tau)
-C\delta(\tau)^{\frac{1}{400}}\Lambda(\tau).
\end{align}
The positive and negative eigenvalues have magnitude at least $\dfrac{1}{2}$. Over a unit interval, they give squared-norm factors $e^{-1}$ and $e$. Take suprema over earlier times and use monotonicity of $\delta$ and $\Lambda$.

Monotonicity of $\Lambda^-$ and the last recurrence in~\eqref{hds:eq:recurrences} give $\Lambda^-=o(\Lambda)$. The remaining error is $o(\Lambda^++\Lambda^0)$. For each fixed $b>0$, the first two recurrences give, at sufficiently negative times,
$$
\Lambda^0(\tau)\geq b\Lambda^+(\tau)
\quad\Longrightarrow\quad
\Lambda^0(\tau-1)\geq e^{\frac{1}{2}}b\Lambda^+(\tau-1).
$$
Suppose the premise holds at arbitrarily negative times for some $b$. The implication then gives the same property with $e^{\frac{1}{2}}b$ in place of $b$. Iterate with $b$ fixed. The recurrence for $\Lambda^0$ and monotonicity extend the estimates from integer times to all times, giving $\Lambda^0\geq e^{-\frac{1}{2}}b\Lambda^+$ eventually. Repeat with $e^{\frac{j}{2}}b$ to obtain $\Lambda^+=o(\Lambda^0)$. If the premise does not hold at arbitrarily negative times for any $b>0$, then $\Lambda^0=o(\Lambda^+)$. This is the argument of~\cite[Proposition~3.23]{ABDS22}. The two alternatives cannot both hold, since $\Lambda^+$ contains the positive term $\rho_{\max}^{q_0}$.

In alternative \textup{(P)}, the first recurrence becomes
$$
\Lambda^+(\tau-1)\leq(e^{-1}+o(1))\Lambda^+(\tau).
$$
For fixed $\beta<1$, the coefficient is eventually at most $e^{-\beta}$. Iterate backward and use monotonicity between integer times to obtain the bound.
\end{proof}

\subsection{Exclusion of the Positive Alternative}\label{sec:positive-estimates}\label{sec:jacobian-equation}\label{sec:two-point-comparison}

Under alternative \textup{(P)}, we obtain successively stronger bounds for the variation of $F$ along a level set. The final bound would require a meridian arc of length at least $cs^{5/4}$ to accommodate a change of order $s$ in $F^2$. This contradicts $D(s)\leq Cs$.

\begin{prop}\label{hd:prop:exclude}
Alternative \textup{(P)} of Proposition~\ref{hds:prop:dichotomy} cannot occur.
\end{prop}

Assume alternative \textup{(P)} throughout this subsection. For the estimate of $F_z$ we keep the translated level parameter from Lemma~\ref{hds:lem:maximum-radius}.

\begin{prop}\label{hds:prop:positive-slope}
In alternative \textup{(P)} of Proposition~\ref{hds:prop:dichotomy}, for each fixed $\eta>0$ there is $C_\eta$ such that, for all sufficiently large $s$,
\begin{equation}\label{hds:eq:positive-slope}
F_z^2\leq C_\eta s^{-\frac{1}{2}}
\qquad\text{where }F\geq\eta\sqrt{s}.
\end{equation}
\end{prop}

\begin{proof}
Following~\cite[Propositions~4.3--4.4 and Corollary~4.5]{MMS26}, we alternate estimates of $F_{\max}$ and $F_z$, retaining the additional terms in higher dimensions. The barrier converts a bound for $F_{\max}$ into a bound for $F_z$. A heat equation estimate then improves the bound for $F_{\max}$. Iteration gives the required decay of $F_z$.

Proposition~\ref{hds:prop:dichotomy} with $\beta=\dfrac{3}{4}$ gives
$$
(\star_\alpha)\qquad
F_{\max}(s)^2\leq2(n-3)s(1+Cs^{-\alpha}),
\qquad \alpha=\dfrac{1}{12},
$$
since $\rho_{\max}^{q_0}\leq\Lambda^+$ and $\dfrac{3}{4q_0}>\dfrac{1}{12}$.

Suppose $(\star_\alpha)$ holds for $\alpha\in[\dfrac{1}{12},\dfrac{1}{2}]$. The comparison with translated $s$ in Lemma~\ref{hds:lem:barrier} gives, for every
$$
\alpha\leq\lambda\leq
\min\left\{\dfrac{\alpha}{1-\alpha},\dfrac{2}{3}\right\},
$$
the estimate
\begin{equation}\label{hds:eq:slope-improvement}
F_z^2\leq C_\eta s^{-\lambda}
\qquad(F\geq\eta\sqrt{s}).
\end{equation}
Use the denominator $\sqrt{2(n-3)s+KL^{\frac{2}{\lambda}}}$. Young's inequality, $(\star_\alpha)$, and $\dfrac{\alpha}{\lambda}\geq1-\alpha$ give, after increasing $K$,
$$
\dfrac{KL^{\frac{2}{\lambda}}}{F_{\max}^2}
+\dfrac{1}{100L^2}
\geq\dfrac{F_{\max}^2-2(n-3)s}{F_{\max}^2}.
$$
Thus $\dfrac{F_{\max}}{\sqrt{2(n-3)s+KL^{\frac{2}{\lambda}}}}\leq1+(100L^2)^{-1}$. For $s\geq K^2L^{\frac{2}{\lambda}}$, the bound $\lambda\leq\dfrac{2}{3}$ gives $s\geq D_0L^3$. At $s=K^2L^{\frac{2}{\lambda}}$, the denominator is a fixed multiple of $\sqrt{s}$. For each fixed $\eta>0$, the barrier is therefore $O(L^{-2})=O(s^{-\lambda})$ as $L\to\infty$ on $F\geq\eta\sqrt{s}$. This proves~\eqref{hds:eq:slope-improvement}.

To improve the bound for $F_{\max}$, we derive a heat equation for $\dfrac{1}{2}F^2-(n-3)s$.
Choose
$$
\lambda=\min\left\{\dfrac{\alpha}{1-\alpha},\dfrac{2}{3}\right\},
\qquad \varepsilon=\dfrac{\alpha^2}{100}.
$$
Fix a large $s_0$. For this estimate, move the arclength origin to the normalized gradient trajectory through the point of maximum radius on the chosen meridian of $\Sigma_{s_0}$. Continue to denote the orbit radius in these coordinates by $F$, and set
$$
\ell=s_0^{\frac{1+\varepsilon}{2}},\qquad
Q=[-\ell,\ell]\times[s_0,s_0+\ell^2],\qquad
H=\dfrac{1}{2}F^2-(n-3)s.
$$
The forward heat direction is $t=-s$. Thus the parabolic boundary of $Q$ consists of the lateral sides and $s=s_0+\ell^2$.

At the new origin, equation~\eqref{hds:eq:F-unintegrated} gives
$$
\partial_sF(0,s)^2\geq2(n-3)(1-F_z(0,s)^2).
$$
Start from $F(0,s_0)^2\geq2(n-3)s_0$. Equation~\eqref{hds:eq:slope-improvement} and continuation keep $\dfrac{F(0,s)}{\sqrt{s}}$ bounded below, with $F(0,s)^2\geq2(n-3)s-Cs^{1-\lambda}$. Integrating in space gives
$$
|F(z,s)^2-F(0,s)^2|
\leq Cs^{\frac{1}{2}-\frac{\lambda}{2}}|z|
\leq Cs^{1+\frac{\varepsilon}{2}-\frac{\lambda}{2}}.
$$
Since $\dfrac{\lambda-\varepsilon}{2}\geq\dfrac{\alpha}{8}$, a first-exit argument keeps $\dfrac{F}{\sqrt{s}}$ bounded below throughout $Q$. Hence
\begin{equation}\label{hds:eq:H-size}
-Cs_0^{(1+\varepsilon)(1-\frac{\alpha}{8})}
\leq H\leq Cs_0^{(1+\varepsilon)(1-\alpha)},
\qquad H(0,s_0)\geq0.
\end{equation}
Equation~\eqref{hds:eq:F-integrated} becomes
\begin{equation}\label{hds:eq:H-equation}
-H_s-H_{zz}=-S,
\end{equation}
with
\begin{align}\label{hds:eq:H-source}
S={}&2F_z^2
-(n-2)FF_z\left\{\dfrac{F_z(0,s)}{F(0,s)}
-\int_0^z\dfrac{F_z(\eta,s)^2}{F(\eta,s)^2}\,d\eta\right\}\notag\\
&+\mathcal E^{\rm orb}
-FF_z\int_0^z\mathcal E^{\rm rad}(\eta,s)\,d\eta.
\end{align}
The coefficient of $F_z^2$ is $2$ in every dimension. Uniformly on $Q$ as $s_0\to\infty$, the product $FF_z\dfrac{F_z(0,s)}{F(0,s)}$ is $O(s^{-\lambda})$, and the product $FF_z\int_0^z\dfrac{F_z^2}{F^2}\,d\eta$ is $O(s^{-\frac{3\lambda}{2}+\frac{\varepsilon}{2}})$. The term $FF_z\int_0^z\mathcal E^{\rm rad}\,d\eta$ is $O(s^{-1-\frac{\lambda}{2}+\frac{\varepsilon}{2}})$. Use $\mathcal E^{\rm orb}=O(s^{-1})$ and $\varepsilon\leq\lambda\leq\dfrac{2}{3}$ to obtain
\begin{equation}\label{hds:eq:source-small}
\|S\|_{L^\infty(Q)}\leq Cs_0^{-\lambda}.
\end{equation}
On $|z|\leq c\sqrt{s_0}$ and $s_0\leq s\leq2s_0$, the derivative bounds for $F$, $\mathcal E^{\rm orb}$, and $\mathcal E^{\rm rad}$ bound each fixed spatial derivative of $S$ after scaling $z$ by $\sqrt{s_0}$. Interpolate with~\eqref{hds:eq:source-small} at an order $N$ satisfying $\dfrac{\lambda}{N}\leq\varepsilon$. This gives
\begin{equation}\label{hds:eq:source-gradient}
|S_z|\leq Cs_0^{-\frac{1}{2}-\lambda+\varepsilon}.
\end{equation}

We next estimate $H_{zz}(0,s_0)$.
Let $H^1$ solve $-H^1_s-H^1_{zz}=S$ with zero parabolic boundary data on $Q$. The maximum principle gives
$$
\|H^1\|_\infty\leq C\ell^2s_0^{-\lambda}
=Cs_0^{1+\varepsilon-\lambda}.
$$
For $w_t-w_{zz}=S$ on a parabolic rectangle with spatial radius $r$ and time length $r^2$, the local heat-kernel estimate at the spatial center at the final time is
\begin{equation}\label{hds:eq:heat-kernel}
|w_{zz}|\leq C\left(r^{-2}\|w\|_\infty
+\|S\|_\infty+r\|S_z\|_\infty\right).
\end{equation}
To obtain~\eqref{hds:eq:heat-kernel}, we multiply the equation by a space-time cutoff and apply Duhamel's formula. In the integral involving $S$, integration by parts moves one spatial derivative from the heat kernel to $S$. The bound $\|\partial_zK_t\|_1\leq Ct^{-\frac{1}{2}}$ gives $Cr\|S_z\|_\infty$. The cutoff terms are supported away from the point where we estimate $w_{zz}$ and give $Cr^{-2}\|w\|_\infty$; integrate terms containing $w_z$ by parts once more. Apply~\eqref{hds:eq:heat-kernel} with $r=c\sqrt{s_0}$ to obtain
$$
|H^1_{zz}(0,s_0)|\leq Cs_0^{-\lambda+\varepsilon}.
$$

Choose the constant $C$ in $M_0=Cs_0^{(1+\varepsilon)(1-\alpha)}$ large enough. Let $H^2$ solve the homogeneous heat equation with boundary values $M_0-H$, which are nonnegative by~\eqref{hds:eq:H-size}. Uniqueness gives
$$
H^1+H^2+H=M_0,\qquad H^2\geq0.
$$
Since $\lambda\geq\alpha(1+\varepsilon)$ and $H(0,s_0)\geq0$, we have
$$
H^2(0,s_0)\leq Cs_0^{(1+\varepsilon)(1-\alpha)},\qquad
\sup_{\partial_pQ}H^2\leq Cs_0^{(1+\varepsilon)(1-\frac{\alpha}{8})}.
$$
For a nonnegative heat solution on $[-1,1]\times[-1,0]$,~\cite[Proposition~A.2]{ABDS22} gives
$$
|h_{xx}(0,0)|\leq C\mu^{-2}h(0,0)
+Ce^{-\frac{1}{8\mu}}\sup_{\{-1,1\}\times[-1,0]}h.
$$
Scale $Q$ by $\ell$ and take $\mu=s_0^{-\varepsilon^2}$. The factor $\ell^{-2}$ and the exponential decay of the lateral term give
$$
|H^2_{zz}(0,s_0)|\leq Cs_0^{-(1+\varepsilon)\alpha+2\varepsilon^2}.
$$
Thus the two exponents controlling $|H_{zz}(0,s_0)|$ are
\begin{equation}\label{hds:eq:heat-exponents}
\lambda-\varepsilon,\qquad (1+\varepsilon)\alpha-2\varepsilon^2.
\end{equation}

We can now improve $(\star_\alpha)$.
Both exponents in~\eqref{hds:eq:heat-exponents} exceed $\alpha+\dfrac{\alpha^3}{400}$ on $[\dfrac{1}{12},\dfrac{1}{2}]$. For $\alpha\leq\dfrac{2}{5}$, use $\lambda-\alpha=\dfrac{\alpha^2}{1-\alpha}\geq\alpha^2$; for $\alpha\geq\dfrac{2}{5}$, use $\lambda-\alpha=\dfrac{2}{3}-\alpha\geq\dfrac{1}{6}$. These also give $\lambda\geq\alpha(1+\varepsilon)$. The other exponent is $\alpha+\dfrac{\alpha^3}{100}-\dfrac{\alpha^4}{5000}$.

At the maximum, $F_z=0$ and $H_{zz}=\dfrac{1}{2}(F^2)_{zz}$, so
$$
\dfrac{1}{2}(F_{\max}^2)'
=n-3-\dfrac{1}{2}(F^2)_{zz}+\mathcal E^{\rm orb}.
$$
Integrating the estimate for $H_{zz}$ improves the exponent in $(\star_\alpha)$. We can therefore iterate with
$$
\alpha_0=\dfrac{1}{12},\qquad
\alpha_{j+1}=\min\left\{\dfrac{1}{2},\alpha_j+\dfrac{\alpha_j^3}{400}\right\}.
$$
At each step, either the exponent reaches $\dfrac{1}{2}$ or it increases by at least $\dfrac{1}{400\cdot12^3}$. Thus the iteration reaches $\dfrac{1}{2}$ in finitely many steps. Apply~\eqref{hds:eq:slope-improvement} with $\alpha=\lambda=\dfrac{1}{2}$ to obtain~\eqref{hds:eq:positive-slope}.
\end{proof}

Return to the original potential $f$. To describe radius variation along a level independently of coordinates, set
$$
w=\phi^2,\qquad
J=\det_B(df,dw)
$$
on the quotient surface. Orient $B$ so that $(\nabla f,\partial_z)$ is a positively oriented frame, and lift $J$ to the principal orbit region of $M$. Since $z$ is arclength along each level,
\begin{equation}\label{hd:eq:Jlevel}
J=|\nabla f|\,\partial_z w=2|\nabla f|FF_z.
\end{equation}
Thus $J$ vanishes at the maximum of $F$ on each level. To estimate its variation along that level, we compute the equation it satisfies.

Derivatives below are taken in $g_B$ unless the subscript $M$ is present. Write
$$
Z=|\nabla w|^2,\qquad
\zeta=\langle\nabla f,\nabla w\rangle,\qquad
H=\Hess_Bw,\qquad
\mathcal L_B=\Delta_B+\langle\nabla f,\nabla\,\cdot\,\rangle.
$$
By~\eqref{hd:eq:lift}, $\zeta=2w\Ric_{\rm orb}>0$, so $Z>0$ in this region. 
\begin{prop}\label{hd:prop:J}
Let $e=\dfrac{\nabla w}{\sqrt{Z}}$ and $\theta=H(e,e)$.
\begin{enumerate}
\item On the quotient surface $B$,
\begin{equation}\label{hd:eq:Jbase}
(\mathcal L_B-\beta\langle\nabla w,\nabla\,\cdot\,\rangle)J=-c_nJ,
\end{equation}
where
\begin{align}
\beta&=
\dfrac{2(6-n)w\zeta-(n-2)(n-4)Z}{2w(2w\zeta+(n-2)Z)},\label{hd:eq:beta}\\
c_n&=\dfrac{Z}{4w^2}
\left(6-n-\dfrac{4(n-2)w\theta}{2w\zeta+(n-2)Z}\right).
\label{hd:eq:cn}
\end{align}
\item On $M$, define
\begin{equation}\label{hd:eq:Aop}
\begin{aligned}
\mathcal A_M&=\Delta_M+\langle\nabla f+B_0,\nabla\,\cdot\,\rangle,\\
B_0&=-\dfrac{4w\zeta+(n-2)Z}{w(2w\zeta+(n-2)Z)}\,\nabla w.
\end{aligned}
\end{equation}
Then $\mathcal A_MJ=-c_nJ$, and
\begin{align}
|B_0|&\leq\dfrac{2\sqrt{Z}}{w},\label{hd:eq:Bbound}\\
\mathcal A_Mf&=1-\dfrac{\zeta}{w}
-\dfrac{2\zeta^2}{2w\zeta+(n-2)Z},\label{hd:eq:Au}\\
\mathcal A_Mw&=2(n-3)
-\dfrac{2\zeta Z}{2w\zeta+(n-2)Z}.\label{hd:eq:Aq}
\end{align}
\end{enumerate}
\end{prop}

\begin{proof}
(1) Equations~\eqref{hd:eq:hessu}--\eqref{hd:eq:Luq}, written in terms of $w=\phi^2$, give
\begin{equation}\label{sec6:eq:quotient-identities}
\begin{aligned}
\Hess_Bf&=K_Bg_B-\dfrac{n-2}{2w}H
+\dfrac{n-2}{4w^2}\,dw\otimes dw,\\
\mathcal L_Bf&=1-\dfrac{n-2}{2w}\zeta,\qquad
\mathcal L_Bw=2(n-3)-\dfrac{n-4}{2w}Z.
\end{aligned}
\end{equation}

Put $S=\Hess_Bf$. Applying the product rule to $J=\det_B(df,dw)$ and commuting the covariant derivatives of $df$ and $dw$ gives
\begin{align*}
\mathcal L_BJ={}&
\det(\nabla\mathcal L_Bf,dw)
+\det(df,\nabla\mathcal L_Bw)\\
&+(2K_B-\tr S)J
+2\sum_i\det(Se_i,He_i).
\end{align*}
Here we identify covectors with vectors using $g_B$. Substitute~\eqref{sec6:eq:quotient-identities}. The four terms on the right are, respectively,
$$
\begin{aligned}
&-\dfrac{(n-2)^2}{4w^2}\det(dw,Hdw)
-\dfrac{n-2}{2w}\tr H\,J
+\dfrac{n-2}{2w}\det(df,Hdw),\\
&-\dfrac{n-4}{w}\det(df,Hdw)
+\dfrac{n-4}{2w^2}ZJ,\\
&\dfrac{n-2}{2w}\tr H\,J-\dfrac{n-2}{4w^2}ZJ,\\
&\dfrac{n-2}{2w^2}\det(dw,Hdw).
\end{aligned}
$$
Their sum is
\begin{equation}\label{hd:eq:Jraw}
\begin{aligned}
\mathcal L_BJ={}&\dfrac{6-n}{2w}\det(df,Hdw)
-\dfrac{(n-2)(n-4)}{4w^2}\det(dw,Hdw)\\
&-\dfrac{6-n}{4w^2}ZJ.
\end{aligned}
\end{equation}
In a positively oriented orthonormal frame starting with $e$, we have
$$
\begin{aligned}
\det(dw,Hdw)&=ZH_{12},\\
\det(df,Hdw)&=\zeta H_{12}+\theta J,\\
\langle\nabla w,\nabla J\rangle
&=\left(\zeta+\dfrac{n-2}{2w}Z\right)H_{12}+\theta J.
\end{aligned}
$$
The coefficient $\zeta+\dfrac{n-2}{2w}Z$ is positive. Solving the last identity for $H_{12}$ and substituting into~\eqref{hd:eq:Jraw} gives the drift coefficient $\beta$ and the remaining coefficient $-c_n$, proving~\eqref{hd:eq:Jbase}.

(2) For invariant functions,~\eqref{hd:eq:lift} reads
$$
\Delta_M=\Delta_B+\dfrac{n-2}{2w}
\langle\nabla w,\nabla\,\cdot\,\rangle.
$$
Subtract this drift to obtain $B_0$ in~\eqref{hd:eq:Aop}. Its coefficient satisfies
$$
\dfrac{1}{w}\leq
\dfrac{4w\zeta+(n-2)Z}{w(2w\zeta+(n-2)Z)}
\leq\dfrac{2}{w},
$$
which proves~\eqref{hd:eq:Bbound}. Apply the operator to $f$ and $w$, and use~\eqref{sec6:eq:quotient-identities}, to obtain~\eqref{hd:eq:Au}--\eqref{hd:eq:Aq}.
\end{proof}

The formula for $c_n$ gives no uniform sign in all dimensions. We therefore bound $|c_nJ|$ on the region where the orbit radius is large. Set
$$
\Omega_{\rm c}=\{f>s_0,\ w>(n-3)f\}.
$$
The limit $\dfrac{F_{\max}(s)^2}{s}\to2(n-3)$ and the estimate in Proposition~\ref{hds:prop:positive-slope} still hold with $s=f$.

\begin{lemma}\label{hd:lem:corebounds}
After increasing $s_0$, the following estimates hold on $\Omega_{\rm c}$, with the asymptotic terms taken uniformly as $f\to\infty$:
\begin{gather}
(n-3)f<w\leq(2(n-3)+o(1))f,\qquad
R\leq \dfrac{C}{f},\qquad c\leq\zeta\leq C,\qquad Z\leq Cf^{\frac{1}{2}},
\label{hd:eq:corecoeff}\\
|J|\leq Cf^{\frac{1}{4}},\quad |B_0|\leq Cf^{-\frac{3}{4}},\quad
|c_n|\leq Cf^{-\frac{3}{2}},\quad |c_nJ|\leq Cf^{-\frac{5}{4}},
\label{hd:eq:corepowers}\\
\dfrac{1}{2}\leq\mathcal A_Mf\leq1,\qquad
\mathcal A_Mw=2(n-3)+O(f^{-\frac{1}{2}}).
\label{hd:eq:coreAuq}
\end{gather}
\end{lemma}

\begin{proof}
On $\Omega_{\rm c}$, we have $(n-3)f<w\leq Cf$. Thus $Rw\leq C$ gives $R\leq \dfrac{C}{f}$. The identity $\zeta=2w\Ric_{\rm orb}$ also gives $\zeta\leq C$. Decompose $\nabla w$ into its components normal to the level set and tangent to the meridian:
$$
Z=\dfrac{\zeta^2}{|\nabla f|^2}+4wF_z^2\leq Cf^{\frac{1}{2}},
$$
by the positive lower bound for $|\nabla f|$ and Proposition~\ref{hds:prop:positive-slope}. The orbit soliton equation~\eqref{hd:eq:fiber} and $\Delta_B\phi\leq0$ imply
$$
\zeta\geq2(n-3)-2(n-3)|\nabla\phi|^2
=2(n-3)-\dfrac{n-3}{2w}Z\geq n-3
$$
for sufficiently large $s_0$. Equations~\eqref{hd:eq:Jlevel} and~\eqref{hd:eq:Bbound} now give the bounds for $J$ and $B_0$.

Concavity of $\phi$ gives
$$
H\leq\dfrac{dw\otimes dw}{2w}.
$$
In the frame starting with $e=\dfrac{\nabla w}{\sqrt{Z}}$, the transverse entry of $H$ is nonpositive. Hence
$$
2(n-3)-\zeta-\dfrac{n-4}{2w}Z
=\tr H\leq\theta\leq\dfrac{Z}{2w},
$$
so $|\theta|\leq C$. The denominator in~\eqref{hd:eq:cn} satisfies $2w\zeta+(n-2)Z\geq2w\zeta\geq cw$. Hence $|c_n|\leq Cf^{-\frac{3}{2}}$ and $|c_nJ|\leq Cf^{-\frac{5}{4}}$. Finally, $\dfrac{\zeta}{w}=O(f^{-1})$ and $\dfrac{\zeta^2}{2w\zeta+(n-2)Z}=O(f^{-1})$ in~\eqref{hd:eq:Au}, while $\dfrac{\zeta Z}{2w\zeta+(n-2)Z}=O(f^{-\frac{1}{2}})$ in~\eqref{hd:eq:Aq}. These bounds prove~\eqref{hd:eq:coreAuq} after increasing $s_0$.
\end{proof}

To apply the stopped Dynkin formula to $\mathcal A_MJ=-c_nJ$, we need to control the values of $J$ on $\partial\Omega_{\rm c}$. Since $|J|\leq Cf^{\frac{1}{4}}$, we seek a nonnegative function $\Phi$ satisfying $\mathcal A_M\Phi\leq0$ and $f^{\frac{1}{4}}\leq C\Phi$ on this boundary. Define
\begin{equation}\label{hd:eq:Phi}
v=\bigl(w-(n-3)f\bigr)f^{-\frac{1}{2}},\qquad
\Phi=f^{\frac{1}{4}}e^{-\varepsilon v}.
\end{equation}

\begin{lemma}\label{hd:lem:Phi}
There are fixed constants $\varepsilon>0$ and $c>0$ such that, after increasing $s_0$,
$$
\mathcal A_M\Phi\leq-cf^{-\frac{1}{2}}\Phi<0
\quad\text{on }\Omega_{\rm c}.
$$
On the lateral boundary $w=(n-3)f$, one has $\Phi=f^{\frac{1}{4}}$; on the lower boundary $f=s_0$, one has $f^{\frac{1}{4}}\leq C_{s_0}\Phi$.
\end{lemma}

\begin{proof}
The chain rule gives
$$
\begin{aligned}
\nabla v={}&f^{-\frac{1}{2}}
\left(\nabla w-\dfrac{w+(n-3)f}{2f}\nabla f\right),\\
\mathcal A_Mv={}&f^{-\frac{1}{2}}\left[
\mathcal A_Mw-\dfrac{w+(n-3)f}{2f}\mathcal A_Mf
+\dfrac{(3w+(n-3)f)|\nabla f|^2-4f\zeta}{4f^2}\right].
\end{aligned}
$$
By Lemma~\ref{hd:lem:corebounds},
$$
\mathcal A_Mv=f^{-\frac{1}{2}}
\left[2(n-3)-\dfrac{w}{2f}-\dfrac{n-3}{2}+o(1)\right]
\geq\dfrac{n-3}{4\sqrt{f}}.
$$
The same lemma gives $|\nabla v|^2\leq Cf^{-\frac{1}{2}}$ and
$|\langle\nabla f,\nabla v\rangle|\leq Cf^{-\frac{1}{2}}$. Therefore
$$
\begin{aligned}
\dfrac{\mathcal A_M\Phi}{\Phi}={}&
-\varepsilon\mathcal A_Mv+\varepsilon^2|\nabla v|^2
-\dfrac{\varepsilon}{2f}\langle\nabla f,\nabla v\rangle\\
&+\dfrac{1}{4f}\mathcal A_Mf-\dfrac{3}{16f^2}|\nabla f|^2.
\end{aligned}
$$
Choose $\varepsilon$ so that the first term dominates the second. Then increase $s_0$ to absorb the terms of order $f^{-1}$ and smaller. This proves the asserted inequality for $\mathcal A_M\Phi$. On $w=(n-3)f$, we have $v=0$, giving the stated value of $\Phi$. On $f=s_0$, the bound for $\dfrac{w}{f}$ bounds $v$ and gives the comparison.
\end{proof}

We compare the values of $J$ along two diffusions on $(M,g)$ with generator $\mathcal A_M$. Since $\mathcal A_MJ=-c_nJ$, the stopped formula~\eqref{pre:eq:coupled-dynkin} expresses the required bound in terms of the difference at the stopping time and the integral of $|c_nJ|$ along the paths.

Multiply $B_0$ by a smooth function of $w$, equal to one for $w\geq s_0$ and zero for $w\leq \dfrac{s_0}{2}$. Since $|\nabla w|\leq2\sqrt{w}$,~\eqref{hd:eq:Bbound} gives $|B_0|\leq\dfrac{4}{\sqrt{w}}$ on the principal region. The extension is smooth and bounded on $M$ and agrees with $B_0$ on $\Omega_{\rm c}$. Keep the notation $\mathcal A_M$ for its generator. The proper nonnegative function $f$ satisfies $\mathcal A_Mf\leq C$ globally, by $\Delta_Mf+|\nabla f|^2=1$ and $|\nabla f|\leq1$. Indeed, stop the process when $f$ reaches $N$. It\^o's formula gives $\mathbb E f(X_{t\wedge\tau_N})\leq f(x)+Ct$, so $\mathbb P(\tau_N\leq t)\leq\dfrac{f(x)+Ct}{N}$. Since $f$ is proper, letting $N\to\infty$ shows that the diffusion cannot escape to infinity in finite time.

Take $x\ne y$ with $y\notin\operatorname{Cut}(x)$. Couple two $\mathcal A_M$-diffusions $(X_t,Y_t)$ by reflection, starting at $x,y$. For the construction and cut-locus extension, see~\cite[Section~1, Theorem~3 and equation~(1.7)]{Cra91}. Apply that construction with generator $\dfrac{1}{2}(\Delta_M+\langle\nabla f+B_0,\nabla\,\cdot\,\rangle)$ and double the speed. Set
$$
\rho_t=d_M(X_t,Y_t),\qquad
U_t=\dfrac{f(X_t)+f(Y_t)}{2}.
$$
Away from the cut locus and before the particles meet, the distance equation is
\begin{equation}\label{q:eq:couplingdistance}
d\rho_t=2\sqrt{2}\,d\beta_t+
\left[\sum_{i=2}^n I_\gamma(W_i,W_i)
+\langle\nabla f+B_0,\dot\gamma\rangle\big|_{X_t}^{Y_t}\right]dt-dL_t.
\end{equation}
Here $\beta$ is a real Brownian motion and $\gamma$ is the unit-speed minimizing geodesic from $X_t$ to $Y_t$. The symbol $I_\gamma$ denotes the index form,
$$
I_\gamma(W,W)=\int_0^{\rho_t}\bigl(|\nabla_{\dot\gamma}W|^2-\Rm(\dot\gamma,W,W,\dot\gamma)\bigr)\,dr.
$$
The normal Jacobi fields $W_i$ have orthonormal endpoint values related by parallel transport along $\gamma$. The nondecreasing process $L$ is supported on cut-locus times. At these times set the displayed drift to zero; then~\eqref{q:eq:couplingdistance} has the semimartingale interpretation of~\cite[Theorem~3]{Cra91}.

Comparison in the index form with parallel fields gives
$$
\sum_{i=2}^n I_\gamma(W_i,W_i)
\leq-\int_\gamma\Ric(\dot\gamma,\dot\gamma),
\qquad
\langle\nabla f,\dot\gamma\rangle\big|_X^Y
=\int_\gamma\Hess f(\dot\gamma,\dot\gamma).
$$
Since the soliton identity is
\begin{equation}\label{q:eq:BEzero}
\Ric_M-\Hess_M f=0,
\end{equation}
the sum of these two integrals is zero. Only the endpoint contributions from $B_0$ remain in the upper bound for the distance drift. Thus
\begin{equation}\label{q:eq:distancebound}
d\rho_t\leq2\sqrt{2}\,d\beta_t+
\bigl(|B_0(X_t)|+|B_0(Y_t)|\bigr)dt-dL_t.
\end{equation}

Let $x,y\in\Omega_{\rm c}$ and $0<\rho_0<\dfrac{U_0}{4}$. Stop at the first time $\tau$ when the particles meet, either particle reaches the boundary of $\Omega_{\rm c}$, or $\rho=\dfrac{U}{4}$. Before $\tau$, the $1$-Lipschitz bound for $f$ gives
\begin{equation}\label{q:eq:comparability}
|f(X)-f(Y)|\leq\rho<\dfrac{U}{4},
\qquad \dfrac{7}{8}U\leq f(X),f(Y)\leq\dfrac{9}{8}U.
\end{equation}
Let $\mathcal G$ be the coupling generator, with $\Gamma_{\mathcal G}$ as in~\eqref{pre:eq:carre-du-champ}. The marginal equations, Lemma~\ref{hd:lem:corebounds}, and~\eqref{q:eq:distancebound} give
\begin{equation}\label{q:eq:couplingbounds}
\begin{gathered}
\dfrac{1}{2}\leq\mathcal GU\leq1,\qquad
\Gamma_{\mathcal G}(U)\leq1,\qquad
\mathcal G\rho\leq CU^{-\frac{3}{4}},\\
\Gamma_{\mathcal G}(\rho)=4,\qquad
|\Gamma_{\mathcal G}(U,\rho)|\leq2.
\end{gathered}
\end{equation}
Each marginal potential has quadratic variation at most $2dt$. By the covariance inequality, their average has quadratic variation at most $2dt$. Cauchy--Schwarz gives the last bound. The generator inequality for $\rho$ also has the nonpositive term $-dL_t$.

The next barrier bounds the contribution from $\rho=\dfrac{U}{4}$. Lemma~\ref{hd:lem:Phi} provides the bounds on $\partial\Omega_{\rm c}$.

\begin{lemma}\label{q:lem:Psi}
For a fixed sufficiently small $\delta>0$ and sufficiently large $s_0$, the function
\begin{equation}\label{q:eq:Psi}
\Psi(X,Y)=U^{\frac{1}{4}}\exp\bigl(-\delta(U-4\rho)\bigr)
\end{equation}
evaluated at $(X_{t\wedge\tau},Y_{t\wedge\tau})$ is a nonnegative supermartingale. On $\rho=\dfrac{U}{4}$, it equals $U^{\frac{1}{4}}$.
\end{lemma}

\begin{proof}
Increasing $s_0$ in~\eqref{q:eq:couplingbounds} gives
$$
\mathcal G(U-4\rho)\geq\dfrac{1}{4},\qquad
\Gamma_{\mathcal G}(U-4\rho)\leq81,\qquad
|\Gamma_{\mathcal G}(U,U-4\rho)|\leq9.
$$
The chain rule yields
\begin{align}\label{q:eq:Psiexpansion}
\dfrac{\mathcal G\Psi}{\Psi}
={}&\dfrac{\mathcal GU}{4U}
-\dfrac{3\Gamma_{\mathcal G}(U)}{16U^2}
-\delta\mathcal G(U-4\rho)
+\delta^2\Gamma_{\mathcal G}(U-4\rho)\notag\\
&-\dfrac{\delta}{2U}\Gamma_{\mathcal G}(U,U-4\rho)
\leq\dfrac{1}{4U}-\dfrac{\delta}{4}+81\delta^2+\dfrac{9\delta}{2U}<0.
\end{align}
Choose $\delta$, then $s_0$. Since $\partial_\rho\Psi=4\delta\Psi>0$, the cut-locus term is nonpositive. Localization and Fatou's lemma give the supermartingale property. The definition gives the boundary value.
\end{proof}
We estimate the time integrals of $f^{-\frac{5}{4}}$ and $U^{-\frac{3}{2}}$ before $\tau$. They control the accumulated source $|c_nJ|$ and the square of the drift in~\eqref{q:eq:distancebound}, respectively.

\begin{lemma}\label{q:lem:occupation}
Let $\tau$ be the first time that $X_t=Y_t$, either process reaches $\partial\Omega_{\rm c}$, or $\rho_t=\dfrac{U_t}{4}$.
\begin{enumerate}
\item The expected integrals satisfy
\begin{align}
\mathbb E\int_0^\tau
\bigl(f(X_t)^{-\frac{5}{4}}+f(Y_t)^{-\frac{5}{4}}\bigr)\,dt
&\leq C\bigl(f(x)^{-\frac{1}{4}}+f(y)^{-\frac{1}{4}}\bigr),
\label{q:eq:sourceoccupation}\\
\mathbb E\int_0^\tau U_t^{-\frac{3}{2}}\,dt
&\leq CU_0^{-\frac{1}{2}}.
\label{q:eq:energyoccupation}
\end{align}
\item For each prescribed finite $\lambda>0$, increasing $s_0$ further gives
\begin{equation}\label{q:eq:exponentialoccupation}
\sup_{x,y}\mathbb E\exp\left(\lambda\int_0^\tau U_t^{-\frac{3}{2}}\,dt\right)
\leq C_\lambda,
\end{equation}
where the supremum is over $x,y\in\Omega_{\rm c}$ with $0<d_M(x,y)<\dfrac{f(x)+f(y)}{8}$.
\end{enumerate}
\end{lemma}

\begin{proof}
(1) The bounds $\mathcal A_Mf\geq\dfrac{1}{2}$, $|\nabla f|\leq1$, and~\eqref{q:eq:couplingbounds} imply, for sufficiently large $s_0$,
$$
\begin{aligned}
\mathcal A_Mf^{-\frac{1}{4}}
&=-\dfrac{1}{4}f^{-\frac{5}{4}}\mathcal A_Mf
+\dfrac{5}{16}f^{-\frac{9}{4}}|\nabla f|^2
\leq-\dfrac{1}{16}f^{-\frac{5}{4}},\\
\mathcal GU^{-\frac{1}{2}}
&=-\dfrac{1}{2}U^{-\frac{3}{2}}\mathcal GU
+\dfrac{3}{4}U^{-\frac{5}{2}}\Gamma_{\mathcal G}(U)
\leq-\dfrac{1}{8}U^{-\frac{3}{2}}.
\end{aligned}
$$
Apply stopped It\^o's formula and discard the nonnegative terminal values. Localize in space, then use monotone convergence to obtain~\eqref{q:eq:sourceoccupation}--\eqref{q:eq:energyoccupation}.

(2) Applying the calculation in (1) conditionally at a stopping time gives, for each stopping time $\tau_0<\tau$,
$$
\mathbb E\left[\int_{\tau_0}^\tau U_t^{-\frac{3}{2}}\,dt
\,\middle|\,\mathcal F_{\tau_0}\right]
\leq CU_{\tau_0}^{-\frac{1}{2}}\leq Cs_0^{-\frac{1}{2}}.
$$
Set $I=\int_0^\tau U_t^{-\frac{3}{2}}\,dt$. Repeated conditional expectation in the time-ordered integrals for $I^k$ gives
$$
\mathbb EI^k\leq k!\bigl(Cs_0^{-\frac{1}{2}}\bigr)^k.
$$
Choose $s_0$ with $\lambda Cs_0^{-\frac{1}{2}}<1$. Sum the exponential series to obtain~\eqref{q:eq:exponentialoccupation}, bounded by $(1-\lambda Cs_0^{-\frac{1}{2}})^{-1}$. This is the Khasminskii estimate~\eqref{pre:eq:khasminskii} with $q_t=\lambda U_t^{-\frac{3}{2}}$.
\end{proof}

On $\{\tau>T\}$, neither particle has hit the boundary, and the two particles have not met. To estimate the contribution from these paths we use~\eqref{q:eq:exponentialoccupation} to remove the drift in their distance bound.

\begin{lemma}\label{q:lem:survival}
After fixing $s_0$ sufficiently large,
\begin{equation}\label{q:eq:survival}
\mathbb P(\tau>T)
\leq C\min\left\{1,\dfrac{\rho_0}{\sqrt{T}}\right\}^{\frac{3}{4}}
\qquad(T>0).
\end{equation}
\end{lemma}

\begin{proof}
By~\eqref{q:eq:distancebound} and~\eqref{q:eq:comparability}, before $\tau$,
$$
d\rho_t\leq2\sqrt{2}\,d\beta_t+CU_t^{-\frac{3}{4}}\,dt.
$$
Set $a_t=C(2\sqrt{2})^{-1}U_t^{-\frac{3}{4}}\mathbf1_{\{t<\tau\}}$ and define
$$
M_T=\int_0^Ta_t\,d\beta_t,
\qquad V_T=\int_0^Ta_t^2\,dt
\leq C\int_0^\tau U_t^{-\frac{3}{2}}\,dt.
$$
Lemma~\ref{q:lem:occupation} bounds the required exponential moments uniformly in $T$ and the initial pair. Novikov's criterion~\eqref{pre:eq:novikov} therefore allows the Girsanov change of measure
\begin{equation}\label{q:eq:RN}
\mathcal D_T=\exp(-M_T-\dfrac{V_T}{2}),
\qquad d\mathbb Q_T=\mathcal D_T\,d\mathbb P.
\end{equation}
On $[0,T]$, the process $\beta_t^{\mathbb Q}=\beta_t+\int_0^ta_r\,dr$ is a $\mathbb Q_T$-Brownian motion, and
$$
\rho_t\leq\rho_0+2\sqrt{2}\,\beta_t^{\mathbb Q}
\qquad(t<\tau).
$$
On $\{\tau>T\}$ the Brownian expression on the right stays positive throughout $[0,T]$. The reflection principle~\eqref{pre:eq:reflection-principle} therefore gives
\begin{equation}\label{q:eq:Qsurvival}
\mathbb Q_T(\tau>T)
\leq C\min\{1,\rho_0T^{-\frac{1}{2}}\}.
\end{equation}

To return to the original measure, observe that
$$
\begin{aligned}
\mathbb E_{\mathbb Q_T}\mathcal D_T^{-4}
&=\mathbb E_{\mathbb P}\mathcal D_T^{-3}
=\mathbb E e^{3M_T+(\frac{3}{2})V_T}\\
&\leq\bigl(\mathbb E e^{6M_T-18V_T}\bigr)^{\frac{1}{2}}
\bigl(\mathbb E e^{21V_T}\bigr)^{\frac{1}{2}}
\leq C.
\end{aligned}
$$
The first exponential is a nonnegative local martingale, with expectation at most one. After increasing the fixed $s_0$,~\eqref{q:eq:exponentialoccupation} bounds the second factor. Apply H\"older's inequality with exponents $4$ and $\dfrac{4}{3}$ to $\mathbb E_{\mathbb Q_T}[\mathcal D_T^{-1}\mathbf1_{\{\tau>T\}}]$. This proves~\eqref{q:eq:survival}.

\end{proof}

The probability bound also controls the contribution of $J$ from paths that have not stopped by time $T$.
\begin{coro}\label{q:lem:terminal}
Fix $s_0$ as in Lemma~\ref{q:lem:survival}. For each fixed pair $x,y\in\Omega_{\rm c}$ with $0<d_M(x,y)<\dfrac{f(x)+f(y)}{8}$,
\begin{equation}\label{q:eq:terminalzero}
\mathbb E\left[
\bigl(|J(X_T)|+|J(Y_T)|\bigr)\mathbf1_{\{\tau>T\}}
\right]\longrightarrow0
\quad\text{as }T\to\infty.
\end{equation}
\end{coro}

\begin{proof}
In the original measure, $\mathcal A_Mf\leq1$ before stopping. Localized stopped It\^o's formula gives
\begin{equation}\label{q:eq:firstmoment}
\mathbb E f(X_{T\wedge\tau})\leq f(x)+T,
\qquad
\mathbb E f(Y_{T\wedge\tau})\leq f(y)+T.
\end{equation}
Using $|J|\leq Cf^{\frac{1}{4}}$, H\"older's inequality, and Lemma~\ref{q:lem:survival}, we obtain
\begin{align}\label{q:eq:terminalestimate}
&\mathbb E\left[
\bigl(|J(X_T)|+|J(Y_T)|\bigr)\mathbf1_{\{\tau>T\}}\right]\notag\\
&\qquad\leq C(U_0+T)^{\frac{1}{4}}\mathbb P(\tau>T)^{\frac{3}{4}}\notag\\
&\qquad\leq C(U_0+T)^{\frac{1}{4}}
\min\{1,\rho_0T^{-\frac{1}{2}}\}^{\frac{9}{16}}\longrightarrow0.
\end{align}
For fixed initial data, the last expression is $O(T^{-\frac{1}{32}})$ as $T\to\infty$.
\end{proof}

We can now apply Dynkin's formula to $J(X)-J(Y)$. The functions $\Phi$ and $\Psi$ bound the values at the stopping time. Lemma~\ref{q:lem:occupation} bounds the expected integral of $|c_nJ|$, and Corollary~\ref{q:lem:terminal} controls paths that have not stopped by time $T$.

\begin{prop}\label{q:prop:oscillation}
For $x,y\in\Omega_{\rm c}$ with $d_M(x,y)<\dfrac{f(x)+f(y)}{8}$,
\begin{align}\label{q:eq:oscillation}
|J(x)-J(y)|\leq{}&C\bigl(f(x)^{-\frac{1}{4}}+f(y)^{-\frac{1}{4}}\bigr)\notag\\
&+C_{s_0}\bigl(\Phi(x)+\Phi(y)+\Psi(x,y)\bigr).
\end{align}
\end{prop}

\begin{proof}
For $G(X,Y)=J(X)-J(Y)$, the marginal equations give
$$
\mathcal GG=-c_n(X)J(X)+c_n(Y)J(Y),
\qquad
|\mathcal GG|\leq C\bigl(f(X)^{-\frac{5}{4}}+f(Y)^{-\frac{5}{4}}\bigr).
$$
Apply Dynkin's formula~\eqref{pre:eq:dynkin} at $\tau\wedge T$ to obtain
\begin{align}\label{q:eq:Dynkin}
|G(x,y)|\leq{}&\mathbb E|G(X_{\tau\wedge T},Y_{\tau\wedge T})|\notag\\
&+C\mathbb E\int_0^{\tau\wedge T}
\bigl(f(X_t)^{-\frac{5}{4}}+f(Y_t)^{-\frac{5}{4}}\bigr)\,dt.
\end{align}
Fix $T$. To remove spatial localization, use $|G|\leq C(f(X)^{\frac{1}{4}}+f(Y)^{\frac{1}{4}})$ and~\eqref{q:eq:firstmoment}, also valid at the localized stopping times. These give a uniform $L^2$ bound for terminal values. The source is bounded before stopping on finite time intervals, and~\eqref{q:eq:sourceoccupation} controls its full integral.

When the particles meet, $G=0$. If a particle reaches $w=(n-3)f$,~\eqref{q:eq:comparability} and Lemma~\ref{hd:lem:Phi} give $|G|\leq Cf^{\frac{1}{4}}=C\Phi$ there. At $f=s_0$, they give $|G|\leq C_{s_0}\Phi$. At $\rho=\dfrac{U}{4}$, we have $|G|\leq CU^{\frac{1}{4}}=C\Psi$. Hence, on $\{\tau\leq T\}$,
$$
|G(X_\tau,Y_\tau)|
\leq C_{s_0}\bigl(\Phi(X_\tau)+\Phi(Y_\tau)+\Psi(X_\tau,Y_\tau)\bigr).
$$
By Lemmas~\ref{hd:lem:Phi} and~\ref{q:lem:Psi}, the three terms on the right, stopped at $\tau$, are nonnegative supermartingales. Their initial values bound the expected boundary contribution. Corollary~\ref{q:lem:terminal} shows that the expected contribution on $\{\tau>T\}$ tends to zero. Let $T\to\infty$ in~\eqref{q:eq:Dynkin} and apply Lemma~\ref{q:lem:occupation} to obtain~\eqref{q:eq:oscillation}.

If $y\in\operatorname{Cut}(x)$, approximate it by points in $\Omega_{\rm c}\setminus\operatorname{Cut}(x)$. The strict distance inequality persists. Uniform constants and continuity of the functions in~\eqref{q:eq:oscillation} let us pass to the limit. For $x=y$, the estimate is immediate.
\end{proof}

\begin{proof}[Proof of Proposition~\ref{hd:prop:exclude}]
On $\{f=s\}$, take $x$ with $w(x)\geq\dfrac{3}{2}(n-3)s$. By rotational invariance we may take $x$ on $\sigma_s$. Follow this meridian to its maximum-radius point $y$. Concavity keeps this arc in the same region. Divide it into segments of length at most $\dfrac{s}{16}$, with endpoints $x=x_0,\ldots,x_N=y$. Corollary~\ref{hd:cor:linear-diameter} gives
$$
N\leq16\dfrac{D(s)}{s}+1\leq C.
$$
Consecutive endpoints satisfy $d_g(x_j,x_{j+1})\leq \dfrac{s}{16}$, so Proposition~\ref{q:prop:oscillation} applies with $U=s$. Along the arc,
$$
w-(n-3)f\geq\dfrac{1}{2}(n-3)s,
\qquad
\Phi\leq s^{\frac{1}{4}}e^{-c\sqrt{s}},
\qquad
\Psi(x_i,x_{i+1})\leq s^{\frac{1}{4}}e^{-cs}.
$$
Summing the bounded number of oscillation estimates and using $J(y)=0$ therefore gives
\begin{equation}\label{hd:eq:Jsmall}
|J|\leq Cs^{-\frac{1}{4}}
\quad\text{on }\{f=s,\ w\geq\dfrac{3}{2}(n-3)s\}.
\end{equation}

Since $s^{-1}\max_{\Sigma_s}w\to2(n-3)$ as $s\to\infty$, each side contains an interval where $w$ increases from $\dfrac{3}{2}(n-3)s$ to $\dfrac{7}{4}(n-3)s$ toward the maximum. Equations~\eqref{hd:eq:Jlevel} and~\eqref{hd:eq:Jsmall}, with the lower bound for $|\nabla f|$, give
$$
|\partial_z w|\leq Cs^{-\frac{1}{4}}
$$
on that interval. Its change in $w$ is $\dfrac{(n-3)s}{4}$, so its length is at least $cs^{\frac{5}{4}}$. This contradicts $D(s)\leq Cs$.
\end{proof}

\subsection{Local Asymptotics in the Neutral Alternative}\label{sec:neutral-asymptotics}

We determine the coefficient of $\xi^2-2$ in the rescaled radius and prove a smooth quadratic expansion near $q(s)$.

By Propositions~\ref{hds:prop:dichotomy} and~\ref{hd:prop:exclude}, alternative \textup{(N)} holds. Use the rescaled variables and translated level parameter from Subsection~\ref{sec:spectral-analysis}; we return to $s=f$ in the final statements. Following~\cite[Section~5]{ABDS22,MMS26}, write
$$
h_2(\xi)=\xi^2-2,\qquad
P_0\widehat U=\alpha(\tau)h_2,\qquad
 a(\tau)=\sup_{r\leq\tau}|\alpha(r)|.
$$
We use the Gaussian Sobolev norm
$$
\|v\|_{H^1_\nu}^2=\int_{\mathbb R}(v^2+v_\xi^2)\,d\nu.
$$
We first bound $\widehat U-\alpha h_2$. The weighted estimate below allows us to project the quadratic terms onto $h_2$ and derive an equation for $\alpha$.

\begin{lemma}\label{hds:lem:weighted-neutral}
Set $W=\widehat U-\alpha h_2$. As $\tau\to-\infty$,
\begin{enumerate}
\item the component orthogonal to $h_2$ satisfies
\begin{equation}\label{hds:eq:weighted-neutral}
\int_{\mathbb R}(1+|\xi|)^4(W^2+W_\xi^2)\,d\nu=o(a^2);
\end{equation}
\item at the origin, $|U_\xi(0,\tau)|=o(a)$.
\end{enumerate}
\end{lemma}

\begin{proof}
(1) Since $\|h_2\|_{L^2_\nu}^2=8$, alternative \textup{(N)} gives $\Lambda\asymp\Lambda^0=8a^2$. In particular, as $\tau\to-\infty$, equations~\eqref{hds:eq:delta-energy} and~\eqref{hds:eq:correct-error-norm} imply
\begin{equation}\label{hds:eq:neutral-norms}
\delta\leq Ca^{\frac{2}{q_0}},\qquad
\|P_+\widehat U\|_{L^2_\nu}=o(a),\qquad
\|P_-\widehat U\|_{H^1_\nu}
\leq C\delta^{\frac{1}{400}}a.
\end{equation}
For the last estimate, the negative spectral gap gives
$$
\|e^{t\mathcal L}P_-\|_{L^2_\nu\to H^1_\nu}
\leq C(1+t^{-\frac{1}{2}})e^{-\frac{t}{2}},\qquad t>0.
$$
The homogeneous term vanishes when the initial time tends to $-\infty$, so Duhamel's formula reads
$$
P_-\widehat U(\tau)=\int_{-\infty}^\tau
e^{(\tau-r)\mathcal L}P_-\widehat N(r)\,dr.
$$
The monotonicity of $\delta$ and $a$, together with~\eqref{hds:eq:correct-error-norm}, proves the asserted bound.

The positive eigenspace is spanned by $1$ and $\xi$. Its weighted Sobolev norm is bounded by its $L^2_\nu$ norm, up to a constant. By~\eqref{hds:eq:neutral-norms}, it contributes $o(a^2)$. For the negative projection, first consider $|\xi|\leq\delta^{-\frac{1}{2000}}$. There,~\eqref{hds:eq:neutral-norms} gives
$$
\int_{|\xi|\leq\delta^{-\frac{1}{2000}}}(1+|\xi|)^4
\bigl(|P_-\widehat U|^2+|\partial_\xi P_-\widehat U|^2\bigr)\,d\nu
\leq C\delta^{\frac{3}{1000}}a^2.
$$
On the complement, use $P_-\widehat U=\widehat U-P_+\widehat U-\alpha h_2$ and~\eqref{hds:eq:local-smallness}. Cutoff derivatives grow at most polynomially in $\delta^{-1}$, while the Gaussian tail is bounded by
$$
C\exp(-c\delta^{-\frac{1}{1000}}).
$$
Since $\delta^{q_0}\leq Ca^2$, the integral over $|\xi|>\delta^{-\frac{1}{2000}}$ is $o(a^2)$. This proves the weighted estimate in~\eqref{hds:eq:weighted-neutral}.

(2) At the origin, $h_2'=0$, and the derivative of $P_+\widehat U$ is $o(a)$. Interpolate using the higher derivative bounds in~\eqref{hds:eq:local-smallness} to obtain
$$
|\partial_\xi P_-\widehat U(0,\tau)|
\leq C\bigl(\delta^{\frac{1}{400}}a\bigr)^{1-\frac{1}{100000}}
=o(a),
$$
where the last equality uses $\delta\leq Ca^{\frac{2}{q_0}}$. The cutoff equals one near the origin, giving the second assertion.
\end{proof}

\begin{prop}\label{hds:prop:neutral-ode}
The coefficient $\alpha$ satisfies the following conclusions.
\begin{enumerate}
\item For almost every sufficiently negative $\tau$,
\begin{equation}\label{hds:eq:neutral-ode}
\alpha'=-\dfrac{8}{\sqrt{2(n-3)}}\alpha^2+o(a^2)\qquad(\tau\to-\infty).
\end{equation}
\item For sufficiently negative $\tau$, one has $\alpha<0$ and
\begin{equation}\label{sec8:eq:alpha-asymptotic}
\alpha(\tau)=\dfrac{\sqrt{2(n-3)}}{8\tau}
+o(|\tau|^{-1})\qquad(\tau\to-\infty).
\end{equation}
\end{enumerate}
\end{prop}

\begin{proof}
(1) After subtracting $\mathcal LU$ from~\eqref{hds:eq:U-exact}, the quadratic terms are
\begin{equation}\label{hds:eq:quadratic-main}
-\dfrac{U^2}{2\sqrt{2(n-3)}}
-\dfrac{U_\xi^2}{\sqrt{2(n-3)}}
+\dfrac{n-2}{\sqrt{2(n-3)}}U_\xi U_\xi(0,\tau).
\end{equation}
The algebraic remainders are bounded by
$$
C|U|^3+C|U|U_\xi^2
+C|U(0,\tau)|\,|U_\xi|\,|U_\xi(0,\tau)|.
$$
Concavity bounds the remaining integral term by
$$
C|\xi|\,|U_\xi(\xi,\tau)|
\bigl(|U_\xi(0,\tau)|^2+|U_\xi(\xi,\tau)|^2\bigr).
$$
By Lemma~\ref{hds:lem:weighted-neutral} and~\eqref{hds:eq:local-smallness}, each remainder has projection $o(a^2)$ onto $h_2$. The last term in~\eqref{hds:eq:quadratic-main} has the same bound: $U_\xi(0,\tau)=o(a)$, and the weighted $L^2_\nu$ norm of $U_\xi$ is $O(a)$. The cutoff terms are bounded by the Gaussian tail. Equation~\eqref{hds:eq:scaled-error} bounds the contribution from $E$ by $O(e^\tau)$.

In the two remaining terms,~\eqref{hds:eq:weighted-neutral} lets us replace $U$ by $\alpha h_2$ and $U_\xi$ by $\alpha h_2'$. Gaussian integration gives
$$
\dfrac{\int h_2^3\,d\nu}{\int h_2^2\,d\nu}=8,
\qquad
\dfrac{\int(h_2')^2h_2\,d\nu}{\int h_2^2\,d\nu}=4.
$$
Thus each term contributes $-\dfrac{4\alpha^2}{\sqrt{2(n-3)}}$, and
$$
\alpha'=-\dfrac{8}{\sqrt{2(n-3)}}\alpha^2
+o(a^2)+O(e^\tau).
$$
The recurrence for $\Lambda^0$ in~\eqref{hds:eq:recurrences} becomes
$$
\Lambda^0(\tau-1)\geq(1-o(1))\Lambda^0(\tau).
$$
For every fixed $\beta\in(0,1)$, iteration therefore gives
$$
a(\tau)^2\geq c_\beta e^{\beta\tau}.
$$
Here $\Lambda^0>0$ for sufficiently negative times, by alternative \textup{(N)} and the positive term $\rho_{\max}^{q_0}$ in $\Lambda^+$. Thus $e^\tau=o(a^2)$, proving~\eqref{hds:eq:neutral-ode}.

(2) We first prove $a(\tau)=|\alpha(\tau)|$ for sufficiently negative $\tau$. Suppose $a(\bar\tau)>|\alpha(\bar\tau)|$ for a sufficiently negative $\bar\tau$. Since $\alpha(\tau)\to0$ as $\tau\to-\infty$, $|\alpha|$ attains its maximum over $(-\infty,\bar\tau]$ at an interior time. Nearby, $|\alpha|\geq \dfrac{a(\bar\tau)}{2}$ and $a\leq a(\bar\tau)$. Equation~\eqref{hds:eq:neutral-ode} gives $\alpha'<-ca(\bar\tau)^2$ almost everywhere there. By local absolute continuity, $\alpha$ is strictly decreasing, so $|\alpha|$ cannot have an interior maximum. Thus $a=|\alpha|$ at all sufficiently negative times. Then $\alpha'<0$ almost everywhere. Since $\alpha(\tau)\to0$ as $\tau\to-\infty$, we have $\alpha<0$. Finally,
$$
\left(\dfrac{1}{\alpha}\right)'
=\dfrac{8}{\sqrt{2(n-3)}}+o(1).
$$
Integration toward $-\infty$ proves~\eqref{sec8:eq:alpha-asymptotic}.
\end{proof}
The asymptotic formula for $\alpha$ determines the orbit radius and its slope on bounded intervals of $\xi$. At $z=\pm L\sqrt{s}$, these estimates determine the tangent lines to the graph of $F$. Since $F$ is concave, the zeros of these tangent lines bound the distances to $p_\pm(s)$.

\begin{thm}\label{hds:thm:neutral}
With the original level parameter $s=f$, the following conclusions hold.
\begin{enumerate}
\item The orbit radius satisfies
\begin{equation}\label{hds:eq:neutral-expansion}
(\log s)\left(s^{-\frac{1}{2}}F(\sqrt{s}\,\xi,s)-\sqrt{2(n-3)}\right)
\longrightarrow-\dfrac{\sqrt{2(n-3)}}{8}(\xi^2-2)
\end{equation}
in $C^\infty_{\rm loc}(\mathbb R)$ as $s\to\infty$.
\item The level-set diameter satisfies
\begin{equation}\label{hds:eq:coarse-diameter}
D(s)=o(\sqrt{s}\log s)\qquad(s\to\infty).
\end{equation}
\end{enumerate}
\end{thm}

\begin{proof}
(1) Set
$$
V(\xi,\tau)=U(\xi,\tau)
-\dfrac{\sqrt{2(n-3)}}{8\tau}h_2(\xi).
$$
Fix $L\geq1$. On $[-L-1,L+1]$, the cutoff equals one for sufficiently negative $\tau$, and the Gaussian density is bounded below by a positive constant. Lemma~\ref{hds:lem:weighted-neutral} and Proposition~\ref{hds:prop:neutral-ode}, with $a(\tau)=|\alpha(\tau)|=O(|\tau|^{-1})$, therefore give
$$
|\tau|\,\|V(\cdot,\tau)\|_{H^1([-L-1,L+1])}\longrightarrow0.
$$
The one-dimensional Sobolev inequality gives the same limit in $C^0$. To obtain convergence of the first derivative, use the concavity of $U(\cdot,\tau)$. For $|\xi|\leq L$ and $0<h\leq1$,
$$
\dfrac{U(\xi+h,\tau)-U(\xi,\tau)}h
\leq U_\xi(\xi,\tau)
\leq\dfrac{U(\xi,\tau)-U(\xi-h,\tau)}h.
$$
The secant slopes of $h_2(\xi)=\xi^2-2$ differ from $h_2'(\xi)$ by $h$. Subtracting the corresponding quadratic term and multiplying by $|\tau|$, we obtain
$$
|\tau|\,\|V_\xi(\cdot,\tau)\|_{C^0([-L,L])}
\leq\dfrac{2|\tau|}{h}\,
\|V(\cdot,\tau)\|_{C^0([-L-1,L+1])}
+\dfrac{\sqrt{2(n-3)}}8h.
$$
First let $\tau\to-\infty$ and then $h\downarrow0$. Thus
\begin{equation}\label{hds:eq:neutral-c1}
|\tau|\,\|V(\cdot,\tau)\|_{C^1([-L,L])}\longrightarrow0
\qquad(\tau\to-\infty).
\end{equation}

We now estimate higher spatial derivatives. Set $N=(\partial_\tau-\mathcal L)U$. Subtracting the linear terms from~\eqref{hds:eq:U-exact} gives
\begin{align*}
N={}&-\dfrac{U^2}{2(\sqrt{2(n-3)}+U)}
-\dfrac{U_\xi^2}{\sqrt{2(n-3)}+U}\\
&+(n-2)U_\xi\left\{
\dfrac{U_\xi(0,\tau)}{\sqrt{2(n-3)}+U(0,\tau)}
-\int_0^\xi\dfrac{U_\xi(\eta,\tau)^2}
{(\sqrt{2(n-3)}+U(\eta,\tau))^2}\,d\eta
\right\}+E.
\end{align*}
Equation~\eqref{hds:eq:neutral-c1} gives $|U|+|U_\xi|\leq C_L|\tau|^{-1}$ on $[-4L,4L]$. The denominators are bounded below by a positive constant. The first two terms in $N$ and the product containing $U_\xi(0,\tau)$ are therefore $O_L(|\tau|^{-2})$; the integral term is $O_L(|\tau|^{-3})$. By~\eqref{hds:eq:scaled-error}, $E=O_L(e^\tau)$. Hence
\begin{equation}\label{hds:eq:neutral-forcing}
\sup_{r\in[\tau-2,\tau]}
\|N(\cdot,r)\|_{C^0([-4L,4L])}
\leq C_L|\tau|^{-2}.
\end{equation}

For every fixed integer $k\geq0$,~\eqref{hds:eq:local-smallness} bounds all spatial derivatives of $U$ through order $k+1$ on this interval. Equation~\eqref{hds:eq:scaled-error} bounds the derivatives of $E$. Differentiating the displayed expression for $N$ in $\xi$ thus gives
$$
\sup_{r\in[\tau-2,\tau]}
\|N(\cdot,r)\|_{C^k([-4L,4L])}\leq C_{L,k}.
$$
Indeed, differentiating the integral first gives its integrand, and further spatial derivatives involve only derivatives of $U$ and the same positive denominators. For each fixed $j\geq0$, interpolate the $C^0$ bound in~\eqref{hds:eq:neutral-forcing} with the $C^{2j+2}$ bound on the larger interval. The one-dimensional interpolation inequality gives
\begin{equation}\label{hds:eq:neutral-forcing-derivatives}
\begin{aligned}
\sup_{r\in[\tau-2,\tau]}
\|N(\cdot,r)\|_{C^j([-3L,3L])}
&\leq C_{L,j}\left(
\sup_{r\in[\tau-2,\tau]}
\|N(\cdot,r)\|_{C^0([-4L,4L])}
\right)^{1-\frac{j}{2j+2}}\\
&\leq C_{L,j}|\tau|^{-1-\frac1{j+1}}.
\end{aligned}
\end{equation}

Since $\mathcal Lh_2=0$, the equation for $V$ is
$$
(\partial_\tau-\mathcal L)V
=N+\dfrac{\sqrt{2(n-3)}}{8\tau^2}h_2.
$$
For each $k\geq0$, differentiation in $\xi$ gives
$$
(\partial_\tau-\mathcal L)\partial_\xi^kV
=-\dfrac{k}{2}\partial_\xi^kV
+\partial_\xi^kN
+\dfrac{\sqrt{2(n-3)}}{8\tau^2}\partial_\xi^kh_2.
$$
Apply the local energy estimate to these equations, using spatial cutoffs in $[-2L,2L]$ and time cutoffs in $[\tau-2,\tau]$. Multiplication by the cutoff squared times $\partial_\xi^kV$ and integration by parts control its final-time $L^2$ norm and the space-time $L^2$ norm of $\partial_\xi^{k+1}V$. Iterating on nested intervals for $k=0,\ldots,j+1$, and then applying the one-dimensional embedding $H^{j+1}\subset C^j$, yields
$$
\begin{aligned}
\|V(\cdot,\tau)\|_{C^j([-L,L])}
\leq C_{L,j}\Bigg(&
\sup_{r\in[\tau-2,\tau]}
\|V(\cdot,r)\|_{L^2([-2L,2L])}
+|\tau|^{-2}\\
&+\sum_{k=0}^{j+1}\sup_{r\in[\tau-2,\tau]}
\|\partial_\xi^kN(\cdot,r)\|_{C^0([-2L,2L])}
\Bigg).
\end{aligned}
$$
The first term is $o(|\tau|^{-1})$ by the local $H^1$ convergence established at the start of the proof. Every term in the sum is $o(|\tau|^{-1})$ by~\eqref{hds:eq:neutral-forcing-derivatives}. Consequently,
$$
|\tau|\,\|V(\cdot,\tau)\|_{C^j([-L,L])}\longrightarrow0
\qquad(\tau\to-\infty)
$$
for every fixed $L$ and $j$.

Finally, let $s=f$ again, and write $s+\mu$ for the translated level parameter. By the definition of $U$,
$$
s^{-\frac12}F(\sqrt{s}\,\xi,s)
=\sqrt{\dfrac{s+\mu}{s}}\left[
\sqrt{2(n-3)}+
U\left(\sqrt{\dfrac{s}{s+\mu}}\,\xi,-\log(s+\mu)\right)
\right].
$$
Here $\mu$ is fixed, so
$$
(\log s)\left(\sqrt{\dfrac{s+\mu}{s}}-1\right)
=O\!\left(\dfrac{\log s}{s}\right),\qquad
\dfrac{\log s}{\log(s+\mu)}\longrightarrow1.
$$
The spatial dilation tends to the identity, and each spatial derivative contributes a factor $\sqrt{\dfrac{s}{s+\mu}}\to1$. The convergence just proved therefore gives~\eqref{hds:eq:neutral-expansion} with the original parameter.

(2) The first-derivative convergence in~\eqref{hds:eq:neutral-c1}, followed by the same change of parameter, gives for every fixed $L>0$
$$
F(\pm L\sqrt{s},s)=(\sqrt{2(n-3)}+o(1))\sqrt{s},
\qquad
F_z(\pm L\sqrt{s},s)
=\mp\dfrac{\sqrt{2(n-3)}L+o(1)}{4\log s}.
$$
Concavity bounds the distance to the right endpoint by the zero of the tangent line:
$$
d_+(s)\leq L\sqrt{s}
+\dfrac{F(L\sqrt{s},s)}{-F_z(L\sqrt{s},s)}
\leq L\sqrt{s}+\left(\dfrac{4}{L}+o(1)\right)\sqrt{s}\log s.
$$
Apply the same argument to $d_-$. Since $D=d_++d_-$, let $s\to\infty$ and then $L\to\infty$ to obtain~\eqref{hds:eq:coarse-diameter}.
\end{proof}

\section{Scalar Curvature Decay and the Ray Limit}\label{sec:decay-and-cone}\label{sec:curvature-decay}\label{sec:intermediate-region}

The radius expansion in Theorem~\ref{hds:thm:neutral} and its first spatial derivative give estimates for $F$ and $F_z$ on $|z|\leq L\sqrt{s}$, with $L$ fixed. In this section we extend these estimates to the whole meridian. We first bound $F_z$ where $F$ is a fixed positive multiple of $\sqrt{s}$, and then compare $F$ at different levels while keeping $z$ fixed. Concavity gives a bound for $D(s)$, from which Proposition~\ref{hd:prop:bridge} yields the scalar curvature estimate. We then compare $d_g(x,y)$ with $|f(x)-f(y)|$ to prove convergence to a ray.

Throughout this section, $s=f$ is the original level parameter. We use the comparison method in~\cite[Section~6]{ABDS22} and~\cite[Section~5.2]{MMS26}.

\begin{lemma}\label{hds:lem:log-slope}
The orbit radius satisfies the following estimates.
\begin{enumerate}
\item[\textup{(1)}] As $s\to\infty$, the maximum of $F(\cdot,s)$ occurs at $z=o(\sqrt{s})$, and
\begin{equation}\label{hds:eq:maximum-log}
\dfrac{F_{\max}(s)}{\sqrt{2(n-3)s}}
=1+\dfrac{1}{4\log s}+o((\log s)^{-1}).
\end{equation}
\item[\textup{(2)}] For each fixed $\theta\in(0,\dfrac{1}{2})$,
\begin{equation}\label{hds:eq:log-slope}
F_z^2\leq\dfrac{C_\theta}{\log s}
\qquad\text{where }F\geq\theta\sqrt{2(n-3)s},
\end{equation}
for all sufficiently large $s$.
\end{enumerate}
\end{lemma}

\begin{proof}
\textup{(1)} For fixed $\varepsilon>0$, Theorem~\ref{hds:thm:neutral} gives $F_z(-\varepsilon\sqrt{s},s)>0$ and $F_z(\varepsilon\sqrt{s},s)<0$ for all large $s$. Since $F$ is strictly concave, the unique maximum lies between $-\varepsilon\sqrt{s}$ and $\varepsilon\sqrt{s}$. As $\varepsilon$ is arbitrary, the location of the maximum divided by $\sqrt{s}$ tends to zero. Substituting this location in the uniform expansion~\eqref{hds:eq:neutral-expansion} proves~\eqref{hds:eq:maximum-log}.

\textup{(2)} Fix $C>0$ so that $\dfrac{F_{\max}(s)}{\sqrt{2(n-3)s}}\leq1+\dfrac{C}{\log s}$ for large $s$. For any large $s_0$, set $L^2=\dfrac{\log s_0}{100C}$. Then
$$
\dfrac{F_{\max}(s)}{\sqrt{2(n-3)s}}
\leq1+\dfrac{1}{100L^2}\qquad(s\geq s_0),
$$
and $s_0\geq D_0L^3$ for large $s_0$. Lemma~\ref{hds:lem:barrier} applies without translating the parameter, since~\eqref{hds:eq:maximum-log} gives $F_{\max}(s)^2\geq2(n-3)s$ for large $s$. Where $F\geq\theta\sqrt{2(n-3)s}$, the barrier in Lemma~\ref{hds:lem:barrier} satisfies $\psi_L\leq C_\theta L^{-2}$. At $s=s_0$, this gives $F_z^2\leq C_\theta L^{-2}\leq C_\theta(\log s_0)^{-1}$. Since $s_0$ is arbitrary, we obtain~\eqref{hds:eq:log-slope}.
\end{proof}

We extend~\eqref{hds:eq:neutral-expansion} to $|z|\geq M\sqrt{s}$ by integrating the radius equation at fixed $z$.

\begin{prop}\label{hds:prop:middle-upper}
Fix $\theta\in(0,\dfrac{1}{2})$. For every $\varepsilon>0$ there exists $M>1$ such that, for all sufficiently large $s$,
\begin{equation}\label{hds:eq:middle-upper}
F(z,s)^2\leq2(n-3)s
-\dfrac{n-3}{2}(1-\varepsilon)\dfrac{z^2}{\log s}
\end{equation}
whenever $|z|\geq M\sqrt{s}$ and $F(z,s)\geq\theta\sqrt{2(n-3)s}$.
\end{prop}

\begin{proof}
We first derive a lower bound for the growth of $F^2$ at fixed $z$, following~\cite[Corollary~5.11]{MMS26}. Equation~\eqref{hds:eq:F-unintegrated} implies that, for fixed $\theta\in(0,\dfrac{1}{2})$ and all large $s$,
\begin{equation}\label{hds:eq:radius-growth}
\partial_s F(z,s)^2\geq2(n-3)-\dfrac{C_\theta}{\log s}
\end{equation}
whenever $|z|\geq\sqrt{s}$ and $F(z,s)\geq\theta\sqrt{2(n-3)s}$.

By Lemma~\ref{hds:lem:log-slope}, the maximum lies in $|z|<\sqrt{s}$. Thus $F_z\leq0$ for $z\geq\sqrt{s}$ and $F_z\geq0$ for $z\leq-\sqrt{s}$. In~\eqref{hds:eq:F-unintegrated}, the terms
$$
F_{zz},\qquad
-(n-2)F_z\int_0^z\dfrac{F_{zz}}{F}\,d\eta,
\qquad-\dfrac{\mathcal E^{\rm orb}}{F},
\qquad F_z\int_0^z\mathcal E^{\rm rad}\,d\eta
$$
are all nonpositive. Indeed, $F_{zz}\leq0$ and $\mathcal E^{\rm orb},\mathcal E^{\rm rad}\geq0$. The integral of $\dfrac{F_{zz}}{F}$ from $0$ to $z$ is nonpositive for $z>0$ and nonnegative for $z<0$; the integral of $\mathcal E^{\rm rad}$ has the opposite signs. Combining these signs with those of $F_z$ gives the assertion. Hence
$$
-F_s\leq-\dfrac{(n-3)(1-F_z^2)}{F},
\qquad
\partial_sF^2\geq2(n-3)(1-F_z^2).
$$
Substitution of~\eqref{hds:eq:log-slope} proves~\eqref{hds:eq:radius-growth}.

Fix $0<\varepsilon<1$ and $M>2$, to be chosen at the end. For a point $(z_0,s_0)$ as in the statement, set $s_*=\dfrac{z_0^2}{M^2}\geq s_0$. To integrate at $z_0$ we need it to stay in the meridian interval $[-d_-(s),d_+(s)]$. The normalized gradient flow transports $q(s)$ and $p_\pm(s)$. The first variation formula~\eqref{hd:eq:diameter-first-variation}, applied to the arcs with coordinate intervals $[-d_-(s),0]$ and $[0,d_+(s)]$, expresses each length derivative as the integral of $|\nabla f|^{-2}\Ric(\partial_z,\partial_z)$. This integrand is nonnegative, so
\begin{equation}\label{hds:eq:endpoint-monotonicity}
d_-'(s)\geq0,\qquad d_+'(s)\geq0.
\end{equation}
Thus $F(z_0,s)$ is defined for $s_0\leq s\leq s_*$, and $|z_0|\geq M\sqrt{s}$ on this interval.

The inequality $F(z_0,s)\geq\theta\sqrt{2(n-3)s}$ persists on this interval. Indeed, at any zero of
$$
F(z_0,s)^2-2(n-3)\theta^2s,
$$
equation~\eqref{hds:eq:radius-growth} bounds its derivative from below by
$$
2(n-3)(1-\theta^2)-\dfrac{C_\theta}{\log s}>0.
$$
A first exit below zero is therefore impossible. Integrating~\eqref{hds:eq:radius-growth} at fixed $z_0$ yields
\begin{equation}\label{hds:eq:integrated-radius-growth}
F(z_0,s_0)^2
\leq F(z_0,s_*)^2-2(n-3)(s_*-s_0)
+\dfrac{C_\theta s_*}{\log s_0}.
\end{equation}
At $s=s_*$, we have $z_0=\pm M\sqrt{s_*}$, so Theorem~\ref{hds:thm:neutral} gives
\begin{align}\label{hds:eq:terminal-core}
F(z_0,s_*)^2
&=2(n-3)s_*-
\dfrac{(n-3)(M^2-2)}{2}\dfrac{s_*}{\log s_*}
+o\!\left(\dfrac{s_*}{\log s_*}\right)\notag\\
&\leq2(n-3)s_*
-\dfrac{(n-3)(M^2-4)}{2}\dfrac{s_*}{\log s_*},
\end{align}
as $s_*\to\infty$ with $M$ fixed.

The expansion at $s_*$ involves $\log s_*$, whereas the desired estimate at $(z_0,s_0)$ involves $\log s_0$. Since $|z_0|\leq D(s_0)$, the diameter bound~\eqref{hds:eq:coarse-diameter} gives
$$
s_*\leq\dfrac{D(s_0)^2}{M^2}
\leq C_Ms_0(\log s_0)^2.
$$
Consequently,
\begin{equation}\label{hds:eq:log-ratio}
1\leq\dfrac{\log s_*}{\log s_0}
\leq1+\dfrac{2\log\log s_0+O_M(1)}{\log s_0}
=1+o(1),
\end{equation}
as $s_0\to\infty$, uniformly for fixed $\theta$ and $M$. Combine~\eqref{hds:eq:integrated-radius-growth}--\eqref{hds:eq:log-ratio} and substitute $s_*=\dfrac{z_0^2}{M^2}$ to obtain
$$
F(z_0,s_0)^2\leq2(n-3)s_0-
\left\{\dfrac{n-3}{2}\left(1-\dfrac{4}{M^2}\right)
-\dfrac{C_\theta}{M^2}-o(1)\right\}
\dfrac{z_0^2}{\log s_0}.
$$
Choose $M$ sufficiently large, depending on $\theta$ and $\varepsilon$, and then take $s_0$ sufficiently large. This proves~\eqref{hds:eq:middle-upper}.
\end{proof}

At a point where $F$ is a small fixed multiple of $\sqrt{s}$, Proposition~\ref{hds:prop:middle-upper} bounds the distance from $z=0$. Concavity bounds the remaining distance to $p_\pm(s)$.

\begin{thm}\label{hds:thm:diameter}
There is a constant $C>0$ such that, for all sufficiently large $s$,
\begin{equation}\label{hds:eq:log-diameter}
D(s)\leq C\sqrt{s\log s},\qquad
\limsup_{s\to\infty}\dfrac{D(s)}{\sqrt{s\log s}}\leq4.
\end{equation}
\end{thm}

\begin{proof}
Fix $\theta\in(0,\dfrac{1}{2})$. For large $s$, let $z_\theta^-<0<z_\theta^+$ be the two points where
$$
F(z_\theta^\pm,s)=\theta\sqrt{2(n-3)s}.
$$
Strict concavity, the zero endpoint values, and $\dfrac{F(0,s)}{\sqrt{s}}\to\sqrt{2(n-3)}$ give existence and uniqueness. Equation~\eqref{hdn:eq:reference-profile} gives $\dfrac{|z_\theta^\pm|}{\sqrt{s}}\to\infty$ as $s\to\infty$. Apply Proposition~\ref{hds:prop:middle-upper}. For each fixed $\varepsilon\in(0,1)$,
$$
\limsup_{s\to\infty}
\dfrac{|z_\theta^\pm(s)|}{\sqrt{s\log s}}
\leq2\sqrt{\frac{1-\theta^2}{1-\varepsilon}}.
$$
Letting $\varepsilon\downarrow0$ removes the denominator on the right.

On the right side, concavity gives
$$
F_z(z_\theta^+,s)
\leq\dfrac{F(z_\theta^+,s)-F(0,s)}{z_\theta^+}<0.
$$
The graph of a concave function lies below its tangent line. Since $F(d_+(s),s)=0$, the tangent line at $z_\theta^+$ therefore vanishes no earlier than $d_+(s)$. Consequently,
$$
d_+(s)\leq z_\theta^+
+\dfrac{F(z_\theta^+,s)}{-F_z(z_\theta^+,s)}
\leq\left(\dfrac{1}{1-\theta}+o(1)\right)z_\theta^+.
$$
Applying the same argument to $F(-z,s)$ gives the corresponding estimate for $d_-(s)$. Adding the two estimates and using $D=d_-+d_+$, we obtain
$$
\limsup_{s\to\infty}\dfrac{D(s)}{\sqrt{s\log s}}
\leq4\sqrt{\frac{1+\theta}{1-\theta}}.
$$
Letting $\theta\downarrow0$ proves~\eqref{hds:eq:log-diameter}.
\end{proof}

\begin{coro}\label{hds:cor:curvature-interface}
For all sufficiently large $s$,
\begin{equation}\label{hds:eq:curvature-interface}
m(s)\leq C\dfrac{\log s}{s}.
\end{equation}
In particular, $R(x)\to0$ uniformly as $r(x)\to\infty$.
\end{coro}

\begin{proof}
Proposition~\ref{hd:prop:bridge} and Theorem~\ref{hds:thm:diameter} give
$$
m(s)\leq C\dfrac{D(s)^2}{s^2}\leq C\dfrac{\log s}{s}.
$$
Since $f$ is proper, $r(x)\to\infty$ implies $f(x)\to\infty$. The bound $R(x)\leq m(f(x))$ then gives uniform convergence of $R$ to zero.
\end{proof}

\begin{proof}[Curvature bounds in Theorem~\ref{thm:curvature-decay}]
The estimates for $m(s)$ and $D(s)$ are~\eqref{hds:eq:curvature-interface} and~\eqref{hds:eq:log-diameter}. The comparison $cr-C\leq f\leq r$ in~\eqref{hd:eq:proper} converts the upper bound for $m$ into
$$
R(x)\leq C\dfrac{\log(2+r(x))}{1+r(x)}.
$$
Increasing $C$ on a compact sublevel set gives the stated upper bound on all of $M$.
\end{proof}

It remains to prove convergence to a ray in Theorem~\ref{thm:curvature-decay}. Since $R\to0$, Hamilton's identity gives $|\nabla f|\to1$. We first integrate along gradient trajectories to compare their lengths with differences of $f$, then use the bound for $D(s)$ to estimate $d_g(x,y)$.

\begin{prop}\label{hd:prop:ray-distance}
There exists $C>0$ such that the following distance comparisons hold.
\begin{enumerate}
\item[\textup{(1)}] For all $x\in M$,
\begin{equation}\label{hd:eq:r-u}
0\leq r(x)-f(x)
\leq C\bigl(1+\log^2(2+f(x))\bigr).
\end{equation}
\item[\textup{(2)}] For all $x,y\in M$, set $S=\max\{f(x),f(y),2\}$. Then
\begin{equation}\label{hd:eq:distance-height}
|f(x)-f(y)|\leq d_g(x,y)
\leq |f(x)-f(y)|+C\sqrt{S\log S}+C(\log S)^2+C.
\end{equation}
\end{enumerate}
\end{prop}

\begin{proof}
\textup{(1)} Integrating $|\nabla f|\leq1$ along curves from $p$ to $x$ gives $f(x)\leq r(x)$. Fix $s_1>2$ so that $R\leq\dfrac{1}{2}$ on $\{f\geq s_1\}$. Hamilton's identity and Corollary~\ref{hds:cor:curvature-interface} give
$$
\dfrac{1}{|\nabla f|}-1
=\dfrac{1}{\sqrt{1-R}}-1
\leq CR\leq C\dfrac{\log s}{s}
\qquad\text{on }\Sigma_s,\quad s\geq s_1.
$$
Parametrized by $s=f$, a normalized gradient trajectory has speed $\dfrac{1}{|\nabla f|}$. Its length from $s_1$ to $s$ is at most
$$
s-s_1+C\int_{s_1}^s\dfrac{\log t}{t}\,dt
\leq s-s_1+C(\log s)^2.
$$
Join its initial point to $p$ in a fixed compact set. This proves~\eqref{hd:eq:r-u} for $f\geq s_1$. Increase $C$ to cover the remaining compact sublevel set.

\textup{(2)} Integrating $|\nabla f|\leq1$ along curves from $x$ to $y$ gives $|f(x)-f(y)|\leq d_g(x,y)$. For the upper bound, assume $f(x)\leq f(y)$. If $f(x)\geq s_1$, follow the normalized gradient trajectory from $x$ to level $f(y)$, then join its endpoint to $y$ within the level. The first length is at most $f(y)-f(x)+C(\log S)^2$, and the second at most $D(f(y))\leq C\sqrt{S\log S}$. If $f(x)<s_1\leq f(y)$, join $x$ by a uniformly bounded path to the point on $\Sigma_{s_1}$ reached by flowing backward from $y$. Use the same estimate for the remaining trajectory. If both points lie in $\{f\leq s_1\}$, use compactness. This proves~\eqref{hd:eq:distance-height}.
\end{proof}

\begin{proof}[Convergence to a ray in Theorem~\ref{thm:curvature-decay}]
Fix $T>0$ and let $L\to\infty$. On $\overline B_g(p,TL)$, the function $\dfrac{f}{L}$ takes values in $[0,T]$ and sends $p$ to zero. Equation~\eqref{hd:eq:distance-height} bounds the difference between $L^{-1}d_g(x,y)$ and $L^{-1}|f(x)-f(y)|$, uniformly for points in this ball, by
$$
O_T\!\left(\sqrt{\frac{\log L}{L}}\right).
$$
Every nonnegative value of $f$ is attained. Equation~\eqref{hd:eq:r-u} implies that the image of this ball contains
$$
\left[0,T-C_T\dfrac{1+\log^2(2+TL)}{L}\right]
$$
for all large $L$. Thus the values of $\dfrac{f}{L}$ approximate every point of $[0,T]$ as $L\to\infty$, and the error in distances tends to zero. These maps give pointed Gromov--Hausdorff convergence
$$
(M,L^{-2}g,p)\longrightarrow([0,\infty),dt^2,0).
$$
This proves the remaining assertion of Theorem~\ref{thm:curvature-decay}.
\end{proof}

\begin{proof}[Proof of Corollary~\ref{cor:distance-volume}]
The distance estimate is~\eqref{hd:eq:r-u}. Dividing by $r$ and using $f\leq r$ gives $\dfrac{f}{r}\to1$ uniformly as $r\to\infty$. For the level volume, we integrate the orbit volumes along a meridian of length $D(s)$. Lemma~\ref{hds:lem:log-slope} gives $F_{\max}(s)\leq C\sqrt{s}$. For the ball volume, $f(x)\leq r(x)$ gives $B_g(p,r)\subset\{f\leq r\}$. Choose $s_0>1$ so that $|\nabla f|\geq c>0$ on $\{f\geq s_0\}$. The warped product formula on each level and the coarea formula then give
\begin{equation}\label{ug:eq:volume-upper}
\begin{aligned}
\operatorname{Vol}_{n-1}(\Sigma_s)
&=\operatorname{Vol}(\mathbb S^{n-2})\int_{-d_-(s)}^{d_+(s)}F(z,s)^{n-2}\,dz\\
&\leq Cs^{\frac{n-2}{2}}D(s)
\leq Cs^{\frac{n-1}{2}}\sqrt{\log s},\\
\operatorname{Vol}_{n}B_g(p,r)
&\leq C+C\int_{s_0}^r \operatorname{Vol}_{n-1}(\Sigma_t)\,dt
\leq Cr^{\frac{n+1}{2}}\sqrt{\log r}.
\end{aligned}
\end{equation}
\end{proof}

\section{Tip Geometry}\label{sec:refined-geometry}\label{sec:tip-comparison}

Proposition~\ref{hd:prop:bridge} gives $m(s)\leq CA(s)$, and Proposition~\ref{hd:prop:diameter-variation} gives $D'(s)\geq c\sqrt{A(s)}$. We now sharpen these estimates by studying the two points $p_\pm(s)\in\Gamma\cap\Sigma_s$. Since $R\to0$, the level metrics rescaled by $A_\pm(s)$ converge to the Bryant soliton. We use this convergence to prove
$$
\dfrac{m(s)}{A(s)}\longrightarrow1,
\qquad
\dfrac{d_\pm'(s)}{\sqrt{A_\pm(s)}}\longrightarrow1
\qquad(s\to\infty).
$$
The slope bound from Lemma~\ref{hds:lem:log-slope} then gives matching upper and lower bounds for $d_\pm(s)$ and $A_\pm(s)$. In dimension four, the asymptotic results of~\cite{MMS26} determine the leading coefficients as well.

Throughout this section, $A_\pm(s)=R(p_\pm(s))$ and $A(s)=\max\{A_+(s),A_-(s)\}$. The reference trajectory and the distances $d_\pm(s)$ are those fixed in Subsection~\ref{sec:neck-stability}.

\begin{lemma}\label{ug:lem:axis-layer-cap}
For either sign, as $s\to\infty$,
\begin{equation}\label{ug:eq:axis-layer-limit}
(\Sigma_s,A_\pm(s)g_s,p_\pm(s))
\longrightarrow(\mathrm{Bry}^{n-1},g_{\mathrm{Bry}},p_{\mathrm{tip}})
\end{equation}
in the pointed smooth Cheeger--Gromov sense, preserving the standard sphere orbits. The point $p_{\mathrm{tip}}$ is the unique critical point of the Bryant potential. We normalize $g_{\mathrm{Bry}}$ to have scalar curvature one at $p_{\mathrm{tip}}$.
\end{lemma}

\begin{proof}
Theorem~\ref{thm:curvature-decay} gives $A_\pm(s)\to0$. Fix a sign and $s_i\to\infty$, and set $A_i=A_\pm(s_i)$. By Theorem~\ref{thm:curvature-scale-limits}, a subsequence satisfies
$$
(M,A_ig,p_\pm(s_i))\longrightarrow
(\mathrm{Bry}^{n-1}\times\mathbb R,g_{\mathrm{Bry}}+dt^2,(p_{\mathrm{tip}},0)).
$$
Set $g_i=A_i g$ and $f_i=\sqrt{A_i}(f-s_i)$ on $M$. After pullback by the convergence maps, on each compact subset of $\mathrm{Bry}^{n-1}\times\mathbb R$,
$$
\Hess_{g_i}f_i
=\sqrt{A_i}\Ric_{g_i}\longrightarrow0,\qquad
|\nabla^{g_i}f_i|_{g_i}^2
=1-A_iR_{g_i}\longrightarrow1.
$$
Smooth metric convergence bounds the curvature and its derivatives on each compact subset. The gradient bound and $f_i(p_\pm(s_i))=0$ bound the pulled-back functions there. Differentiating the Hessian identity gives bounds for all higher derivatives. Arzel\`a--Ascoli and a diagonal choice over a compact exhaustion therefore give a further subsequence converging in $C^\infty_{\rm loc}$ to a globally defined function $f_\infty$. Passing to the limit in the two displayed identities shows that $\nabla f_\infty$ is parallel and has unit length. Positive Ricci curvature excludes nonzero parallel fields on the Bryant factor. Choose the line orientation so that $f_\infty(y,t)=t$.

The implicit function theorem applied after pullback shows that $\Sigma_{s_i}=f_i^{-1}(0)$ is locally a graph converging smoothly to $\mathrm{Bry}^{n-1}\times\{0\}$. The convergence maps preserve the sphere orbits, so their radii and meridian derivatives converge as well. Every sequence has this normalized subsequential limit, proving~\eqref{ug:eq:axis-layer-limit}.
\end{proof}

The Bryant limit controls $R$ near $p_\pm(s)$. On the remaining part of the level set, we use the bound $R\phi^2\leq C$ and concavity of $F$ to compare $R$ with $A(s)$.

\begin{prop}\label{ug:prop:max-ratio}
As $s\to\infty$,
\begin{equation}\label{ug:eq:max-ratio}
\dfrac{m(s)}{A(s)}\longrightarrow1.
\end{equation}
\end{prop}

\begin{proof}
Write the normalized Bryant metric as $d\rho^2+h(\rho)^2g_{\mathbb S^{n-2}}$, with potential $b$. Its scalar curvature is at most one, since $R_{\mathrm{Bry}}+(b')^2=1$. Fix $\varepsilon>0$ and a constant $C_R$ with $R\phi^2\leq C_R$ from Proposition~\ref{hd:prop:Rq}. Equations~\eqref{ug:eq:bryant-y}--\eqref{ug:eq:bryant-h} give $h(L)\to\infty$ as $L\to\infty$. Choose a fixed $L$ with
\begin{equation}\label{ug:eq:cap-choice}
\dfrac{4C_R}{h(L)^2}<1.
\end{equation}
Let $\rho_-=z+d_-(s)$ and $\rho_+=d_+(s)-z$, the meridian distances from $p_-(s)$ and $p_+(s)$, respectively. Define $\mathcal C_\pm(s,L)$ to be the union of sphere orbits with $0\leq\rho_\pm\leq\dfrac{L}{\sqrt{A_\pm(s)}}$, and let $\partial_{\mathrm{in}}\mathcal C_\pm(s,L)$ denote the orbit where equality holds. Lemma~\ref{ug:lem:axis-layer-cap} gives convergence of the induced level metrics. The convergence of $(M,A_\pm(s)g,p_\pm(s))$ in the same proof also gives convergence of the ambient scalar curvature. Consequently, for large $s$,
\begin{gather}
\sup_{\mathcal C_\pm(s,L)}R\leq(1+\varepsilon)A_\pm(s),
\label{ug:eq:cap-curvature}\\
\left.\phi\right|_{\partial_{\mathrm{in}}\mathcal C_\pm(s,L)}
\geq\dfrac{h(L)}{2\sqrt{A_\pm(s)}},
\qquad
\left.\dfrac{d\phi}{d\rho_\pm}\right|_{\partial_{\mathrm{in}}\mathcal C_\pm(s,L)}
\geq\dfrac{1}{2}h'(L)>0,
\label{ug:eq:cap-radius}
\end{gather}
Since $\dfrac{d\phi}{d\rho_\pm}>0$ at each inner boundary and $F$ is strictly concave, both intervals end before the maximum when measured from the corresponding pole. Thus $\mathcal C_-(s,L)$ and $\mathcal C_+(s,L)$ are disjoint.

Between these two boundary orbits, a concave function is at least as large as the smaller of its two endpoint values. Applying this to $F$ and using $A_\pm(s)\leq A(s)$ gives
$$
\phi^2\geq\dfrac{h(L)^2}{4A(s)},
\qquad
R\leq\dfrac{C_R}{\phi^2}
\leq\dfrac{4C_R}{h(L)^2}A(s)<A(s).
$$
Together with~\eqref{ug:eq:cap-curvature}, this gives $A(s)\leq m(s)\leq(1+\varepsilon)A(s)$ for all large $s$. Let $\varepsilon\downarrow0$.
\end{proof}

We next express $d_\pm'(s)$ as an integral of Ricci curvature along the meridian from $p_\pm(s)$ to $q(s)$. The Bryant limit determines this integral up to an error that is small compared with $\sqrt{A_\pm(s)}$. This extends the calculation in~\cite[Lemma~5.17]{MMS26} to dimension $n$.

\begin{prop}\label{ug:prop:end-variation}
For each choice of sign,
\begin{equation}\label{ug:eq:end-variation}
d_\pm'(s)=(1+o(1))\sqrt{A_\pm(s)}
\qquad\text{as }s\to\infty.
\end{equation}
\end{prop}

\begin{proof}
Fix a sign. Write $h_s(\rho)$ for the orbit radius at meridian distance $\rho\in[0,d_\pm(s)]$ from $p_\pm(s)$ toward $q(s)$. Then $h_s(0)=0$, $h_s'(0)=1$, $h_s''\leq0$, and $|h_s'|\leq1$. Equation~\eqref{hdn:eq:reference-profile} gives, as $s\to\infty$,
\begin{equation}\label{ug:eq:reference-cap-data}
h_s(d_\pm(s))=F(0,s)\sim\sqrt{2(n-3)s},
\qquad h_s'(d_\pm(s))=o(1).
\end{equation}
The derivative at $q(s)$ is $-F_z(0,s)$ when the chosen pole is $p_+(s)$ and $F_z(0,s)$ when it is $p_-(s)$.

Pull back by the normalized gradient flow to fix $p_\pm(s)$ and $q(s)$. The meridian segment joining these points is a minimizing geodesic and varies smoothly with $s$. By~\eqref{hd:eq:layer-evolution}, its length satisfies
\begin{equation}\label{ug:eq:exact-end-variation}
d_\pm'(s)=\int_0^{d_\pm(s)}\left\{-(n-2)\dfrac{h_s''}{h_s}
+\mathcal E^{\rm rad}\right\}\,d\rho.
\end{equation}
The term $-\dfrac{(n-2)h_s''}{h_s}$ equals $\Ric_{g_s}(\partial_\rho,\partial_\rho)$ for $\rho>0$ and extends smoothly to the tip along $\sigma_s$.

The error tensor bound~\eqref{hd:eq:error-bounds} gives
$$
0\leq\int_0^{d_\pm(s)}\mathcal E^{\rm rad}\,d\rho\leq Cm(s)^2D(s).
$$
Combine $A_\pm(s)\geq \dfrac{c}{1+s}$ from~\eqref{hd:eq:lower-R} with Theorem~\ref{thm:curvature-decay} to obtain
\begin{equation}\label{ug:eq:end-error-negligible}
\dfrac{1}{\sqrt{A_\pm(s)}}\int_0^{d_\pm(s)}\mathcal E^{\rm rad}\,d\rho
\leq C\dfrac{(\log s)^{\frac{5}{2}}}{s}\longrightarrow0.
\end{equation}

Let $h$ and $b$ be the radius and potential of the Bryant soliton with scalar curvature one at its tip. For each fixed $L<\infty$, Lemma~\ref{ug:lem:axis-layer-cap} gives, as $s\to\infty$,
\begin{equation}\label{ug:eq:fixed-cap-profile}
\sqrt{A_\pm(s)}h_s\!\left(\dfrac{t}{\sqrt{A_\pm(s)}}\right)
\longrightarrow h(t)\qquad\text{in }C^\infty([0,L]).
\end{equation}
By Lemma~\ref{hdn:lem:axis-scale}, $sA_\pm(s)\to\infty$. Since $h_s(0)=0$ and $|h_s'|\leq1$, we have $d_\pm(s)\geq h_s(d_\pm(s))$. Equation~\eqref{ug:eq:reference-cap-data} then gives $\sqrt{A_\pm(s)}d_\pm(s)\geq c\sqrt{sA_\pm(s)}\to\infty$. Thus $\dfrac{L}{\sqrt{A_\pm(s)}}<d_\pm(s)$ for all large $s$. Set $t=\sqrt{A_\pm(s)}\rho$. The Ricci curvature of the rescaled level metric in the meridian direction converges smoothly, giving
\begin{equation}\label{ug:eq:cap-ricci-mass}
\dfrac{1}{\sqrt{A_\pm(s)}}\int_0^{\frac{L}{\sqrt{A_\pm(s)}}}-(n-2)\dfrac{h_s''}{h_s}\,d\rho
\longrightarrow\int_0^L-(n-2)\dfrac{h''}{h}\,dt=b'(L).
\end{equation}
Here the last equality uses $\Ric_{\mathrm{Bry}}=\Hess b$ and $b'(0)=0$.

Set $\rho_L=\dfrac{L}{\sqrt{A_\pm(s)}}$. For fixed $L$, the two limits~\eqref{ug:eq:reference-cap-data} and~\eqref{ug:eq:fixed-cap-profile}, together with $sA_\pm(s)\to\infty$, give $h_s(d_\pm(s))>h_s(\rho_L)$ for large $s$. Concavity then gives $h_s(\rho)\geq h_s(\rho_L)$ on $[\rho_L,d_\pm(s)]$. Hence
\begin{equation}\label{ug:eq:cap-tail-bound}
0\leq\dfrac{1}{\sqrt{A_\pm(s)}}\int_{\rho_L}^{d_\pm(s)}-(n-2)\dfrac{h_s''}{h_s}\,d\rho
\leq\dfrac{(n-2)\{h_s'(\rho_L)-h_s'(d_\pm(s))\}}{\sqrt{A_\pm(s)}h_s(\rho_L)}.
\end{equation}
By~\eqref{ug:eq:reference-cap-data} and~\eqref{ug:eq:fixed-cap-profile}, the right side tends to $\dfrac{(n-2)h'(L)}{h(L)}$ as $s\to\infty$ for fixed $L$. Combine~\eqref{ug:eq:exact-end-variation}--\eqref{ug:eq:cap-tail-bound} to obtain
$$
b'(L)\leq\liminf_{s\to\infty}\dfrac{d_\pm'(s)}{\sqrt{A_\pm(s)}}
\leq\limsup_{s\to\infty}\dfrac{d_\pm'(s)}{\sqrt{A_\pm(s)}}
\leq b'(L)+(n-2)\dfrac{h'(L)}{h(L)}.
$$
By~\eqref{ug:eq:bryant-y}--\eqref{ug:eq:bryant-h}, $b'(L)\to1$ and $\dfrac{h'(L)}{h(L)}\to0$ as $L\to\infty$. This proves~\eqref{ug:eq:end-variation} for the chosen sign, and the same argument applies to the other sign.
\end{proof}

The slope bound first gives $d_\pm(s)\geq c\sqrt{s\log s}$. We combine this length estimate with Proposition~\ref{ug:prop:end-variation} to obtain $A_\pm(s)\geq c\dfrac{\log s}{s}$.

\begin{coro}\label{ug:cor:sharp-order}
Under the assumptions and normalization of Theorem~\ref{thm:curvature-decay}, there are constants $c,C>0$ such that, for all sufficiently large $s$:
\begin{enumerate}
\item[\textup{(1)}] The meridian lengths satisfy
\begin{equation}\label{ug:eq:two-sided-length}
c\sqrt{s\log s}\leq d_\pm(s)\leq C\sqrt{s\log s}
\end{equation}
\item[\textup{(2)}] The scalar curvatures satisfy
\begin{equation}\label{ug:eq:two-sided-curvature}
c\dfrac{\log s}{s}\leq A_\pm(s)\leq m(s)\leq C\dfrac{\log s}{s}.
\end{equation}
In particular, the order of the scalar curvature upper bound in Theorem~\ref{thm:curvature-decay} is attained along both branches of $\Gamma$.
\end{enumerate}
\end{coro}

\begin{proof}
\textup{(1)} By Theorem~\ref{hds:thm:neutral}, $F(0,s)\sim\sqrt{2(n-3)s}$. Since $F$ vanishes at the tips and is strictly concave, for all large $s$ there are unique points $z_-<0<z_+$ with
$$
F(z_\pm,s)=\dfrac{1}{4}\sqrt{2(n-3)s}.
$$
On $[z_-,z_+]$, concavity gives $F\geq\dfrac{1}{4}\sqrt{2(n-3)s}$. Lemma~\ref{hds:lem:log-slope} therefore yields
$$
c\sqrt{s}\leq F(0,s)-F(z_\pm,s)
\leq\dfrac{C|z_\pm|}{\sqrt{\log s}}.
$$
Thus $d_\pm(s)\geq |z_\pm|\geq c\sqrt{s\log s}$. The upper bound in~\eqref{ug:eq:two-sided-length} follows from $d_\pm\leq D$ and Theorem~\ref{hds:thm:diameter}.

\textup{(2)} We use monotonicity of $R$ along the two branches of the axis. The points $p_\pm(s)$ follow the normalized gradient flow, so the identity $\nabla R=-2\Ric(\nabla f,\cdot)$ gives
\begin{equation}\label{ug:eq:tip-monotonicity}
A_\pm'(s)
=-\left.\dfrac{2\Ric(\nabla f,\nabla f)}{|\nabla f|^2}\right|_{p_\pm(s)}\leq0.
\end{equation}
Choose constants $c_0,C_0>0$ for~\eqref{ug:eq:two-sided-length}, and fix $L>1$ with $c_0\sqrt{L}\geq2C_0$. For large $s$, the length bounds and Proposition~\ref{ug:prop:end-variation} imply
$$
\begin{aligned}
C_0\sqrt{s\log s}
&\leq d_\pm(Ls)-d_\pm(s)\\
&\leq2\int_s^{Ls}\sqrt{A_\pm(t)}\,dt
\leq2(L-1)s\sqrt{A_\pm(s)}.
\end{aligned}
$$
Here the first inequality uses $\log(Ls)\geq\log s$, and the last uses~\eqref{ug:eq:tip-monotonicity}. Squaring gives $A_\pm(s)\geq c\dfrac{\log s}{s}$. The upper bounds in~\eqref{ug:eq:two-sided-curvature} follow from Theorem~\ref{thm:curvature-decay}. Finally,~\eqref{hd:eq:r-u} gives $r(p_\pm(s))\sim s$, so the same curvature order holds in terms of distance along both branches of $\Gamma$.
\end{proof}

\begin{proof}[Proof of Theorem~\ref{thm:tip-volume}]
The curvature comparison and length variation are Propositions~\ref{ug:prop:max-ratio} and~\ref{ug:prop:end-variation}. Corollary~\ref{ug:cor:sharp-order} gives the two-sided bounds.
\end{proof}

When $n=4$, the curvature bound in Theorem~\ref{thm:curvature-decay} satisfies the decay assumption of Ma--Mahmoudian--\v{S}e\v{s}um~\cite{MMS26}. The asymptotic analysis in that paper determines the leading coefficients of $A_\pm(s)$, $m(s)$, $d_\pm(s)$, and $D(s)$. The corresponding four-dimensional asymptotics also appear in~\cite[Corollary~1.2 and Proposition~4.3]{Deng26} and~\cite[Propositions~6.2--6.4 and~6.7]{HHS26}.

\begin{coro}\label{cor:four-dimensional}
Assume \textup{(H1)--(H4)} and \textup{(O)}, with $f(p)=0$, $R(p)=1$, and $n=4$.
\begin{enumerate}
\item[\textup{(1)}] As $s\to\infty$,
\begin{equation}\label{fd:eq:curvature-length}
\begin{gathered}
A_+(s)\sim A_-(s)\sim m(s)\sim\dfrac{\log s}{s},\\
d_\pm(s)\sim2\sqrt{s\log s},\qquad D(s)\sim4\sqrt{s\log s}.
\end{gathered}
\end{equation}
\item[\textup{(2)}] In terms of distance from $p$,
\begin{equation}\label{fd:eq:maximum-sharp}
\limsup_{r(x)\to\infty}\dfrac{r(x)R(x)}{\log r(x)}=1,
\qquad
\lim_{s\to\infty}\dfrac{r(p_\pm(s))R(p_\pm(s))}{\log r(p_\pm(s))}=1.
\end{equation}
\end{enumerate}
\end{coro}

\begin{proof}
\textup{(1)} By \textup{(H1)--(H2)} and Hamilton's identities, the canonical flow is complete and ancient, has nonnegative sectional curvature and positive scalar curvature, has bounded curvature on compact time intervals, and is $\kappa$-noncollapsed on all scales. Thus it is a weak $\kappa$-solution in the sense of~\cite[Definition~1.2]{MMS26}. The soliton also has positive Ricci curvature, $O(3)$ symmetry, a critical point, and a tangent flow $\mathbb S^2\times\mathbb R^2$ at infinity. Theorem~\ref{thm:curvature-decay} gives
$$
R=O\!\left(\dfrac{\log r}{r}\right)=o(r^{-\frac34})
\qquad(r\to\infty),
$$
which satisfies the decay condition in~\cite[Theorem~1.9]{MMS26}.

For our fixed reference trajectory, Theorem~\ref{hds:thm:neutral} gives, for each fixed $M$ as $s\to\infty$,
$$
\begin{aligned}
F(\pm M\sqrt{s},s)^2
&=2s-\dfrac{M^2-2}{2}\dfrac{s}{\log s}
+o\!\left(\dfrac{s}{\log s}\right),\\
F_z(\pm M\sqrt{s},s)^2
&=\dfrac{M^2}{8(\log s)^2}+o\!\left((\log s)^{-2}\right).
\end{aligned}
$$
These formulas give the values of $F^2$ and $F_z^2$ at the two points where the comparison in~\cite[proof of Proposition~5.10]{MMS26} begins. When $n=4$, the radius equation~\eqref{hds:eq:F-integrated} and error bounds~\eqref{hds:eq:error-input} agree with the equation and bounds used there. We may therefore apply that comparison separately on the intervals $z\leq0$ and $z\geq0$, after increasing the initial level so that Lemma~\ref{hds:lem:barrier} applies. Hence~\cite[Corollary~5.15 and Propositions~5.16,~5.18]{MMS26} give the length and tip-curvature asymptotics in~\eqref{fd:eq:curvature-length}, together with
\begin{equation}\label{fd:eq:middle-square}
\dfrac{F(y\sqrt{s\log s},s)^2}{s}
\longrightarrow2-\dfrac{y^2}{2}
\qquad(s\to\infty),
\end{equation}
locally uniformly for $y\in(-2,2)$. Proposition~\ref{ug:prop:max-ratio} then gives the asymptotic formula for $m(s)$.

\textup{(2)} Corollary~\ref{cor:distance-volume} gives $\dfrac{f}{r}\to1$ uniformly as $r\to\infty$. Thus $R(x)\leq m(f(x))\sim\dfrac{\log f(x)}{f(x)}$ implies that the limsup in~\eqref{fd:eq:maximum-sharp} is at most one. At $p_\pm(s)$, the limits $r(p_\pm(s))\sim s$ and $A_\pm(s)\sim\dfrac{\log s}{s}$ show that the ratio tends to one. This proves both assertions in~\eqref{fd:eq:maximum-sharp}.
\end{proof}

The limit of $\dfrac{F^2}{s}$ in~\eqref{fd:eq:middle-square} also determines the volume of a level set by integration. The coarea formula then gives the volume of a sublevel set, and the distance comparison gives the volume of a geodesic ball.

\begin{coro}\label{cor:four-dimensional-volume}
Under the assumptions of Corollary~\ref{cor:four-dimensional}, the volumes satisfy the following asymptotics.
\begin{enumerate}
\item[\textup{(1)}] As $s\to\infty$,
\begin{equation}\label{fd:eq:volume-sharp}
\operatorname{Vol}_3(\Sigma_s)\sim\dfrac{64\pi}{3}s^{\frac32}\sqrt{\log s}.
\end{equation}
\item[\textup{(2)}] As $r\to\infty$,
\begin{equation}\label{fd:eq:ball-volume-sharp}
\operatorname{Vol}_4B_g(p,r)\sim\dfrac{128\pi}{15}r^{\frac52}\sqrt{\log r}.
\end{equation}
\end{enumerate}
\end{coro}

\begin{proof}
\textup{(1)} Set $y=\dfrac{z}{\sqrt{s\log s}}$. Extend $\dfrac{F(y\sqrt{s\log s},s)^2}{s}$ by zero outside the meridian interval. The extended function is supported in $[-3,3]$ for large $s$ by~\eqref{fd:eq:curvature-length}, and is uniformly bounded by~\eqref{hds:eq:maximum-log}. For $|y|<2$, its limit is given by~\eqref{fd:eq:middle-square}; for $|y|>2$, the function vanishes for large $s$ because $\dfrac{d_\pm(s)}{\sqrt{s\log s}}\to2$. Dominated convergence therefore yields
$$
\dfrac{\operatorname{Vol}_3(\Sigma_s)}{s^{\frac32}\sqrt{\log s}}
\longrightarrow4\pi\int_{-2}^2\left(2-\dfrac{y^2}{2}\right)\,dy
=\dfrac{64\pi}{3}.
$$
\textup{(2)} Since $|\nabla f|^2=1-R\to1$ uniformly as $s\to\infty$, the coarea formula expresses the volume of $\{f\leq s\}$, up to the volume of a fixed compact sublevel set, as the integral of $(1+o(1))\operatorname{Vol}_3(\Sigma_t)$ with respect to $t$. Integrating the level-volume asymptotic gives
$$
\operatorname{Vol}_4\{f\leq s\}
\sim\dfrac{128\pi}{15}s^{\frac52}\sqrt{\log s}.
$$
Finally, Corollary~\ref{cor:distance-volume} gives, for large $r$,
$$
\{f\leq r-C(1+(\log r)^2)\}\subset B_g(p,r)\subset\{f\leq r\}.
$$
The two sublevel parameters have ratio tending to one, which proves~\eqref{fd:eq:ball-volume-sharp}.
\end{proof}

Corollaries~\ref{cor:four-dimensional} and~\ref{cor:four-dimensional-volume} apply to Lai's four-dimensional flying wings~\cite[Theorem~1.1 and Corollary~3.5]{Lai24}. The tangent flow of these examples is $\mathbb S^2\times\mathbb R^2$ by~\cite[Section~1 and Corollary~1.5]{HS26}, and the potential has a critical point at the common fixed point of the $\mathbb Z_2\times O(3)$ action. Both corollaries also apply to every complete connected noncollapsed four-dimensional gradient steady soliton with positive curvature operator that is not isometric up to scaling to the Bryant soliton. Indeed, Fang~\cite[Theorem~1.1 and Propositions~7.6,~7.26]{Fang26} proves \textup{(H4)} and \textup{(O)}, while Chan--Ma--Zhang~\cite[Corollary~5.4 and Theorem~1.5]{CMZ25} give \textup{(H3)}.


\begin{thebibliography}{99}

\bibitem{ABDS22}
S.~Angenent, S.~Brendle, P.~Daskalopoulos, and N.~\v{S}e\v{s}um,
\emph{Unique asymptotics of compact ancient solutions to three-dimensional Ricci flow},
Comm. Pure Appl. Math. \textbf{75} (2022), no.~5, 1032--1073.
\href{https://doi.org/10.1002/cpa.21955}{doi:10.1002/cpa.21955}.


\bibitem{ACK12}
S.~Angenent, M.~C.~Caputo, and D.~Knopf,
\emph{Minimally invasive surgery for Ricci flow singularities},
J. Reine Angew. Math. \textbf{672} (2012), 39--87.
\href{https://arxiv.org/abs/0907.0232}{arXiv:0907.0232}.
\href{https://doi.org/10.1515/crelle.2011.168}{doi:10.1515/crelle.2011.168}.


\bibitem{AC25}
V.~Apostolov and C.~Cifarelli,
\emph{Hamiltonian $2$-forms and new explicit Calabi--Yau metrics and gradient steady K\"ahler--Ricci solitons on $\mathbb C^n$},
J. Differential Geom. \textbf{130} (2025), no.~3, 517--570.
\href{https://doi.org/10.4310/jdg/1749492078}{doi:10.4310/jdg/1749492078}.

\bibitem{App17}
A.~Appleton,
\emph{A family of non-collapsed steady Ricci solitons in even dimensions greater or equal to four},
preprint (2017), revised 2022,
\href{https://arxiv.org/abs/1708.00161v5}{arXiv:1708.00161v5}.

\bibitem{Bam20}
R.~H.~Bamler,
\emph{Entropy and heat kernel bounds on a Ricci flow background},
preprint (2020), revised 2021,
\href{https://arxiv.org/abs/2008.07093v3}{arXiv:2008.07093v3}.


\bibitem{Bam21}
R.~H.~Bamler,
\emph{On the fundamental group of non-collapsed ancient Ricci flows},
J. Math. Study \textbf{58} (2025), no.~4, 417--428.
\href{https://arxiv.org/abs/2110.02254}{arXiv:2110.02254}.
\href{https://doi.org/10.4208/jms.v58n4.25.01}{doi:10.4208/jms.v58n4.25.01}.


\bibitem{Bam23}
R.~H.~Bamler,
\emph{Compactness theory of the space of super Ricci flows},
Invent. Math. \textbf{233} (2023), no.~3, 1121--1277.
\href{https://doi.org/10.1007/s00222-023-01196-3}{doi:10.1007/s00222-023-01196-3}.


\bibitem{BCMZ23}
R.~H.~Bamler, P.-Y.~Chan, Z.~Ma, and Y.~J.~Zhang,
\emph{An optimal volume growth estimate for noncollapsed steady gradient Ricci solitons},
Peking Math. J. \textbf{6} (2023), no.~2, 353--364.
\href{https://doi.org/10.1007/s42543-023-00060-w}{doi:10.1007/s42543-023-00060-w}.


\bibitem{BL26}
R.~H.~Bamler and Y.~Lai,
\emph{Cylindrical Ricci flows and the PDE--ODI principle},
preprint (2026),
\href{https://arxiv.org/abs/2611.29246v1}{arXiv:2611.29246v1}.

\bibitem{BO69}
R.~L.~Bishop and B.~O'Neill,
\emph{Manifolds of negative curvature},
Trans. Amer. Math. Soc. \textbf{145} (1969), 1--49.
\href{https://doi.org/10.1090/S0002-9947-1969-0251664-4}{doi:10.1090/S0002-9947-1969-0251664-4}.

\bibitem{Bry05}
R.~L.~Bryant,
\emph{Ricci flow solitons in dimension three with $SO(3)$-symmetries},
unpublished notes (2005),
\href{https://sites.math.duke.edu/~bryant/3DRotSymRicciSolitons.pdf}{available at Duke}.

\bibitem{Bre13}
S.~Brendle,
\emph{Rotational symmetry of self-similar solutions to the Ricci flow},
Invent. Math. \textbf{194} (2013), no.~3, 731--764.
\href{https://doi.org/10.1007/s00222-013-0457-0}{doi:10.1007/s00222-013-0457-0}.

\bibitem{Bre14}
S.~Brendle,
\emph{Rotational symmetry of Ricci solitons in higher dimensions},
J. Differential Geom. \textbf{97} (2014), no.~2, 191--214.
\href{https://doi.org/10.4310/jdg/1405447804}{doi:10.4310/jdg/1405447804}.

\bibitem{Bre20}
S.~Brendle,
\emph{Ancient solutions to the Ricci flow in dimension $3$},
Acta Math. \textbf{225} (2020), no.~1, 1--102.
\href{https://doi.org/10.4310/ACTA.2020.v225.n1.a1}{doi:10.4310/ACTA.2020.v225.n1.a1}.


\bibitem{Cao96}
H.-D.~Cao,
\emph{Existence of gradient K\"ahler--Ricci solitons},
in \emph{Elliptic and Parabolic Methods in Geometry} (Minneapolis, MN, 1994),
A K Peters, Wellesley, MA, 1996, pp.~1--16.
\href{https://arxiv.org/abs/1203.4794}{arXiv:1203.4794}.

\bibitem{Cao06geom}
H.-D.~Cao,
\emph{Geometry of Ricci solitons},
Chinese Ann. Math. Ser. B \textbf{27} (2006), no.~2, 121--142.
\href{https://doi.org/10.1007/s11401-005-0379-2}{doi:10.1007/s11401-005-0379-2}.

\bibitem{Cao10}
H.-D.~Cao,
\emph{Recent progress on Ricci solitons},
in \emph{Recent advances in geometric analysis},
Adv. Lect. Math. (ALM), vol.~11, International Press, Somerville, MA, 2010, pp.~1--38.
\href{https://arxiv.org/abs/0908.2006}{arXiv:0908.2006}.


\bibitem{CaCh12}
H.-D.~Cao and Q.~Chen,
\emph{On locally conformally flat gradient steady Ricci solitons},
Trans. Amer. Math. Soc. \textbf{364} (2012), no.~5, 2377--2391.
\href{https://doi.org/10.1090/S0002-9947-2011-05446-2}{doi:10.1090/S0002-9947-2011-05446-2}.

\bibitem{CaCu20}
H.-D.~Cao and X.~Cui,
\emph{Curvature estimates for four-dimensional gradient steady Ricci solitons},
J. Geom. Anal. \textbf{30} (2020), no.~1, 511--525.
\href{https://doi.org/10.1007/s12220-019-00152-z}{doi:10.1007/s12220-019-00152-z}.
\href{https://arxiv.org/abs/1411.3631}{arXiv:1411.3631}.

\bibitem{CN09}
J.~A.~Carrillo and L.~Ni,
\emph{Sharp logarithmic Sobolev inequalities on gradient solitons and applications},
Comm. Anal. Geom. \textbf{17} (2009), no.~4, 721--753.
\href{https://arxiv.org/abs/0806.2417}{arXiv:0806.2417}.
\href{https://doi.org/10.4310/CAG.2009.v17.n4.a7}{doi:10.4310/CAG.2009.v17.n4.a7}.

\bibitem{CCMZ23lower}
P.-Y.~Chan, B.~Chow, Z.~Ma, and Y.~J.~Zhang,
\emph{Lower bounds for the scalar curvatures of Ricci flow singularity models},
J. Reine Angew. Math. \textbf{794} (2023), 253--265.
\href{https://arxiv.org/abs/2208.13206}{arXiv:2208.13206}.
\href{https://doi.org/10.1515/crelle-2022-0086}{doi:10.1515/crelle-2022-0086}.

\bibitem{CCL26}
P.-Y.~Chan, R.~J.~Conlon, and Y.~Lai,
\emph{A family of K\"ahler flying wing steady Ricci solitons},
J. Differential Geom., to appear; preprint (2024), revised 2026,
\href{https://arxiv.org/abs/2403.04089v3}{arXiv:2403.04089v3}.

\bibitem{CLL26}
P.-Y.~Chan, Y.~Lai, and M.-C.~Lee,
\emph{Higher-dimensional flying wing steady Ricci solitons},
preprint (2025), revised 2026,
\href{https://arxiv.org/abs/2510.23005v2}{arXiv:2510.23005v2}.


\bibitem{CMZ21}
P.-Y.~Chan, Z.~Ma, and Y.~J.~Zhang,
\emph{Ancient Ricci flows with asymptotic solitons},
J. Geom. Anal. \textbf{35} (2025), no.~7, Paper No.~199.
Numbered statements and sections are cited from \href{https://arxiv.org/abs/2106.06904v1}{arXiv:2106.06904v1}.
\href{https://doi.org/10.1007/s12220-025-02034-z}{doi:10.1007/s12220-025-02034-z}.


\bibitem{CMZ25}
P.-Y.~Chan, Z.~Ma, and Y.~J.~Zhang,
\emph{Dimension reduction for positively curved steady solitons},
Ann. Global Anal. Geom. \textbf{67} (2025), no.~4, Paper No.~20.
\href{https://doi.org/10.1007/s10455-025-10001-8}{doi:10.1007/s10455-025-10001-8}.


\bibitem{Chow23}
B.~Chow,
\emph{Ricci Solitons in Low Dimensions},
Graduate Studies in Mathematics, vol.~235, American Mathematical Society, Providence, RI, 2023.
\href{https://doi.org/10.1090/gsm/235}{doi:10.1090/gsm/235}.


\bibitem{Cra91}
M.~Cranston,
\emph{Gradient estimates on manifolds using coupling},
J. Funct. Anal. \textbf{99} (1991), no.~1, 110--124.
\href{https://doi.org/10.1016/0022-1236(91)90054-9}{doi:10.1016/0022-1236(91)90054-9}.


\bibitem{DW11}
A.~S.~Dancer and M.~Y.~Wang,
\emph{On Ricci solitons of cohomogeneity one},
Ann. Global Anal. Geom. \textbf{39} (2011), no.~3, 259--292.
\href{https://doi.org/10.1007/s10455-010-9233-1}{doi:10.1007/s10455-010-9233-1}.

\bibitem{Deng26}
Y.~Deng,
\emph{Classification of four-dimensional $\kappa$-noncollapsed steady gradient Ricci solitons with nonnegative sectional curvature},
preprint (2026),
\href{https://arxiv.org/abs/2611.39905v1}{arXiv:2611.39905v1}.

\bibitem{DH26}
Y.~Deng and Y.~Hao,
\emph{On the fundamental group of steady gradient Ricci solitons with nonnegative sectional curvature},
Proc. Amer. Math. Soc. \textbf{154} (2026), no.~6, 2649--2658.
\href{https://doi.org/10.1090/proc/17643}{doi:10.1090/proc/17643}.
\href{https://arxiv.org/abs/2412.07452v2}{arXiv:2412.07452v2}.


\bibitem{DZ20}
Y.~Deng and X.~H.~Zhu,
\emph{Higher dimensional steady Ricci solitons with linear curvature decay},
J. Eur. Math. Soc. \textbf{22} (2020), no.~12, 4097--4120.
\href{https://doi.org/10.4171/JEMS/1003}{doi:10.4171/JEMS/1003}.


\bibitem{DZpin21}
Y.~Deng and X.~H.~Zhu,
\emph{Steady Ricci solitons with horizontally $\varepsilon$-pinched Ricci curvature},
Sci. China Math. \textbf{64} (2021), no.~7, 1411--1428.
\href{https://doi.org/10.1007/s11425-020-1685-3}{doi:10.1007/s11425-020-1685-3}.
\href{https://arxiv.org/abs/1601.02111v3}{arXiv:1601.02111}.


\bibitem{Fang26}
H.~Fang,
\emph{$O(3)$-symmetry of four-dimensional steady Ricci solitons},
preprint (2026), \href{https://arxiv.org/abs/2610.36563v1}{arXiv:2610.36563}.

\bibitem{Fang26b}
H.~Fang,
\emph{Symmetry and uniqueness of four-dimensional steady Ricci solitons},
preprint (2026),
\href{https://arxiv.org/abs/2612.01639v1}{arXiv:2612.01639v1}.

\bibitem{FL26}
H.~Fang and Y.~Li,
\emph{Strong uniqueness of tangent flows at cylindrical singularities in Ricci flow},
preprint (2025), revised 2026,
\href{https://arxiv.org/abs/2510.20320v2}{arXiv:2510.20320v2}.


\bibitem{Gir60}
I.~V.~Girsanov,
\emph{On transforming a certain class of stochastic processes by absolutely continuous substitution of measures},
Theory Probab. Appl. \textbf{5} (1960), no.~3, 285--301.
\href{https://www.mathnet.ru/eng/tvp4837}{Math-Net.Ru}.
\href{https://doi.org/10.1137/1105027}{doi:10.1137/1105027}.

\bibitem{Ham86}
R.~S.~Hamilton,
\emph{Four-manifolds with positive curvature operator},
J. Differential Geom. \textbf{24} (1986), no.~2, 153--179.
\href{https://doi.org/10.4310/jdg/1214440433}{doi:10.4310/jdg/1214440433}.

\bibitem{Ham88}
R.~S.~Hamilton,
\emph{The Ricci flow on surfaces},
in \emph{Mathematics and general relativity} (Santa Cruz, CA, 1986),
Contemp. Math., vol.~71, American Mathematical Society, Providence, RI, 1988, pp.~237--262.
\href{https://doi.org/10.1090/conm/071/954419}{doi:10.1090/conm/071/954419}.

\bibitem{Ham93}
R.~S.~Hamilton,
\emph{The Harnack estimate for the Ricci flow},
J. Differential Geom. \textbf{37} (1993), no.~1, 225--243.
\href{https://doi.org/10.4310/jdg/1214453430}{doi:10.4310/jdg/1214453430}.

\bibitem{Ham95compact}
R.~S.~Hamilton,
\emph{A compactness property for solutions of the Ricci flow},
Amer. J. Math. \textbf{117} (1995), no.~3, 545--572.
\href{https://doi.org/10.2307/2375080}{doi:10.2307/2375080}.

\bibitem{Ham95sing}
R.~S.~Hamilton,
\emph{The formation of singularities in the Ricci flow},
in \emph{Surveys in differential geometry}, Vol.~II (Cambridge, MA, 1993),
International Press, Cambridge, MA, 1995, pp.~7--136.
\href{https://doi.org/10.4310/SDG.1993.v2.n1.a2}{doi:10.4310/SDG.1993.v2.n1.a2}.

\bibitem{HHS26}
D.~Han, A.~G.~Hebbar, and N.~\v{S}e\v{s}um,
\emph{Geometry of symmetric 4d steady solitons},
preprint (2026),
\href{https://arxiv.org/abs/2611.40481v1}{arXiv:2611.40481v1}.

\bibitem{Has24}
R.~Haslhofer,
\emph{On $\kappa$-solutions and canonical neighborhoods in 4d Ricci flow},
J. Reine Angew. Math. \textbf{811} (2024), 257--265.
\href{https://arxiv.org/abs/2308.01448v2}{arXiv:2308.01448v2}.
\href{https://doi.org/10.1515/crelle-2024-0022}{doi:10.1515/crelle-2024-0022}.


\bibitem{HS26}
A.~G.~Hebbar and N.~\v{S}e\v{s}um,
\emph{Asymptotic geometry of four-dimensional steady solitons},
preprint (2026),
\href{https://arxiv.org/abs/2603.21397v2}{arXiv:2603.21397v2}.


\bibitem{Hsu02}
E.~P.~Hsu,
\emph{Stochastic Analysis on Manifolds},
Graduate Studies in Mathematics, vol.~38, American Mathematical Society, Providence, RI, 2002.
\href{https://doi.org/10.1090/gsm/038}{doi:10.1090/gsm/038}.

\bibitem{Kak44}
S.~Kakutani,
\emph{Two-dimensional Brownian motion and harmonic functions},
Proc. Imp. Acad. \textbf{20} (1944), no.~10, 706--714.
\href{https://doi.org/10.3792/pia/1195572706}{doi:10.3792/pia/1195572706}.

\bibitem{Ken86}
W.~S.~Kendall,
\emph{Nonnegative Ricci curvature and the Brownian coupling property},
Stochastics \textbf{19} (1986), nos.~1--2, 111--129.
\href{https://doi.org/10.1080/17442508608833419}{doi:10.1080/17442508608833419}.

\bibitem{Kha59}
R.~Z.~Khas'minskii,
\emph{On positive solutions of the equation $\mathcal Au+Vu=0$},
Theory Probab. Appl. \textbf{4} (1959), no.~3, 309--318.
\href{https://doi.org/10.1137/1104030}{doi:10.1137/1104030}.

\bibitem{KL08}
B.~Kleiner and J.~Lott,
\emph{Notes on Perelman's papers},
Geom. Topol. \textbf{12} (2008), no.~5, 2587--2858.
\href{https://doi.org/10.2140/gt.2008.12.2587}{doi:10.2140/gt.2008.12.2587}.


\bibitem{Lai24}
Y.~Lai,
\emph{A family of 3d steady gradient solitons that are flying wings},
J. Differential Geom. \textbf{126} (2024), no.~1, 297--328.
\href{https://doi.org/10.4310/jdg/1707767339}{doi:10.4310/jdg/1707767339}.


\bibitem{Lai25}
Y.~Lai,
\emph{$O(2)$-symmetry of 3D steady gradient Ricci solitons},
Geom. Topol. \textbf{29} (2025), no.~2, 687--789.
\href{https://doi.org/10.2140/gt.2025.29.687}{doi:10.2140/gt.2025.29.687}.

\bibitem{LP26}
L.~Lavoyer and L.~T.~Peachey,
\emph{Steady gradient Ricci solitons with $O(p)\times O(q)$ symmetry},
J. Geom. Anal. \textbf{36} (2026), no.~10, Paper No.~318.
\href{https://doi.org/10.1007/s12220-026-02567-x}{doi:10.1007/s12220-026-02567-x}.


\bibitem{Law23}
G.~F.~Lawler,
\href{https://www.math.uchicago.edu/~lawler/finbook.pdf}{\emph{Stochastic Calculus: An Introduction with Applications}},
online lecture notes, revised February~15, 2023.

\bibitem{LZ22}
X.~L.~Li and Y.~J.~Zhang,
\emph{Ancient solutions to the Ricci flow in higher dimensions},
Comm. Anal. Geom. \textbf{30} (2022), no.~9, 2011--2048.
\href{https://arxiv.org/abs/1812.04156v2}{arXiv:1812.04156v2}.
\href{https://doi.org/10.4310/CAG.2022.v30.n9.a3}{doi:10.4310/CAG.2022.v30.n9.a3}.


\bibitem{MMS26}
Z.~Ma, H.~Mahmoudian, and N.~\v{S}e\v{s}um,
\emph{Unique asymptotics of steady Ricci solitons with symmetry},
J. Eur. Math. Soc. (2026), published online.
\href{https://doi.org/10.4171/JEMS/1774}{doi:10.4171/JEMS/1774}.
Numbered statements are cited from \href{https://arxiv.org/abs/2311.09405v1}{arXiv:2311.09405v1}.


\bibitem{MZent21}
Z.~Ma and Y.~J.~Zhang,
\emph{Perelman's entropy on ancient Ricci flows},
J. Funct. Anal. \textbf{281} (2021), no.~9, 109195.
\href{https://arxiv.org/abs/2101.01233}{arXiv:2101.01233}.
\href{https://doi.org/10.1016/j.jfa.2021.109195}{doi:10.1016/j.jfa.2021.109195}.

\bibitem{MMdiff26}
E.~Mirafzali and R.~Marinescu,
\emph{Geometry and Stochastic Analysis of Flow and Diffusion Models: A Survey},
preprint (2026),
\href{https://arxiv.org/abs/2611.12107}{arXiv:2611.12107}.

\bibitem{Nov72}
A.~A.~Novikov,
\emph{On an identity for stochastic integrals},
Teor. Veroyatnost. i Primenen. \textbf{17} (1972), no.~4, 761--765.
English translation: Theory Probab. Appl. \textbf{17} (1973), no.~4, 717--720.
\href{https://doi.org/10.1137/1117088}{doi:10.1137/1117088}.

\bibitem{Per02}
G.~Perelman,
\emph{The entropy formula for the Ricci flow and its geometric applications},
preprint (2002),
\href{https://arxiv.org/abs/math/0211159}{arXiv:math/0211159}.

\bibitem{Zha09comp}
Z.-H.~Zhang,
\emph{On the completeness of gradient Ricci solitons},
Proc. Amer. Math. Soc. \textbf{137} (2009), no.~8, 2755--2759.
\href{https://arxiv.org/abs/0807.1581}{arXiv:0807.1581}.
\href{https://doi.org/10.1090/S0002-9939-09-09866-9}{doi:10.1090/S0002-9939-09-09866-9}.

\bibitem{ZZ23dim}
Z.~Zhao and X.~H.~Zhu,
\emph{4d steady gradient Ricci solitons with nonnegative curvature away from a compact set},
preprint (2023), \href{https://arxiv.org/abs/2310.12529v1}{arXiv:2310.12529v1}.

\bibitem{ZZ25}
Z.~Zhao and X.~H.~Zhu,
\emph{Examples of Ricci solitons},
J. Math. Study \textbf{58} (2025), no.~1, 82--95.
\href{https://doi.org/10.4208/jms.v58n1.25.05}{doi:10.4208/jms.v58n1.25.05}.


\bibitem{ZZ25b}
Z.~Zhao and X.~H.~Zhu,
\emph{No compact split limit Ricci flow of type II from the blow-down},
J. Reine Angew. Math. \textbf{826} (2025), 1--22.
\href{https://doi.org/10.1515/crelle-2025-0036}{doi:10.1515/crelle-2025-0036}.


\end{thebibliography}
\end{document}